\documentclass[11pt, letterpaper]{article}
\usepackage{graphicx}
\usepackage[
letterpaper,
top=1in,
bottom=1in,
left=1in,
right=1in]{geometry}

\usepackage[utf8]{inputenc}

\usepackage{amsmath, amsthm, amssymb}
\usepackage{mathtools}

\usepackage{csquotes}

\usepackage{tablefootnote}

\usepackage[dvipsnames]{xcolor}
\usepackage[T1]{fontenc}
\usepackage[full]{textcomp}
\usepackage[american]{babel}

\usepackage{caption}
\usepackage{booktabs}
\usepackage{siunitx}

\usepackage{newpxtext}
\usepackage{textcomp}
\usepackage[varg,bigdelims]{newpxmath}
\usepackage[scr=rsfso]{mathalfa}
\usepackage{bm}

\usepackage[colorlinks=true,urlcolor=blue,linkcolor=blue,citecolor=OliveGreen]{hyperref}
\usepackage[capitalize,nameinlink]{cleveref}
\crefname{equation}{}{}

\usepackage{dsfont}

\usepackage{enumitem}

\usepackage{multirow}

\usepackage{algorithm}
\usepackage{algpseudocode}
\algnewcommand{\Input}[1]{\State \textbf{Input:} #1}
\algnewcommand{\Output}[1]{\State \textbf{Output:} #1}

\usepackage{pgfplots}
\pgfplotsset{compat=1.17}
\usetikzlibrary{calc}

\usepackage{threeparttable}

\usepackage{graphicx}

\usepackage{thmtools}
\usepackage{thm-restate}

\newtheorem{theorem}{Theorem}[section]
\newtheorem{corollary}[theorem]{Corollary}
\newtheorem{lemma}[theorem]{Lemma}

\newtheorem{proposition}[theorem]{Proposition}

\newtheorem{fact}[theorem]{Fact}

\theoremstyle{definition}
\newtheorem{definition}[theorem]{Definition}
\newtheorem{problem}[theorem]{Problem}

\newtheorem{question}[theorem]{Question}
\newtheorem{remark}[theorem]{Remark}

\newcommand{\problemfield}[2]{
  \par\noindent\textbf{#1:} #2\par
}

\DeclareSymbolFont{bbold}{U}{bbold}{m}{n}
\DeclareSymbolFontAlphabet{\mathbbb}{bbold}

\newcommand{\poly}{\mathrm{poly}}
\newcommand{\sign}{\mathrm{sign}}

\renewcommand{\epsilon}{\varepsilon}

\newcommand{\R}{\mathbb{R}}
\newcommand{\N}{\mathbb{N}}

\newcommand{\Z}{\mathbb{Z}}

\newcommand{\mN}{\mathcal{N}}

\newcommand{\E}{\mathbb{E}}
\newcommand{\Pp}{\mathbb{P}}

\newcommand{\ind}{\mathds{1}}

\newcommand{\Var}{\operatorname{Var}}

\newcommand{\VC}{\operatorname{VCdim}}

\DeclarePairedDelimiter{\paren}{(}{)}
\DeclarePairedDelimiter{\bracket}{[}{]}

\DeclarePairedDelimiter{\abs}{\lvert}{\rvert}
\DeclarePairedDelimiter{\norm}{\lVert}{\rVert}

\newcommand{\Gauss}[2]{\mN(#1,#2)}
\newcommand{\StdGauss}{\Gauss{0}{I_d}}
\newcommand{\truncatedGauss}[3]{\mN(#1,#2)|_{#3}}
\newcommand{\TVdist}{d_\mathrm{TV}}
\newcommand{\normal}[1]{\mathcal{N}\left(#1\right)}
\newcommand{\gaussLP}[3]{\|#1\|_{L_{#2}(\Gauss{0}{I_{#3}})}}

\newcommand{\GSA}[1]{\mathrm{GSA}(#1)}

\newcommand{\bvd}[1]{\mathrm{BVD}(#1)}

\usepackage[style=alphabetic, sorting=nyt, maxalphanames=4, minalphanames=3, maxbibnames=99]{biblatex}
\hypersetup{
    pdfauthor = {Andor Vári-Kakas, Manuel Wiedmer},
}

\title{A General Approach to Polynomial-Time Truncated Learning via Low-Degree Moments}

\author{
  \begin{minipage}[t]{0.3\textwidth}
    \centering
    Andor V\'ari-Kakas \\
    \footnotesize \href{mailto:andor.varikakas@inf.ethz.ch}{andor.varikakas@inf.ethz.ch}\\
    \small ETH Zurich
  \end{minipage}
  \hfill
  \begin{minipage}[t]{0.3\textwidth}
    \centering
    Manuel Wiedmer\\
    \footnotesize \href{mailto:manuel.wiedmer@inf.ethz.ch}{manuel.wiedmer@inf.ethz.ch}\\
    \small ETH Zurich
  \end{minipage}
}

\date{December 5, 2026}

\begin{document}

\maketitle
\thispagestyle{empty}

\begin{abstract}
    We study parameter estimation of a high-dimensional Gaussian given samples from the Gaussian truncated to some unknown set.
    Beyond very simple truncation sets (halfspaces and axis-aligned rectangles), the best known general algorithm to solve this problem due to Lee, Mehrotra and Zampetakis (FOCS'24) runs in time $d^{\poly(1/\varepsilon)}$ for sets with constant Gaussian surface area, where $d$ is the dimension and $\varepsilon$ is the accuracy.
    A lower bound due to Diakonikolas, Kane, Pittas and Zarifis (COLT'24) shows that this exponential dependence on the error parameter is inherent to the choice of Gaussian surface area as a complexity measure of the set.

    In this paper, we introduce a new complexity measure that allows us to give \emph{polynomial-time} algorithms for a much broader class of truncation sets than what was previously known.
    In particular, we show that if the truncation set is any arbitrary function of constantly many halfspaces, or any constant-degree polynomial threshold function (PTF), then we can learn the parameters in time $\poly(d/\varepsilon)$.
    More precisely, if the boundary of the truncation set is contained in the zero set of a degree-$k$ polynomial, then we can learn the parameters in time $d^{O(k)}/\varepsilon^2$.
    The \(1/\varepsilon^2\) dependence is already necessary without truncation, and we show that under truncation by degree-$k$ PTFs, $d^{\Omega(k)}$ samples are necessary, even information-theoretically.

    At a high level we show that the moments up to degree $O(k)$ of the truncated distribution suffice to recover the (untruncated) parameters.
    These low-degree moments determine a linear system whose solution identifies the parameters.
    This allows us to directly recover the parameters without first learning the truncation set, which was the bottleneck in previous algorithms.
    Our approach is inspired by Stein's method of moments from the statistics literature.
\end{abstract}

\setcounter{tocdepth}{2}
\newpage
\thispagestyle{empty}
\tableofcontents
\newpage

\setcounter{page}{1}

\section{Introduction}

On a very high level, statistical estimation is about learning something about an unknown distribution given access to samples (or some other form of information) from that distribution.
However, in practice, one often does not have access to the \emph{entire} support of the distribution, but one can only observe samples that meet certain requirements.
Formally, one has access to the target distribution \emph{truncated} to some (potentially unknown) truncation set. 
Examples range from medical studies, in which data might be truncated in various ways (e.g.\ data might only be collected from individuals who undergo a medical examination) to astronomical surveys where it is physically impossible to get a sample from the underlying distribution one would like to estimate (e.g.\ for stars that are far away, we only observe the bright ones). See e.g.\ \cite{klein2006survival} for a survey on the former and \cite[Appendix A]{KouridakisMehrotraKalavasisCaramanis:regressionunknownset} for some examples on the latter.
This motivates the study of algorithms that can learn something about the underlying distribution even if only given access to the truncated one.

Estimation from truncated samples has a rich history, dating back at least to Daniel Bernoulli in the 18th century, who studied truncation in the context of smallpox vaccinations, where he did not have data from people that died of smallpox \cite{Bernoulli:smallpoxvaccination}.
Over time, this problem has been intensively studied by many scientists, including, but not limited to \cite{Galton:horses,Pearson:truncated,PearsonLee:truncated,Lee:truncated,BlissStevens:censored,Cohen:book}.
However, these works mostly study the one-dimensional setting. 
In the last decade, the problem has been studied in high dimensions, with the goal of algorithms that are efficient in the dimension~$d$; in particular, the following problem has received attention:

\begin{problem}[Parameter estimation from truncated samples]\label{P:truncatedlearning}
    \leavevmode\par\noindent
    \problemfield{Input}{Samples $X_1, \ldots, X_n \in \R^d$ from an (unknown) Gaussian distribution $\mathcal{N}(\mu, \Sigma)|_S$ truncated to some (unknown) set $S \subseteq \R^d$; error parameter $\varepsilon > 0$}
    \problemfield{Output}{Estimates $\hat{\mu}$ and $\widehat{\Sigma}$ such that $\mathcal{N}(\mu, \Sigma)$ and $\mathcal{N}(\hat{\mu}, \widehat{\Sigma})$ are $\varepsilon$-close in total variation distance}
\end{problem}

\cite{daskalakis2018efficient} were the first to study this problem computationally in high dimensions: Given oracle access to $S$, they give an algorithm that can learn the parameters up to TV-error $\varepsilon$ in time and sample complexity $\poly(d/\varepsilon)$, and they show that the problem is impossible (even information-theoretically) when $S$ is unknown and \emph{arbitrary}.
This motivates studying unknown but `well-behaved' sets $S$.
\cite{kontonis2019efficient} show that one can learn the parameters of a Gaussian with \emph{diagonal} covariance in time $d^{\Gamma^2 \cdot \poly(1/\varepsilon)}$ if the \emph{Gaussian surface area}\footnote{For a set $S \subseteq \R^d$, its Gaussian surface area is $\GSA{S} = \liminf_{\delta \to 0} \Pr_{X \sim \mathcal{N}(0, I_d)}[X \in S_\delta \setminus S]/\delta$, where $S_\delta$ is the set of points at distance at most $\delta$ from $S$ \cite{KlivansODonnellServedio:Gaussiansurfacearea}. Intuitively, it measures the Gaussian-weighted size of the boundary of $S$; for example, every halfspace has Gaussian surface area at most $1/\sqrt{2\pi}$.} of $S$ is at most $\Gamma$.
More recently, \cite{lee2024efficient} extended this to general Gaussians and, more broadly, to exponential families.
Both algorithms are efficient in $d$, but their exponential dependence on $1/\varepsilon$ remains a significant limitation.

The reason why the runtime in \cite{kontonis2019efficient,lee2024efficient} is not polynomial in $1/\varepsilon$ is that both measure the complexity of the set $S$ by its Gaussian surface area.
For classes of bounded Gaussian surface area (e.g.\ halfspaces, constant degree polynomial threshold functions or functions of constantly many halfspaces), their algorithms run in time $d^{\poly(1/\varepsilon)}$.
Lower bounds suggest that this tradeoff between $d$ and $\varepsilon$ is necessary if we use Gaussian surface area as a complexity measure: \cite{diakonikolas2024statistical} prove that there are sets of constant Gaussian surface area, for which the runtime of $d^{\Omega(\poly(1/\varepsilon))}$ is essentially optimal (up to polynomial factors in the exponent) in the SQ model.\footnote{In the statistical query (SQ) model, an algorithm does not see samples directly. Instead, it can query a bounded function $f\colon \R^d \to [-1,1]$ and receives $\mathbb{E}[f(X)]$ up to an additive error $\tau$, called the tolerance. Since a query of tolerance $\tau$ can be answered by averaging $O(1/\tau^2)$ samples, a lower bound of the form ``either exponentially many queries or a query of tolerance at most $\tau$'' is evidence that efficient algorithms need $\poly(1/\tau)$ samples.}
They show that, if we only use Gaussian surface area as complexity measure, then polynomial-time algorithms (in the SQ model) need to make a query of tolerance that is exponentially small in $1/\varepsilon$ (which results in exponential sample complexity in $1/\varepsilon$, when we implement the SQ oracle using sample averages).

On the other hand, recent work has shown that for certain very simple sets (halfspaces and axis-aligned rectangles) one can achieve polynomial runtime $\poly(d/\varepsilon)$ \cite{lee2024efficient, liu2026fast}.
However, these polynomial-time algorithms exploit the very specific structure of the truncation set:
\begin{itemize}[noitemsep]
    \item For axis-aligned rectangles, \cite{lee2024efficient} exploit that these sets can be learned from only positive samples even in the distribution-free setting.
    This is however only possible for highly restricted classes \cite{Natarajan:learningfrompositivesamples} (e.g.\ already halfspaces cannot be learned this way in the distribution-free setting).
    \item For halfspaces, the algorithms of \cite{lee2024efficient,liu2026fast} exploit that one can read off the truncation direction from the third moment, which again seems very tailored to specific truncation sets and hard to generalize.
\end{itemize}

This raises the following natural question:
\begin{center}
    \emph{Is polynomial runtime inherently restricted to very simple truncation sets?}
\end{center}

This question of which unknown truncation sets admit polynomial time algorithms has been raised before: Already in \cite{kontonis2019efficient}, the authors remark that while they show that $\poly(d/\varepsilon)$ samples suffice for classes of bounded VC-dimension, it seems unlikely that this information-theoretic approach can be made computationally efficient beyond very simple classes.
And in \cite[Question 2]{lee2024efficient}, the authors then pose as an explicit open question whether we can achieve polynomial time for restricted families of sets and resolve it for halfspaces and axis-aligned rectangles.

\subsection{Main contributions}\label{SEC:INTRO:maincontribution}

In this paper, we answer the above question in the negative.
We give a general approach for obtaining polynomial time algorithms for truncated learning. 
As a corollary of our main result we in particular get the following.
\begin{corollary}[informal]\label{COR:specificsets}
    If the truncation set has constant mass and is any function of constantly many halfspaces, any constant degree polynomial threshold function (PTF) or any boolean function of constantly many constant degree PTFs, then \Cref{P:truncatedlearning} can be solved in time $\poly(d/\varepsilon)$.
\end{corollary}

All these sets have constant Gaussian surface area, and thus, except for single halfspaces, the best-known runtime was $d^{\poly(1/\varepsilon)}$ due to \cite{lee2024efficient}.
On a high level, the insight needed to improve upon the approach by \cite{lee2024efficient} is that Gaussian surface area is not the right complexity measure for polynomial time algorithms (as evidenced also by the lower bound \cite{diakonikolas2024statistical}).
Instead, we introduce a new complexity measure that allows us to give an algorithm that always has polynomial runtime in $1/\varepsilon$ and for sets of low complexity gives polynomial runtime in both $d$ and $1/\varepsilon$.
\begin{definition}[boundary vanishing degree]\label{DEF:INTRO:BVD}
    Let $S \subseteq \R^d$. We define the \emph{boundary vanishing degree} (BVD) of $S$, denoted by $\bvd{S}$, as the minimum degree $k$ of a non-zero polynomial $g \in \R[x]$ such that $g(x) = 0$ for all $x \in \partial S$.
    If no such polynomial exists, we set $\bvd{S} = \infty$.
\end{definition}
For example, a halfspace $\{x \in \R^d \mid w^\top x \leq \tau\}$ has boundary vanishing degree $1$ (take ${g(x) = w^\top x - \tau}$), and a degree-$k$ PTF $\{x \in \R^d \mid \sign(p(x)) = 1\}$ has boundary vanishing degree at most $k$ (take $g = p$).
More generally, if $\mathbbb{1}_S = f(\mathbbb{1}_{S_1}, \ldots, \mathbbb{1}_{S_\ell})$ for a boolean function $f$ and sets $S_i$ with boundary vanishing degrees $k_i$, then $\bvd{S} \leq k_1 + \ldots + k_\ell$, since the product of the corresponding polynomials vanishes on $\partial S$ (see \Cref{FACT:preliminaries:BVDunderintersectionandtrunction}); this covers unions and intersections of such sets, and in particular functions of halfspaces.
Here it is crucial that we only require $\partial S \subseteq \{x \in \R^d \mid g(x) = 0\}$ rather than equality: for example, the boundary of an intersection of two non-parallel halfspaces is not the zero set of any polynomial, but it is contained in the zero set of a degree-2 polynomial.

With this complexity measure, we get the following main result.
With the computations of the boundary vanishing degree above, this result implies \Cref{COR:specificsets}.
We note that our algorithm needs to know an upper bound $k$ on $\bvd{S}$ and a lower bound $\alpha_0$ on the mass of $S$ but neither $S$ itself nor the boundary vanishing polynomial.
\begin{restatable}[informal; see \Cref{THM:generalcovariance:main}]{theorem}{THMMAINinformal}\label{THM:main:informal}
    Let $\varepsilon, \alpha_0 > 0$.
    Let $\mu \in \R^d$ and $\Sigma \in \R^{d \times d}$ with $\Sigma \succ 0$.
    Let $S \subseteq \R^d$ with $\bvd{S} \leq k$ and assume that $\mathcal{N}(\mu, \Sigma)(S)\geq \alpha_0$.
    Then, with high probability, we can solve \Cref{P:truncatedlearning} in time $(d/\alpha_0)^{O(k)}/\varepsilon^2$.
\end{restatable}

Using this result, we can get several improved results for classes that have been well-studied in computational learning theory.
See \Cref{TAB:overview} for an overview.
We remark that if $k = O(1)$, then our results are $\poly(d/\varepsilon)$ whereas the general result from \cite{lee2024efficient} is still only $d^{\poly(1/\varepsilon)}$.
One further thing to highlight here is that, for degree-$k$ PTFs and functions of $k$ halfspaces, even if we do not consider $k$ constant, our approach improves the dependence on $k$ of the exponent from $k^2$ to $k$.

\begin{table}[ht]
\centering
\renewcommand{\arraystretch}{1.4}
\begin{tabular}{lcccc}
\hline
\textbf{Truncation set} & GSA & \begin{tabular}{@{}c@{}} Time complexity\\(previous) \end{tabular} & BVD & \begin{tabular}{@{}c@{}}Time complexity\\(\Cref{THM:main:informal})\end{tabular} \\
\hline
Halfspaces & \begin{tabular}{@{}c@{}}$O(1)$\\[-6pt]{\scriptsize\cite{KlivansODonnellServedio:Gaussiansurfacearea}}\end{tabular} & \begin{tabular}{@{}c@{}}$\poly(d/\varepsilon)$\\[-6pt]{\scriptsize\cite{lee2024efficient,liu2026fast}}\end{tabular} & $1$ & $\poly(d/\varepsilon)$ \\
\hline
Degree-$k$ PTFs & \begin{tabular}{@{}c@{}}$O(k)$\\[-6pt]{\scriptsize\cite{Kane2011}}\end{tabular} & \begin{tabular}{@{}c@{}}$d^{O(k^2) \cdot \poly(1/\varepsilon)}$\\[-6pt]{\scriptsize\cite{lee2024efficient}}\end{tabular} & $k$ & \rule[-4mm]{0pt}{12mm}{$\displaystyle\frac{d^{O(k)}}{\varepsilon^2}$} \\
\hline
Intersections of $k$ halfspaces & \begin{tabular}{@{}c@{}}$O(\sqrt{\log(k)})$\\[-6pt]{\scriptsize\cite{KlivansODonnellServedio:Gaussiansurfacearea}}\end{tabular} & \begin{tabular}{@{}c@{}}$d^{O(\log(k)) \cdot \poly(1/\varepsilon)}$\\[-6pt]{\scriptsize\cite{lee2024efficient}}\end{tabular} & $k$ & \rule[-4mm]{0pt}{12mm}{$\displaystyle\frac{d^{O(k)}}{\varepsilon^2}$} \\
\hline
Functions of $k$ halfspaces & \begin{tabular}{@{}c@{}}$O(k)$\\[-6pt]{\scriptsize\cite{KlivansODonnellServedio:Gaussiansurfacearea}}\end{tabular} & \begin{tabular}{@{}c@{}}$d^{O(k^2) \cdot \poly(1/\varepsilon)}$\\[-6pt]{\scriptsize\cite{lee2024efficient}}\end{tabular} & $k$ & \rule[-4mm]{0pt}{12mm}{$\displaystyle\frac{d^{O(k)}}{\varepsilon^2}$} \\
\hline
\begin{tabular}{@{}l@{}}Complements of unions of $k^2$\\(2D) rectangles with $O(1)$ GSA\end{tabular} & $O(1)$ & \begin{tabular}{@{}c@{}}$d^{\poly(1/\varepsilon)}$\\[-6pt]{\scriptsize\cite{lee2024efficient}}\\$d^{\Omega(k)}$\\[-6pt]{\scriptsize\cite{diakonikolas2024statistical}}\end{tabular} & $4k$\tablefootnote{The rectangles in the lower bound are arranged in a $k$-by-$k$ grid, which implies that we only need a degree-$4k$ polynomial (and not $O(k^2)$ for a general complement of a union of $k^2$ 2D rectangles). See \Cref{SEC:INTRO:lowerboundcomparison} for more details.} & \rule[-4mm]{0pt}{12mm}{$\displaystyle\frac{d^{O(k)}}{\varepsilon^2}$} \\
\hline
\end{tabular}
\caption{Comparison of the time complexity for several types of truncation sets. GSA denotes the Gaussian surface area and BVD denotes the boundary vanishing degree. We assume that the truncation set has (at least) constant mass. The last line covers the lower bound from \cite{diakonikolas2024statistical}, which holds in the SQ model under some conditions on $k$ and $\varepsilon$. The lower bound states that computationally efficient algorithms need $d^{\Omega(k)}$ samples (and thus also time). For more details on that result, we refer to \Cref{SEC:INTRO:lowerboundcomparison}.}
\label{TAB:overview}
\end{table}

We also show that our algorithm is optimal in every single parameter, in the following sense.

First, in \Cref{APP:statisticallowerbound}, we show the following theorem, which shows that even \emph{information-theoretically}, if the truncation set is a degree-$k$ PTF (which has BVD at most $k$), any algorithm solving \Cref{P:truncatedlearning} needs at least $d^{\Omega(k)}$ samples, matching the guarantees of our algorithm.

\begin{theorem}[informal, see \Cref{LEM:APP:statisticallowerbound}]\label{THM:INTRO:lowerbound}
    Let $k \geq 4$ be fixed.
    For sufficiently large $d$, any estimator solving \Cref{P:truncatedlearning} with $\varepsilon=1/20$ and success probability at least $2/3$ on every instance where the truncation set $S$ is a PTF of degree at most $k$ needs at least $d^{\Omega(k)}$ samples.
\end{theorem}
In fact, our lower bound already holds for estimators that work on instances with $\Sigma = I_d$, ${\mu \in \{-\tfrac{1}{4}e_1, \tfrac{1}{4}e_1\}}$ and $\Gauss{\mu}{I_d}(S)\geq\frac12$.
Additionally, our algorithm matches the existing computational lower bound of \cite{diakonikolas2024statistical} (we elaborate on this in \Cref{SEC:INTRO:lowerboundcomparison}).
These two lower bounds differ in nature. The lower bound of \cite{diakonikolas2024statistical} is \emph{computational}: it shows that if the truncation set is the complement of a union of $k^2$ rectangles, then any SQ algorithm must either make $2^{d^{\Omega(1)}}$ queries or make at least one query of tolerance $d^{-\Omega(k)}$. Setting $k = \poly(1/\varepsilon)$, this means that SQ algorithms require complexity $d^{\poly(1/\varepsilon)}$, even though $\poly(d/\varepsilon)$ samples suffice information-theoretically for this class. This establishes an information-computation gap for SQ algorithms. Our lower bound is instead \emph{statistical}: it shows that for every $k \geq 4$, if the truncation set is a degree-$k$ PTF, then any estimator needs $d^{\Omega(k)}$ samples. This shows that our algorithm is optimal for this class even information-theoretically.

Second, our dependence on $\varepsilon$ is optimal, as we need $\Omega(d^2/\varepsilon^2)$ samples already in the untruncated setting \cite{AshtianiBenDavidHarveyLiawMehrabianPlan:lowerboundTVestimation1,DevroyeMehrabianReddad:lowerboundTVestimation2}.

Finally, our algorithm is the first efficient algorithm in the unknown set regime that gives polynomial dependence on $1/\alpha_0$ beyond the special case of halfspace truncation (our dependence is polynomial for \emph{every} set with constant boundary vanishing degree).
In \Cref{SEC:discussion:alpha0} we show that a polynomial dependence is necessary even information-theoretically, already for sets with boundary vanishing degree $2$.

\subsection{Stein's method of moments}\label{SEC:INTRO:Steinsmethod}
Our proof of \Cref{THM:main:informal} is inspired by Stein's method of moments.
This is a technique from the statistics literature for estimating the parameters of an unknown distribution from samples.
In particular, our proof is partly motivated by the paper \cite{FischerGauntSwan:Steinsmethodfortruncated} that studies, from a statistical point of view, the setting where we are given the truncation set explicitly. They propose an alternative to the likelihood-based approach of \cite{daskalakis2018efficient} that is given by an explicit formula.

This line of work is motivated by Stein's lemma (sometimes also called Stein's identity; based on work by Charles Stein \cite{Stein:Steinsmethod}), which states that for any real-valued random variable $Y$ we have
\begin{equation}\label{EQ:INTRO:Steinsidentity}
    \mathbb{E}_Y[f'(Y) - \sigma^{-2}(Y-\mu)f(Y)] = 0 \text{ for all $f \in \mathcal{F}$} \quad \Longleftrightarrow \quad Y \sim \mathcal{N}(\mu,\sigma^2),
\end{equation}
where $\mathcal{F}$ is the class of bounded, continuous and piecewise continuously differentiable functions for which $\mathbb{E}_{\mathcal{N}(\mu,\sigma^2)}[|f'|] < \infty$.
For a proof, see \cite[Lemma 2.1]{ChenGoldsteinShao:Steinmethodbook}.
The direction from right to left uses Gaussian integration by parts, which is also a key ingredient in our proof (see \Cref{LEM:preliminaries:Gaussianintegrationbyparts} for a formal proof).
The crucial point is that evaluating the left-hand side of \eqref{EQ:INTRO:Steinsidentity} allows us to infer something about the distribution (e.g.\ if we check that $\mathbb{E}[f'(Y) - Yf(Y)] = 0$ for all $f \in \mathcal{F}$, then we can conclude that $Y \sim \mathcal{N}(0,1)$).
The idea of Stein's method of moments is to relax this by only checking finitely many specific test functions, and to draw conclusions only within the parametric family we are estimating from.

More precisely, consider the problem of estimating the parameters of $\mathcal{N}(\mu_0, \sigma_0^2)$ (we consider the one-dimensional setting here just for simplicity).
We want to find functions $f_1, \ldots, f_\ell \in \mathcal{F}$ such that
\begin{equation}\label{EQ:INTRO:Steinsmethod}
    \mathbb{E}_{Y \sim \mathcal{N}(\mu_0, \sigma_0^2)}[f_i'(Y) - \sigma^{-2}(Y-\mu)f_i(Y)] = 0 \quad \forall i \in \{1, \ldots, \ell\} \quad \Longleftrightarrow \quad (\mu, \sigma^2) = (\mu_0, \sigma_0^2).
\end{equation}
Note that the direction from right to left is \eqref{EQ:INTRO:Steinsidentity}; the other direction shows that the test functions $f_i$ \emph{identify} the parameters uniquely.
This approach, using empirical moments, is called Stein's method of moments \cite{EbnerFischerGauntPickerSwan:Steinsmethodofmoments}, where $(\mathcal{A}_{\mu, \sigma^2}f)(x) = f'(x) - \sigma^{-2}(x-\mu)f(x)$ is called the \emph{Stein operator}.\footnote{This also works more generally for estimating the parameter $\theta_0$ among a family of distributions $p_\theta$ for $\theta \in \Theta$ as long as we can find an operator satisfying an analogue of \eqref{EQ:INTRO:Steinsmethod}.}
This has been used to design estimators for $(\mu, \sigma^2)$.
The idea is to compute $\mathbb{E}_{\mathcal{N}(\mu_0, \sigma_0^2)}[\mathcal{A}_{\mu, \sigma^2} f_i]$ symbolically with variables $\mu$ and $\sigma^2$ for the test functions $f_1, \ldots, f_\ell$, set this to zero and solve the corresponding equations for $\mu$ and $\sigma^2$.
To summarize, Stein's method of moments works in three steps:
\begin{enumerate}[noitemsep]
    \item First, we use the right-to-left direction of \eqref{EQ:INTRO:Steinsidentity} to establish that the right-to-left direction of \eqref{EQ:INTRO:Steinsmethod} holds for the class of functions $\mathcal{F}$.
    \item Second, we define test functions $f_1, \ldots, f_\ell \in \mathcal{F}$ that establish identifiability (i.e.\ the left-to-right direction of \eqref{EQ:INTRO:Steinsmethod}).
    \item Third, we then solve the empirical version of $\mathbb{E}_{\mathcal{N}(\mu_0, \sigma_0^2)}[\mathcal{A}_{\mu, \sigma^2} f_i] = 0$ for $\mu$ and $\sigma^2$ and argue that this is a good estimator of the parameters.
\end{enumerate}

The paper \cite{FischerGauntSwan:Steinsmethodfortruncated} generalizes this to the truncated setting.
They define the following operator (where $\phi_{\mu, \Sigma,S}$ denotes the now multivariate density of $\mathcal{N}(\mu, \Sigma)|_S$)
\[
    (\mathcal{A}_{\mu, \Sigma, S}f)(x) = \frac{\nabla(f(x)\phi_{\mu, \Sigma,S}(x))}{\phi_{\mu, \Sigma,S}(x)} = \begin{cases} \nabla f(x) - \Sigma^{-1} (x - \mu) f(x) &x \in S\\ 0 &x \not\in S \end{cases}.
\]
The first step now follows again from Gaussian integration by parts as long as we restrict the function class $\mathcal{F}$ to only include functions that \emph{are zero on the boundary of $S$} (such that the boundary terms in integration by parts vanish). That is, all the test functions we want to use need to vanish on $\partial S$.
For the second and third step, they show in \cite[Theorem 2.5]{FischerGauntSwan:Steinsmethodfortruncated} that, given two particular such test functions $f_1: \R^d \to \R$ and $f_2: \R^d \to \R^d$ (note that the second function is vector-valued) satisfying some constraints, solving the equations $\frac{1}{n}\sum_{j=1}^n (\mathcal{A}_{\mu, \Sigma, S} f_i)(X_j) = 0$ for $\mu$ and $\Sigma$ yields an estimator $(\hat{\mu}_n, \widehat{\Sigma}_n)$ that asymptotically recovers $(\mu_0, \Sigma_0)$ (where $X_1, \ldots, X_n$ are samples from $\truncatedGauss{\mu_0}{\Sigma_0}{S}$).

Compared to the line of work on truncated learning \cite{daskalakis2018efficient, kontonis2019efficient, lee2024efficient, liu2026fast}, a few things are different:
Most importantly, their construction of test functions requires an explicit description of $\partial S$ (to construct their test functions), whereas already \cite{daskalakis2018efficient} require only membership-oracle access to $S$. Consequently, it is unclear how to apply their approach when $S$ is unknown, i.e.\ the setting of \cite{kontonis2019efficient, lee2024efficient, liu2026fast} that we are interested in.
In particular, if we don't know $S$, then we cannot construct their test functions (which they need explicitly for their algorithm).
Additionally, \cite{FischerGauntSwan:Steinsmethodfortruncated} do not give finite-sample guarantees; all their statements are asymptotic (almost sure consistency and asymptotic normality).

\subsection{High-level overview of our approach}

In this paper, we overcome these difficulties to bridge the gap between the use of Stein's method of moments for the case where we explicitly know the set and get asymptotic guarantees, and the setting where we do not know the set and want computationally efficient finite-sample algorithms.
As in Stein's method of moments, we use Gaussian integration by parts to get that for any function $f$ that is zero on $\partial S$ we have 
\begin{equation}\label{EQ:INTRO:integrationbyparts}
    \mathbb{E}_{Y \sim \truncatedGauss{\mu}{\Sigma}{S}}[\nabla f (Y) - \Sigma^{-1}(Y-\mu)f(Y)] = 0.
\end{equation}
On a very high level, our approach is still inspired by Stein's method of moments:
The intuition is again that we want to enforce \eqref{EQ:INTRO:integrationbyparts} for some $f$ and solve it for $\mu$ and $\Sigma$.
However, as opposed to Stein's method of moments, we do not explicitly choose test functions $f_i$ (as we cannot construct their test functions for an unknown truncation set).
Instead, we bypass the second step in Stein's method of moments and set up a system that directly recovers the parameters without explicitly constructing a test function.

More precisely, we add constraints like \eqref{EQ:INTRO:integrationbyparts} to our system for all suitable \emph{low-degree} polynomials~$f$.
Choosing only low-degree $f$ ensures that we can still solve the system efficiently.
As \eqref{EQ:INTRO:integrationbyparts} only works for functions that are zero on $\partial S$, to ensure feasibility, we cannot just take every low-degree $f$.
Instead, we add a variable $p \in \R[x]_{\leq \bvd{S}}$ to the system and then only consider $f$ of the form $f= \tilde{f} \cdot p$, which ensures feasibility.
For the existence of such a low-degree $p$ we crucially use that there is a \emph{low-degree polynomial} that is zero on the boundary of $S$ (which is guaranteed by the assumption that $\bvd{S}$ is bounded).
Also note that we do not have an explicit list of test functions since $p$ is a \emph{variable} in our system.

In the end, our proof uses \eqref{EQ:INTRO:integrationbyparts} for one specific choice of $\tilde{f}$, but this function involves the true parameters (as well as the unknown boundary vanishing polynomial), so we do not have access to that function in the algorithm (as would be needed for the approach by \cite{FischerGauntSwan:Steinsmethodfortruncated}).
By adding a constraint for all $\tilde{f} \cdot p$, we can however still ensure that \eqref{EQ:INTRO:integrationbyparts} holds for this particular choice and then use it in the analysis.
One can think of this as making the choice of test function implicit.

While we cannot show that we recover a $p$ that is indeed zero on $\partial S$ (in fact, we show in \Cref{sec:discussion:learning-set} that this is in general not true), we show that any solution to our system does recover the correct parameters.
This shows that the \emph{low-degree} moments of the truncated distribution are sufficient for identifiability of the untruncated distribution.
The fact that this only needs low-degree moments is what allows for an efficient algorithm.

\subsection{Comparison with the approach by \texorpdfstring{\cite{lee2024efficient}}{[LMZ24]}}\label{SEC:INTRO:comparisonwithLMZ24}
The previous best known algorithm for the setting of unknown truncation is the one by \cite{lee2024efficient}, which for general sets has time and sample complexity $d^{\poly(1/\varepsilon)}$.
In this section, we want to discuss the relation between our approach and their approach and explain how we are able to get polynomial time algorithms.
\cite{lee2024efficient} use Gaussian surface area as their complexity measure.
Our complexity measure (the boundary vanishing degree) is a refinement of Gaussian surface area, meaning that for any set $S \subseteq \R^d$ we have $\GSA{S} \leq O(\bvd{S})$ (see \Cref{LEM:discussion:GSAandBVD}).
For example, sets with constant boundary vanishing degree also have constant Gaussian surface area (the converse is not true however: sets with constant Gaussian surface area can have large or even infinite boundary vanishing degree).
However, even if we restrict to classes with constant boundary vanishing degree, it seems hard to get a better runtime using the approach by \cite{lee2024efficient}.

The main obstacle is that they learn an approximation of the set $S$ by a reduction to agnostic learning.
The runtime to solve the agnostic learning problem is $d^{\poly(\ell)}$, where $\ell$ is the degree of a polynomial that $\varepsilon$-approximates the indicator function of the set $S$.
For general agnostic learning with respect to the Gaussian distribution, this runtime is known to be essentially optimal in the SQ model \cite{DKPZ21}.
The reason they get a dependence on $\varepsilon$ in the exponent is that this degree $\ell$ inherently depends on $\varepsilon$.
For example, for halfspaces the degree is $\Theta(1/\varepsilon^2)$ \cite{Ganzburg2008,DiakonikolasKaneNelson:optimallearningofhalfspaces}, for degree-$k$ PTFs it is $\tilde{\Theta}(k^2/\varepsilon^2)$ \cite{KlivansODonnellServedio:Gaussiansurfacearea,Kane2011,DKPZ21,pesenti2026agnostic}.\footnote{These results are the degree needed for approximations in $L_1$. \cite{lee2024efficient} even need $L_2$ approximability, which is harder, so the degree can only be larger. \cite{lee2025smoothed} have improved this to approximations in $L_1$ by non-negative polynomials, which again needs a degree that is at least as large as what is stated here.}
In particular, as $\varepsilon \to 0$ we also need to have $\ell \to \infty$ and hence it is not clear how to use this approach to get a runtime that is polynomial in both $d$ \emph{and} $\varepsilon$.
This remains true even if we make the stronger assumption that the set has constant boundary vanishing degree (as opposed to just assuming it has constant Gaussian surface area; for example for the sets mentioned above, GSA and BVD are the same up to constants).
On the other hand, our approach does not rely on learning the set.
Given the objects we compute in our algorithm, it even seems hard to get an approximation to the set (we elaborate on this in \Cref{sec:discussion:learning-set}).

We would like to highlight an important distinction between these two approaches:
While both our approach and the one by \cite{lee2024efficient} use polynomials as an important ingredient for the algorithm and proof, there is a conceptual difference that allows us to get polynomial time algorithms.
On a high level, for both approaches, the runtime is exponential in the degree of the polynomials that are needed.
For \cite{lee2024efficient}, this degree is the degree needed to $\varepsilon$-approximate the indicator of the set $S$. This is an approximation theory question and as explained above, the degree needed depends on $\varepsilon$, which is the reason for their exponential dependence on $1/\varepsilon$.

On the other hand, our approach uses polynomials to describe the complexity of the (boundary of the) set $S$ by a polynomial \emph{exactly}.
In particular, the degree that is needed for this has nothing to do with the accuracy $\varepsilon$ we want to achieve and hence we do not get an exponential dependence on $1/\varepsilon$.
For example, the boundary vanishing degree of halfspaces is $1$ and that of degree-$k$ polynomial threshold functions is at most $k$.
For us, $\varepsilon$ only comes in when approximating low-degree moments of the truncated distribution, which we then use to set up a system that allows us to recover the parameters.

\subsection{Related works}\label{SEC:INTRO:relatedworks}

\paragraph{Further work on Stein's method of moments.}
Several other works use Stein identities for estimation under truncation.
\cite{Fischer:Steinsmethodunknownrectanglediscrete} extends Stein's method of moments to discrete distributions on~$\Z^d$ and shows that, when the truncation set is an axis-aligned rectangle, their approach also works when this rectangle is unknown. However, their result is restricted to these specific truncation sets.
In a related line of work, \cite{WilliamsLiu:Steinsmethodapproximate} (building on truncated score matching \cite{LiuKanamoriWilliams:truncatedscorematching}) remove the need for a closed-form description of $\partial S$ by relaxing Stein's identity so that it only holds approximately, which allows constructing suitable test functions from a finite set of samples from $\partial S$. Such boundary samples are, however, not directly available even in the setting of \cite{daskalakis2018efficient}, and not at all when $S$ is unknown.

\paragraph{Truncated linear regression.}
An adjacent line of work covers linear regression from truncated samples.
The starting point of this line of work is \cite{DaskalakisGouleakisTzamosZampetakis:regressionfirstpaper}, who, under certain assumptions, give a statistically efficient algorithm for linear regression when the samples $(x,y)$ are only observed when $y \in S$ for some known set $S$ (here $x \in \R^d$, $y = {w^*}^\top x + v$, where $w^*$ is the regression vector we want to estimate and $v \sim \mathcal{N}(0,1)$). When $S$ is a union of finitely many intervals they give a computationally efficient algorithm as well.
Still with a known truncation set, this has been extended to different regression models \cite{IlyasZampetakisDaskalakis:regressiondifferentmodels}, the sparse setting \cite{DaskalakisRohatgiZampetakis:regressionsparsesetting} and unknown noise variance \cite{DaskalakisStefanouYaoZampetakis:regressionunknownnoisevariance}.
The setting where the truncation set is unknown has also been studied.\footnote{By the same impossibility result for learning the parameters under an unknown and arbitrary truncation set \cite{daskalakis2018efficient}, some assumptions on the truncation set are needed here as well.}
For Gaussian features, \cite{lee2024efficient} give an algorithm with runtime (and sample complexity) $d^{\poly(1/\varepsilon)}$ even when the features and responses are jointly truncated to a set with bounded Gaussian surface area (and polynomial runtime if the truncation set is a halfspace or an axis-aligned rectangle).\footnote{Using the same reduction as \cite{lee2024efficient}, our result also implies algorithms for truncated linear regression: If the truncation set has BVD $k$ (and constant mass), we can solve the regression problem as in \cite[Section 3.5]{lee2024efficient} in time and sample complexity $d^{O(k)}/\varepsilon^2$.}
More recently, assuming only subgaussian features, it has been shown how to achieve $\poly(d, 1/\varepsilon)$ sample and time complexity for an unknown truncation of the responses to a union of polynomially many intervals \cite{KouridakisMehrotraKalavasisCaramanis:regressionunknownset}.

\paragraph{Further results on truncated learning.}
Ideas from truncated learning have been applied to get differentially private estimators of exponential family distributions in the untruncated setting~\cite{zampetakis2025private}.
Furthermore, there is recent work on mean testing under truncation~\cite{canonne2025gaussian,wang2026mean} and on detecting truncation~\cite{de2023testing, de2024detecting}.
Parameter estimation under truncation has also been studied over the hypercube \cite{FotakisKalavasisTzamos:truncationoverhypercube} and for simple mixtures of two Gaussian distributions when the covariance matrix is known \cite{NagarajanPanageas:truncationmixture}.
Finally, \cite{lee2025smoothed} study smoothed analysis for learning from positive samples. Their techniques also allow them to improve upon \cite{lee2024efficient} regarding what kind of polynomial approximation of the truncation set we need to be able to get (their runtime still stays $d^{\poly(1/\varepsilon)}$, but slightly extends for which sets it works).\footnote{In a bit more detail, \cite{lee2024efficient} need that the set is approximable in $L_2$ (which bounded GSA guarantees), whereas \cite{lee2025smoothed} relax this to being approximable by non-negative polynomials in $L_1$.}

\section{Technical Overview}\label{SEC:TO}
In this section, we give an overview of the proof of our main result, \Cref{THM:main:informal}.
That is, we want to show how we can, given samples $X_1, \ldots, X_n \sim \truncatedGauss{\mu}{\Sigma}{S}$, recover the parameters $\mu$ and $\Sigma$ up to TV-error $\varepsilon$.
We assume that $\bvd{S} \leq k$ as well as $\Gauss{\mu}{\Sigma}(S) \geq \Omega(1)$ and we want to show that $d^{O(k)}/\varepsilon^2$ samples and time are sufficient.

Our proof is structured into three steps:
In \Cref{SEC:TO:identifiabilityexactmoments}, we argue that the first $O(\bvd{S})$ moments are information-theoretically sufficient to recover the parameters. This leaves open two questions: How do we make the algorithm efficient? And how do we make it work when we only have approximations to the moments?
In \Cref{SEC:TO:recoveryexactmoments}, we address the first question and show how we turn the information-theoretic argument into an algorithm that can recover the parameters given the exact moments.
In \Cref{SEC:TO:recoveryfinitesamples}, we address the second question, i.e.\ we show how to make the algorithm work given only finitely many samples. All together, this will prove \Cref{THM:main:informal}.

\subsection{Identifiability based on exact moments}\label{SEC:TO:identifiabilityexactmoments}
Denote by $\phi_{\mu, \Sigma}$ the Gaussian density and let $s_j(x) \coloneqq (\Sigma^{-1}(x-\mu))_j$.
As we discussed in \Cref{SEC:INTRO:Steinsmethod}, one of the main observations needed for our proof is Gaussian integration by parts, namely that for any differentiable function $g$ that is $0$ on the boundary (and satisfies some regularity conditions), we have
\[
    \mathbb{E}_{X \sim \truncatedGauss{\mu}{\Sigma}{S}}[g(X)s_j(X)] = - \frac{\int_S g(x) \cdot (\partial_j \phi_{\mu, \Sigma})(x) \mathrm{d}x}{\Gauss{\mu}{\Sigma}(S)} = \frac{\int_S (\partial_j g)(x) \cdot \phi_{\mu, \Sigma}(x) \mathrm{d}x}{\Gauss{\mu}{\Sigma}(S)} = \mathbb{E}_{X \sim \truncatedGauss{\mu}{\Sigma}{S}}[(\partial_j g)(X)].
\]
Generalizing this, we get that for any (differentiable) $f: \R^d \to \R$ we have (since $fg$ also vanishes on $\partial S$)
\begin{equation}\label{EQ:TO:integrationbyparts}
    \mathbb{E}_{X \sim \truncatedGauss{\mu}{\Sigma}{S}}[f(X)g(X)s_j(X) - \partial_j(fg)(X)] = 0.
\end{equation}
So far, this is all (more or less) already present in \cite{FischerGauntSwan:Steinsmethodfortruncated} (see \Cref{SEC:INTRO:Steinsmethod} for more details).
In this equation, we can choose $f$ freely and our goal is to set up a system that can recover $s_j$ (if we had $s_j$ as a polynomial, then we can recover the $j$-th row of $\Sigma^{-1}$ as well as $-(\Sigma^{-1}\mu)_j$ as these are the coefficients of the $x_i$ and the constant coefficient in $s_j$ respectively; thus recovering $s_j$ for every $j$ will be sufficient).

Our crucial insight now is the following:
If we think of $g$ as a low-degree polynomial (which is guaranteed to exist by the definition of the BVD; in fact this is exactly what motivates using BVD as a complexity measure), then we can transform \eqref{EQ:TO:integrationbyparts} into a polynomial system whose solution (hopefully) recovers~$s_j$.
That is, we set up the following system, where we replace the unknowns $g$ and $s_j$ by variables $p$ and $a_j$,\footnote{In our proof we use one system per coordinate $j$ and thus a potentially different $p$ for every coordinate. This is mostly for convenience in the analysis and we could as well set up one system with only one $p$ and the constraints for all~$j$. By using one system per coordinate, the Gaussian integration by parts step would also work with constant degree for axis-aligned rectangles (for which there are already polynomial time algorithms). However, our entire algorithm still does not run in polynomial time as a preconditioning step in our algorithm does not preserve an axis-aligned rectangle. We elaborate on this in \Cref{REM:preliminaries:axisalignedrectangles}.}
\begin{equation}\label{EQ:TO:QP}
    \begin{aligned}
    &\text{Find $p \in \R[x]_{\leq k}$ and $a_j \in \R[x]_{\leq 1}$ such that $\gaussLP{p}{2}{d}=1$ and}\\
    &\qquad\mathbb{E}_{X \sim \truncatedGauss{\mu}{\Sigma}{S}}\bracket*{\tilde{f}(X)p(X)a_j(X) - \partial_j (\tilde{f}p)(X)} = 0\\
    &\text{for all polynomials $\tilde{f}$ of degree at most $3 k+1$.}
    \end{aligned}
\end{equation}
This is feasible for $p = g$ for the boundary vanishing polynomial $g$ (normalized so that it satisfies ${\gaussLP{g}{2}{d} = 1}$) and $a_j = s_j$.
In fact, introducing this variable $p$ is exactly what allows us to implicitly use all $p \cdot \tilde{f}$ as test functions even though we do not have access to a boundary vanishing polynomial $g$.
The constraint $\gaussLP{p}{2}{d}=1$ is just a normalization, which we only need to ensure $p \not\equiv 0$.\footnote{For the norm we need to choose something that we can efficiently compute, such as the (standard) Gaussian $L_2$-norm.}

Fix a solution $(p,a_j)$ of \eqref{EQ:TO:QP}.
To determine for which $\tilde{f}$ we should apply \eqref{EQ:TO:QP} to relate $a_j$ and $s_j$, we want to connect the constraints in \eqref{EQ:TO:QP} to \eqref{EQ:TO:integrationbyparts}.
Comparing these two equalities, if we choose an $f$ in \eqref{EQ:TO:integrationbyparts} and an $\tilde{f}$ in \eqref{EQ:TO:QP} in such a way that $f \cdot g = \tilde{f} \cdot p$, then we get a relation between $a_j$ and $s_j$ (as all the other terms are the same then).
In order to do so, consider a function that is both a multiple of our boundary vanishing polynomial $g$ and the solution $p$ of \eqref{EQ:TO:QP}, i.e. $h \cdot g \cdot p$ for some $h$ to be chosen later.
If we choose $f = h \cdot p$ in \eqref{EQ:TO:integrationbyparts} and $\tilde{f} = h \cdot g$ in \eqref{EQ:TO:QP}, then we ensure that $f \cdot g = \tilde{f} \cdot p = h \cdot g \cdot p$.
More formally, this implies
\[
    \mathbb{E}_{X \sim \truncatedGauss{\mu}{\Sigma}{S}}[(h \cdot p)(X) g(X) s_j(X)] \overset{\eqref{EQ:TO:integrationbyparts}}{=} \mathbb{E}_{X \sim \truncatedGauss{\mu}{\Sigma}{S}}[\partial_j(hpg)(X)] \overset{\eqref{EQ:TO:QP}}{=} \mathbb{E}_{X \sim \truncatedGauss{\mu}{\Sigma}{S}}[(h \cdot g)(X) p(X) a_j(X)].
\]
Rearranging this we get
\begin{equation}\label{EQ:TO:combineintegrationbypartandQP}
    \mathbb{E}_{X \sim \truncatedGauss{\mu}{\Sigma}{S}}[(h \cdot p \cdot g)(X) (a_j-s_j)(X)] = 0.
\end{equation}
This is already progress: If we did not have the expectation then this would imply that $a_j = s_j$.
To get this also in expectation we now use the following fact: Any non-zero polynomial is equal to zero only on a set of (Lebesgue) measure zero.
So, if we had a non-negative polynomial in the expectation, then this would imply that it needs to be the zero polynomial (otherwise the expectation would be strictly positive).
We can enforce non-negativity by choosing $h = p \cdot g \cdot (a_j - s_j)$.
Using this choice in \eqref{EQ:TO:combineintegrationbypartandQP}, we get that
\[
    \mathbb{E}_{X \sim \truncatedGauss{\mu}{\Sigma}{S}}[(p \cdot g \cdot (a_j - s_j))^2(X)] = 0
\]
and thus by the previous argument $p \cdot g \cdot (a_j - s_j)$ and thus $a_j - s_j$ is the zero polynomial (since by assumption neither $p$ nor $g$ are).
In summary, for any solution to \eqref{EQ:TO:QP} we need to have $a_j = s_j$.

In the proof above, we used $h \cdot p$ in \eqref{EQ:TO:integrationbyparts} and $h \cdot g$ in \eqref{EQ:TO:QP}. The former is not a problem at all since \eqref{EQ:TO:integrationbyparts} holds for all functions $f$.
For the latter, note that $h \cdot g$ is unknown to us, so we cannot use it explicitly as a test function.
However, the key idea of our system is that we can ensure that \eqref{EQ:TO:QP} holds for this (unknown) choice by enforcing that it holds for \emph{all} low-degree polynomials and then we can use it in the analysis (note that our choice $h \cdot g$ is indeed a polynomial of degree at most $3k+1$).
Furthermore, we note that the variables in the system \eqref{EQ:TO:QP} are the coefficients of the polynomials $p$ and $a_j$ and if we also write $\tilde{f}$ in the constraints in terms of its coefficients, then we can see that the coefficients of \eqref{EQ:TO:QP} are determined by the moments up to degree $4k+2$ of $\truncatedGauss{\mu}{\Sigma}{S}$.

We remark that we only showed that $a_j = s_j$, but we did not argue whether $p$ is zero on the boundary (which is the important condition that $g$ satisfies).
First of all, we do not need that in the proof.
By introducing $p$ as a variable, we ensure that \eqref{EQ:TO:QP} is feasible and then all we need is that the constraints of that system are satisfied.
And intuitively, the reason why we can conclude something about $a_j$ but not about $p$ is that the derivative terms do not involve $a_j$ or $s_j$.
That is, we can relate the expression involving the (unknown) $s_j$ (and $g$) to a different term that does not involve $s_j$, which is then the same that appears in \eqref{EQ:TO:QP}, which we can then again relate to $a_j$ (note that by the structure of integration by parts, making the derivative terms equal directly also ensures that the terms in front of $s_j$ and $a_j$ are the same).
Recovering $g$ seems harder as for example relating it to $p$ in \eqref{EQ:TO:QP} in the way we did for $s_j$ does not work (the derivative term involves $g$ so we do not get an expression without $g$ by \eqref{EQ:TO:integrationbyparts}).
Indeed, solutions to \eqref{EQ:TO:QP} do not even need to be 0 on the entire boundary of $S$.
We elaborate on this in \Cref{sec:discussion:learning-set}.\footnote{If the truncation set is convex, then we are able to show that a $p$ that is a solution to the system for all $j$ is zero on $\partial S$, but this involves a different clever choice for $\tilde{f}$ in \eqref{EQ:TO:QP} and does not work via relating it to \eqref{EQ:TO:integrationbyparts} or $g$.}

On a very high level, our contribution in this part is to turn the identity \eqref{EQ:TO:integrationbyparts} from \cite{FischerGauntSwan:Steinsmethodfortruncated} into a system that is determined by low-degree moments of the distribution that allows us to \emph{recover} the term $s_j$ appearing in \eqref{EQ:TO:integrationbyparts} given only the low-degree moments of the distribution.
In the remaining parts, we will show how we can in fact turn this insight into an efficient algorithm that also works when only given finitely many samples from $\truncatedGauss{\mu}{\Sigma}{S}$.

\subsection{Efficient recovery based on exact moments}\label{SEC:TO:recoveryexactmoments}
A first problem that we need to address is that even if we have the exact moments, we cannot efficiently solve the system \eqref{EQ:TO:QP} as it is a \emph{quadratic} system: It contains the product of the variables $p$ and $a_j$.
One of our technical contributions is to modify the system \eqref{EQ:TO:QP} to make it linear.
More precisely, we can instead solve the following \emph{linear} system
\begin{equation}\label{EQ:TO:LP}
    \begin{aligned}
    &\text{Find $p \in \R[x]_{\leq k}$ and $q \in \R[x]_{\leq k+1}$ such that $\gaussLP{p}{2}{d}=1$ and}\\
    &\qquad\mathbb{E}_{X \sim \truncatedGauss{\mu}{\Sigma}{S}}\bracket*{\tilde{f}(X)q(X) - \partial_j (\tilde{f}p)(X)} = 0\\
    &\text{for all polynomials $\tilde{f}$ of degree at most $3 k+1$.}
    \end{aligned}
\end{equation}
Again, this system is feasible for $p = g$ and $q = g \cdot s_j$.
The only difference to \eqref{EQ:TO:QP} is that we replaced the problematic quadratic term $p \cdot a_j$ by a new variable $q$.
Fix again any solution $(p,q)$ of \eqref{EQ:TO:LP}.
In the same way as we concluded $p \cdot s_j \equiv p \cdot a_j$ before, we can conclude that $p \cdot s_j \equiv q$ (now using the choice $\tilde{f} = g^2 (q-ps_j)$).
By polynomial division, we get that $s_j \equiv q / p$ and hence, solving \eqref{EQ:TO:LP} (which we can do efficiently as it is now linear in the coefficients of $p$ and $q$) is sufficient to recover $s_j$ (as before the coefficients of \eqref{EQ:TO:LP} are determined by the moments of $\truncatedGauss{\mu}{\Sigma}{S}$ up to degree $4k +2$).

In \Cref{SEC:discussion:beyond-Gaussian} we show that this part of our proof can be extended to distributions with rational logarithmic derivatives (however, whether this can be turned into a finite-sample algorithm remains unclear).

\subsection{Efficient recovery based on approximate moments}\label{SEC:TO:recoveryfinitesamples}
It remains to argue what happens if we are only given finitely many samples ${X_1, \ldots, X_n \sim \truncatedGauss{\mu}{\Sigma}{S}}$.
Given these samples, we can compute approximations to the moments that appear in \eqref{EQ:TO:LP}.
The main obstacle that remains to turn the proof above for exact moments into one for approximate moments is that the conclusion in the end will be that $p \cdot s_j - q$ is small in expectation, meaning that $p \cdot s_j$ and $q$ are close on the samples from the truncated distribution.
If this is not zero anymore (as before), then we cannot use polynomial division.
We would like to argue that $p \cdot s_j$ and $q$ are also close as polynomials (e.g.\ in terms of their coefficients or more generally in some norm that is independent of $\mu$, $\Sigma$ and $S$).
For this, we use \emph{anti-concentration}, that is, a polynomial cannot have large coefficients while being small on many samples (in particular, it cannot be that $p \cdot s_j$ and $q$ are very different polynomials that are just both small on the samples).

More precisely, given $\eta$-approximations to the low-degree moments (for $\eta$ to be chosen later), by solving an analogous system to \eqref{EQ:TO:LP}, we can get polynomials $p$ and $q$ such that\footnote{The reason we get a $2^{O(k)}$ term here is that we use Cauchy--Schwarz and Gaussian hypercontractivity to split terms like $\gaussLP{\tilde{f}q}{2}{d}$ into a product of $\gaussLP{\tilde{f}}{2}{d}$ and $\gaussLP{q}{2}{d}$.}
\begin{equation}\label{EQ:TO:guarantessonsolutiontosystem}
    \mathbb{E}_{X \sim \truncatedGauss{\mu}{\Sigma}{S}}\bracket*{g^2(X)(p(X)s_j(X) - q(X))^2} \leq \eta \cdot 2^{O(k)}\cdot \gaussLP{p s_j -q}{2}{d}.
\end{equation}
To conclude that $p s_j - q$ is small, we now use anti-concentration.
More precisely, by Carbery--Wright, with probability at least $1/2$ over the truncated Gaussian, we have
\begin{equation}\label{EQ:TO:CarberyWright}
    |g(X)| \geq \paren*{\frac{\Omega(1)}{k}}^k \quad \text{and} \quad |p(X)s_j(X) - q(X)| \geq \paren*{\frac{\Omega(1)}{k}}^{k+1} \cdot \norm{p s_j - q}_{L_2(\Gauss{0}{I_d})}.
\end{equation}
We remark that throughout this section we still assume that $\mathcal{N}(\mu, \Sigma)(S) \geq \alpha_0$ for some constant $\alpha_0 = \Theta(1)$. We use this here to relate the probability under $\truncatedGauss{\mu}{\Sigma}{S}$ to the probability under $\mathcal{N}(\mu, \Sigma)$.
Furthermore, our algorithm includes a preconditioning step that allows us to move between the norms under $\mathcal{N}(\mu, \Sigma)$ and $\mathcal{N}(0,I_d)$ without changing the final asymptotic sample and time complexity.
Using \eqref{EQ:TO:CarberyWright} we now get that
\[
     \mathbb{E}_{X \sim \truncatedGauss{\mu}{\Sigma}{S}}\bracket*{g^2(X)(p(X)s_j(X) - q(X))^2} \geq \frac{1}{2} \cdot \paren*{\frac{\Omega(1)}{k}}^{4k + 2} \cdot \norm{p s_j - q}_{L_2(\Gauss{0}{I_d})}^2.
\]
Combining this with \eqref{EQ:TO:guarantessonsolutiontosystem} we get
\[
    \norm{p s_j - q}_{L_2(\Gauss{0}{I_d})} \leq k^{O(k)} \cdot \eta.
\]
We now recover an approximation to $s_j$ by computing $\hat{s}_j = \arg\min_{r \in \R[x]_{\leq 1}}\gaussLP{p r-q}{2}{d}$.
We then show that this implies that $s_j$ and $\hat{s}_j$ are close (again using anti-concentration) and by a short computation, we conclude that the parameters are coordinate-wise $(k^{O(k)} \cdot \eta)$-close and thus the TV-distance is at most ${k^{O(k)} \cdot \eta \cdot d}$.
By choosing $\eta = \frac{\varepsilon}{d} \cdot k^{-\Omega(k)}$, this is at most $\varepsilon$.
Estimating all degree-$O(k)$ polynomials up to accuracy $\eta$ needs $d^{O(k)}/\eta^2$ samples (as the space of these polynomials has dimension $d^{O(k)}$).
Thus, the sample complexity needed is
\[
    n \geq \Omega(d^{O(k)} \cdot k^{O(k)}/\varepsilon^2).
\]

This is almost the sample complexity from \Cref{THM:main:informal}.
It only remains to argue how we can remove the term $k^{O(k)}$.
To get this improvement, in the proof in \Cref{SEC:finitesamples}, we do not use Carbery--Wright.
Instead we discard samples outside a ball.
On this ball we can then obtain stronger anti-concentration using a Remez-type inequality (see \Cref{LEM:generalcovariance:compactremez}), giving a dependence $d^{O(k)}$ instead of $(dk)^{O(k)}$ on $d$ and $k$, which then shows the sample complexity as in \Cref{THM:main:informal}.
Crucially, we do this in a way that ensures that the mass and the BVD do not change by a lot (more precisely, the BVD increases by at most $2$ and we can ensure that the mass is still at least half of what it was before).
As a summary, the above argument shows that using $d^{O(k)}/\varepsilon^2$ samples suffices to recover the parameters.
Since the system we set up is a \emph{linear} system of size $d^{O(k)}$ with some norm constraints, we can solve it in polynomial time in its size (using singular value decomposition), which shows that our algorithm runs in time $d^{O(k)}/\varepsilon^2$ (see \Cref{SEC:generalcovariance:implementation} for more details).

On a high level, our technical contributions in this section are to use anti-concentration to show that our proof also works in the finite-sample regime and then to additionally truncate the samples  to a ball, which allows us to conclude \Cref{THM:main:informal} using a stronger anti-concentration result than what we could use without restricting to this ball.

\section*{Acknowledgments}
This research was supported by the Swiss National Science Foundation (SNSF), grant no. 10004947.
We thank David Steurer for valuable discussions throughout this project. 

\section[AI methodology]{AI methodology\texorpdfstring{\protect
}{}}\label{SEC:AImethodology}

\begin{flushleft}
\renewcommand{\arraystretch}{1.3}
\begin{tabular}{@{}l@{\qquad}c@{}}
\textbf{Activity} & \textbf{AI used} \\
Asking the research question & No \\
Coming up with the approach & Yes \\
Proof development & Yes \\
Writing and exposition & Yes \\
Checking for bugs & Yes \\
Other supporting tasks & Yes \\
\end{tabular}
\end{flushleft}

\begin{sloppypar}
\paragraph{Details (elaborating on the points above).}
We used ChatGPT 5.6 Sol, ChatGPT 6 Astra, ChatGPT 6.1 Sol and Claude Opus 5.5 extensively while preparing this paper. The most notable contribution of AI towards this paper is the following: Motivated by recent works on truncated learning (in particular \cite{lee2024efficient,liu2026fast} that showed that polynomial time algorithms are possible for restricted classes) we wanted to understand to what extent these results can be generalized and for which classes polynomial time algorithms are possible. In July 2026, we used ChatGPT 5.6 Sol Ultra to understand this question. Over a few iterations, it then came up with the definition of boundary vanishing degree and the proof strategy we use in our paper.
After checking and understanding these arguments, we realised that the approach is based on and motivated by the one used in \cite{FischerGauntSwan:Steinsmethodfortruncated}.
While the model mentioned this paper, these connections, which we discuss in \Cref{SEC:INTRO:Steinsmethod}, were not properly identified by the model.
Other than this particular contribution, we used AI in general for proof development and also to improve our technical analysis and result (e.g.\ for reducing the dependence on the BVD $k$ from $(dk)^k$ to just $d^k$ as discussed in \Cref{SEC:TO:recoveryfinitesamples}).
Finally, we used AI to help write the paper.
However, we often found that it emphasized less important technical details that make it hard to understand the main ideas of the proof.
Hence, we only used it to a limited extent for writing and when we did, we gave it very close iterative guidance on what to focus on.
\end{sloppypar}

\section{Discussion and open questions}\label{SEC:discussion}

\subsection{Learning the truncation set and its boundary vanishing polynomial}\label{sec:discussion:learning-set}
The approaches of \cite{kontonis2019efficient,lee2024efficient} use an approximation of the truncation set, or a weighted indicator of it, to estimate the Gaussian parameters.
In contrast, our algorithm recovers $\mu$ and $\Sigma$ from moment identities without constructing an approximation
to $S$.
In this section, we address the question whether our algorithm still (implicitly) recovers an approximation to $S$ or whether the objects that occur in our algorithm can be used to construct one.

To simplify the rest of this discussion, we assume access to exact moments.
Knowing that $\bvd{S}\leq k$, we find, for each coordinate $j$, polynomials $p_j\in\R[x]_{\leq k}$ and $q_j\in\R[x]_{\leq k+1}$ with
$\gaussLP{p_j}{2}{d}=1$ such that
\begin{equation}\label{EQ:discussion:momentidentities}
    \mathbb{E}_{X\sim\truncatedGauss{\mu}{\Sigma}{S}}
    \bracket*{f(X)q_j(X)-\partial_j(fp_j)(X)}=0
\end{equation}
for all polynomials $f$ of degree at most $3k+1$.
As discussed in \Cref{SEC:TO}, the bound on $\bvd{S}$ ensures feasibility, and every solution satisfies $q_j=s_jp_j$, where $s_j(x)=(\Sigma^{-1}(x-\mu))_j$.
These conditions do not enforce that $p_j$ is zero on the boundary of $S$.
This is not surprising since even for the boundary vanishing polynomial we only need to use that it is zero on the boundary in direction $j$ to establish \eqref{EQ:discussion:momentidentities} (and hence, the best we should expect is that $p_j$ satisfies this).
This can be formalized with the following example: In $\R^2$, for $S=(0,\infty)^2$, we have that $p_j(x)=x_j$ and $q_j(x)=x_j^2$ are feasible, although each $p_j$ misses the boundary in the other direction.

One could hope that this can be fixed by ensuring that we have \emph{the same} polynomial $p$ for all the $d$ systems (i.e. $p_1=\cdots=p_d=p$), i.e.\ that such a $p$ needs to vanish on $\partial S$ (note that this problem is still feasible as we use the same $g$ to establish feasibility for all systems).
Unfortunately, this turns out to be also wrong.
Even with this condition, there are still examples where not all solutions to \eqref{EQ:discussion:momentidentities} vanish on the entire boundary of $S$.

\begin{lemma}[informal; see \Cref{LEM:APP:nonvanishing}]\label{lem:discussion:nonvanishing}
For every sufficiently large $d$, there are a set $S\subseteq\R^d$ and a polynomial $p$ of degree at most $\bvd{S}$ that does not vanish on $\partial S$, but for which $p_j=p$ and $q_j(x)=x_jp(x)$ are solutions to \eqref{EQ:discussion:momentidentities} for $\mu = 0$ and $\Sigma = I_d$ for every $j$.
\end{lemma}

In fact, we can even show the above lemma for $\bvd{S} = 5$ and the mass of $S$ being large.
The idea of this construction is that under certain conditions symmetry can compensate for the fact that $p$ is not zero on the boundary.
We want to remark that the truncation set in the example has $1-o(1)$ mass, so replacing $S$ by the entire space $\R^d$ is a good approximation and the parameter estimation problem essentially reduces to the untruncated case.
However, while the example does not give evidence that learning the truncation set is hard in this case or even that the estimation problem is hard, it still indicates that the system \eqref{EQ:discussion:momentidentities} itself does not guarantee that $p$ vanishes on $\partial S$ and any argument that requires this needs some additional reasoning.

On the positive side, by choosing some clever test functions, we show that for \emph{convex} truncation sets, any solution $p$ to \eqref{EQ:discussion:momentidentities} does vanish on $\partial S$. We provide a proof in \Cref{app:learning-set}.
\begin{restatable}{lemma}{LEMdiscussionconvex}\label{lem:discussion:convex}
Let $S\subseteq\R^d$ be convex with $\bvd{S}\leq k$ and $\Gauss{\mu}{\Sigma}(S)>0$, where $\Sigma\succ0$.
If $p \in \R[x]_{\leq k}$ is a feasible solution for \eqref{EQ:discussion:momentidentities} for all $j$ (for some, potentially different, $q_j$), then $p$ vanishes on $\partial S$.
\end{restatable}

Note however that even if we assume that the recovered $p$ vanishes on $\partial S$ it is not clear whether this allows us to recover $S$.
In general, up to a Gaussian null set, $S$ is a union of some connected components of $\{p\neq0\}$.
However, $p$ does not specify which ones of them belong to $S$.
One might think that we can use some samples to decide for every connected component whether to include it or not.
However, a direct argument for this fails as we cannot even (efficiently) list all connected components: First, the output might be exponentially large in $d$ and second, already deciding whether $\{p \neq 0\}$ is connected or not is an NP-hard problem (deciding non-negativity of a polynomial $r(x)$, which is known to be NP-hard even for degree 4 \cite{MurtyKabadi:NPhardnessconnectivity1,AhmadiOlshevskyParriloTsitsiklis:NPhardnessconnectivity2}, can be reduced to deciding whether $\{p \neq 0\}$ is connected for the polynomial $p(x,y) = r(x) + y^2$).

All these observations do not establish hardness of learning the set $S$ itself.
As mentioned, for the example in \Cref{lem:discussion:nonvanishing} learning $S$ is easy.
However, they seem to indicate that the objects in our algorithm do not allow us to get an approximation to $S$ (or, at least not immediately).
Finally, we want to remark that this is also not needed for our algorithm as it learns the parameters of the Gaussian without relying on an approximation to the truncation set.
We leave it as an open question for future work whether we can actually learn the set $S$ with the same time and sample complexity as we need for learning the parameters.
\begin{question}[Learning the truncation set]
\label{Q:discussion:learning-set}
Fix $k\in\N$ and $\alpha_0\in(0,1]$. Given $\varepsilon\in(0,1)$, a (potentially known) Gaussian distribution $\Gauss{\mu}{\Sigma}$ and samples from $\truncatedGauss{\mu}{\Sigma}{S}$ for some $S \subseteq \R^d$ with ${\bvd{S}\leq k}$ and
$\Gauss{\mu}{\Sigma}(S)\geq\alpha_0$, can we learn a set $\hat S$ with
\[
    \Gauss{\mu}{\Sigma}(S\triangle\hat S)\leq\varepsilon
\]
with probability at least $2/3$ in time $\poly(d,1/\varepsilon)$?
\end{question}

\subsection{Comparison with the lower bound of \texorpdfstring{\cite{diakonikolas2024statistical}}{[DKPZ24]}}\label{SEC:INTRO:lowerboundcomparison}

In this section, we want to compare our approach to the lower bound from \cite{diakonikolas2024statistical} for truncated learning in the SQ model.
Their lower bound is for learning an identity covariance Gaussian $\mathcal{N}(\mu, I_d)$.
For some~$k$, \cite{diakonikolas2024statistical} consider the class $\mathcal{C}_k = \mathcal{C}_{k}(\mu)$ of complements of a union of $k^2$ rectangles that have constant Gaussian surface area and $\Omega(1)$ mass under the target Gaussian.
More precisely, they consider the following two-dimensional construction that they embed into two random directions: They consider $\R^2 \setminus (U \times T)$, where $U, T \subseteq \R$ are the union of $k$ intervals each.
So, formally, the truncation set is
\begin{equation}\label{EQ:INTRO:definitionlowerbound}
    S = \{x \in \R^d \mid \langle w_1, x \rangle \not\in U \text{ or } \langle w_2, x \rangle \notin T\}
\end{equation}
for some unions of $k$ intervals $U, T \subseteq \R$ that ensure that $S$ has GSA $O(1)$ and mass $\Omega(1)$ under the target Gaussian (see also \cite[Figure 1]{diakonikolas2024statistical}).

They show that if $\varepsilon > d^{-c}$ and $k \leq c/\varepsilon^{0.15}$ (for some sufficiently small $c$), then an algorithm that can learn $\mu$ up to error $\varepsilon$ for any truncation set in $\mathcal{C}_k$ needs to make a query of tolerance at most $d^{-\Omega(k)}$ or needs to make $2^{d^{\Omega(1)}}$ queries.
In particular, computationally efficient algorithms need a query of tolerance $d^{-\Omega(k)}$.
If we implement this query as a sample average this means that we need $d^{\Omega(k)}$ samples (and thus also that much time).
They then use this result for $k = c/\varepsilon^{0.15}$.\footnote{This means that the definition of their truncation set depends on $\varepsilon$. So, for this choice of $k$ the BVD will also depend on $\varepsilon$ (and hence our algorithm has runtime $d^{O(1/\varepsilon^{0.15})}$). We want to emphasize that this is the \emph{only} reason why our algorithm has runtime exponential in $1/\varepsilon$ in this case. When the definition of the truncation set is independent of $\varepsilon$ (which is usually the case), then the BVD \emph{never} depends on $\varepsilon$ and, as discussed in \Cref{SEC:INTRO:comparisonwithLMZ24}, we have polynomial dependence on $\varepsilon$.}

We now want to analyze the boundary vanishing degree of these sets and compare the lower bound with our algorithm.
Using the product structure of the (complement of the) truncation set, if $p_U$ and $p_T$ are degree-$2k$ polynomials that are $0$ on $\partial U$ and $\partial T$ respectively (these boundaries are sets of $2k$ points each), then we have that $p_U(x_1) \cdot p_T(x_2)$ (and more generally $p_U(\langle w_1, x \rangle) \cdot p_T(\langle w_2, x \rangle)$) is $0$ on the boundary of $\R^2 \setminus (U \times T)$ (and more generally $S$ as in \eqref{EQ:INTRO:definitionlowerbound}).
Thus, the boundary vanishing degree of sets as in \eqref{EQ:INTRO:definitionlowerbound} is at most $4k$, regardless of the additional assumptions made in \cite{diakonikolas2024statistical} (e.g.\ we don't need to restrict to $S$ that have $O(1)$ GSA or $\Omega(1)$ mass and we don't need to restrict~$k$).

Thus, our algorithm from \Cref{THM:main:informal} has runtime $d^{O(k)}/\varepsilon^2$ for the sets considered in the lower bound.
Hence, our algorithm also essentially matches the only previously known computational lower bound for \Cref{P:truncatedlearning} in a fine-grained sense (up to constants in the exponent) in all settings where the lower bound applies.
On the other hand, \cite{kontonis2019efficient,lee2024efficient} only match this lower bound up to polynomial factors in the exponent (for the choice $k = c/\varepsilon^{0.15}$, the lower bound is $d^{\Omega(1/\varepsilon^{0.15})}$ whereas the upper bound of \cite{lee2024efficient} is $d^{\poly(1/\varepsilon)}$ for some polynomial in $1/\varepsilon$).

\subsection{Dependence on the surviving mass}\label{SEC:discussion:alpha0}
In this section, we want to discuss the dependence of the sample complexity on the lower bound $\alpha_0$ on the surviving mass.
For our approach, it can happen that due to the truncation the samples are concentrated in areas where the degree-$O(k)$ polynomials in our moment identities are very small.
This makes parameter recovery sensitive to errors in the estimated moments.
We control this sensitivity using anti-concentration via a Remez-type inequality (see \Cref{LEM:generalcovariance:compactremez}) and its dependence on the degree leads to the factor $(1/\alpha_0)^{O(k)}$ in our sample complexity and runtime.
Informally speaking, if we see less mass of the Gaussian, then we need better approximations to the moments to ensure that our algorithm recovers the parameters to the desired accuracy.

The following lemma shows that some polynomial dependence on $1/\alpha_0$ is necessary even for a known truncation set.
The main idea is that on a short interval around the mean, changing the variance changes the conditional density only slightly.
We provide a full proof in \Cref{APP:alpha0}.
\begin{restatable}{lemma}{LEMdiscussionalphazerolowerbound}\label{LEM:discussion:alpha0lowerbound}
There are universal constants $\alpha_*,\varepsilon_*>0$ such that, for every $\alpha_0\in(0,\alpha_*]$ and $\varepsilon\in(0,\varepsilon_*]$, solving \Cref{P:truncatedlearning} with success probability at least $2/3$ requires
\[
    n\geq \Omega\paren*{\frac{1}{\alpha_0^4\varepsilon^2}}
\]
samples in the worst case over all instances $\Gauss{\mu}{\Sigma}(S)\geq\alpha_0$.
This holds already for $d=1$, with the mean known to be zero and $S$ a known interval (which has $\bvd{S}=2$).
\end{restatable}
\Cref{LEM:discussion:alpha0lowerbound} establishes the necessity of polynomial dependence on $1/\alpha_0$, but does not determine the optimal exponent or require it to grow with $k$.
In fact, for classes of truncation sets of finite VC dimension, \cite[Theorem~1]{kontonis2019efficient} achieve a sample bound with polynomial dependence on $1/\alpha_0$ and a universal exponent, without providing an efficient algorithm.
In particular, for degree-$k$ PTFs, their result shows that a $k$-dependent exponent is unnecessary information-theoretically.

For their general bounded-GSA guarantee, \cite{lee2024efficient} treat $\alpha_0$ as a constant, and do not state an explicit overall dependence on it.
Their explicit bound for unknown halfspaces and axis-aligned rectangles is $\poly(d/\varepsilon)\exp(\poly(1/\alpha_0))$ samples and time \cite[Theorem~7.1]{lee2024efficient} (for diagonal covariance, \cite[Theorem 2]{kontonis2019efficient} give an exponential dependence on $1/\alpha_0$ for general bounded-GSA sets). For unknown halfspaces, \cite[Theorem~5.1 and Remark~5.2]{liu2026fast} improve this dependence to $\poly\log(1/\alpha_0)$ in both the sample complexity and runtime.
\Cref{LEM:discussion:alpha0lowerbound} rules out such a dependence for general sets of boundary vanishing degree $2$, even if they are convex.

Whether a $k$-independent bound on the exponent of $\alpha_0$ is possible for efficient algorithms and for general sets with BVD at most $k$ remains open.
\begin{question}
    Is there an algorithm for \Cref{P:truncatedlearning}, where the mass is lower bounded by $\alpha_0$ and the set is assumed to have BVD $k$, with time and sample complexity $d^{O(k)}\poly(1/\varepsilon,1/\alpha_0)$?
    In general, for which kind of truncation set can we achieve $\poly(d,1/\varepsilon,1/\alpha_0)$ time and sample complexity?
\end{question}

\subsection{Extensions of our approach beyond Gaussian}\label{SEC:discussion:beyond-Gaussian}
In this section, we discuss whether our exact-moment algorithm from \Cref{SEC:TO:recoveryexactmoments} actually requires Gaussianity. Write $P$ for the underlying untruncated distribution and also for its density. Our algorithm recovers its negative logarithmic derivatives $-\partial_j\log P$ through polynomial identities $q_j=-p_j\partial_j\log P$, by taking the ratios $q_j/p_j$. This naturally suggests that our algorithm could work more generally for distributions with $-\partial_j\log P=A_j/B_j$ for some bounded-degree polynomials $A_j$ and $B_j$.

Indeed, \Cref{LEM:discussion:rationalderivatives} below shows that this is true under finite-moment assumptions and boundary conditions that justify integration by parts. The moment equations have the same form as \eqref{EQ:TO:LP}, with larger polynomial degree bounds. Feasibility follows by taking $(p_j,q_j)=(gB_j,gA_j)$, and identifiability by testing with $f=g^2B_j(A_jp-B_jq)$.

\begin{lemma}[informal; see \Cref{LEM:APP:rationalderivatives}]\label{LEM:discussion:rationalderivatives}
Suppose $P$ has rational logarithmic derivatives with numerator and denominator degrees at most $r$ (and is positive on a known connected open domain and zero elsewhere).
Assuming $\bvd{S}\leq k$, under suitable regularity and boundary conditions, these logarithmic derivatives, which uniquely determine $P$, can be recovered from exact moments of $P|_S$ up to degree $O(k+r)$ in time $d^{O(k+r)}$.
\end{lemma}

Besides Gaussians and product exponentials, the lemma covers gamma and beta distributions with unknown shape parameters.
For gamma distributions with shape $\beta>0$ and rate $\lambda>0$, take $B(x)=x$ and $A(x)=\lambda x-(\beta-1)$.
For beta distributions with shape parameters $\alpha,\beta>0$, take $B(x)=x(1-x)$ and $A(x)=(\alpha+\beta-2)x-(\alpha-1)$.

How does this compare with the distributional assumptions of \cite{lee2024efficient}?
They consider known exponential families $P_\theta\propto h\exp(\theta^\top T)$ with polynomial sufficient statistics $T$, log-concavity, and quantitative conditioning and oracle assumptions \cite[Assumptions~2--3]{lee2024efficient}.
Their polynomiality assumption concerns parameter derivatives; our rationality assumption concerns spatial derivatives, which retain the term $-\partial_j\log h$.
The assumptions are consequently incomparable.
Both cover Gaussians and product exponentials.
Gamma distributions with both shape and rate unknown are covered by our lemma but fall outside their polynomial-statistic assumption: varying the shape introduces $\log x$ into log-density ratios, even for $\beta\geq1$ when the densities are log-concave.
Conversely, for fixed $0<\delta<1$, the family $P_\theta(x)\propto\exp(-x^2/2+\delta\cos x+\theta x)$ fits their framework:\footnote{On bounded true-parameter ranges and at fixed surviving mass, comparison with $\Gauss{\theta}{1}$ gives the conditioning and $\chi^2$ bounds on a sufficiently large parameter interval.
Gaussian rejection sampling, monotone scalar mean matching, and interval projections provide the required oracles.}
it has $T(x)=x$ and $(\log P_\theta)''=-1-\delta\cos x<0$, but $-\partial_x\log P_\theta=x+\delta\sin x-\theta$ is not rational.

Note that the results of \cite{lee2024efficient} for more general distributions also hold for finite samples (with runtime $d^{\poly(1/\varepsilon)}$ in general). Could \Cref{LEM:discussion:rationalderivatives} also extend to finite samples, providing a runtime $\poly(d,1/\varepsilon)$, just like our Gaussian-specific algorithm does? The exact-moment proof uses $\E_{P|_S}[g^2R^2]=0$ to force the polynomial residual $R=A_jp-B_jq$ to vanish. With approximate equations, a small value of this expectation need not make $R$ small in a computable polynomial norm: $P|_S$ may concentrate where a nonzero $R$ is almost zero. For Gaussians, preconditioning based on the truncated samples also controls the location and scale of the untruncated distribution (\Cref{LEM:preconditioning}). These bounds let us apply Gaussian polynomial anti-concentration in the known clipping region, so that a polynomial with large norm there cannot be almost zero on most of the surviving mass. For the broader class, spreading out the observed samples need not control the untruncated distribution: another peak carrying constant probability can remain arbitrarily far away in the rescaled coordinates.

Indeed, let $P_{a,\pm}$ have densities proportional to $\exp[-a(x^2-1)^2\mp x]$ and take $S=(0,\infty)$.
As $a\to\infty$, both conditional laws concentrate near $1$, where the tilt $2x$ is almost constant and is absorbed by normalization.
Thus $\TVdist(P_{a,+}|_S,P_{a,-}|_S)\to0$,\footnote{The likelihood ratio is $d(P_{a,+}|_S)/d(P_{a,-}|_S)=e^{-2x}/\E_{P_{a,-}|_S}[e^{-2X}]$.
Concentration at $1$ and boundedness of $e^{-2X}$ on $S$ imply convergence to $1$ in $L_1(P_{a,-}|_S)$.}
whereas Laplace's method gives ${P_{a,\pm}(S)\to(1+e^{\pm2})^{-1}}$, so the untruncated laws remain a constant distance apart.
Consequently, even with $d=1$, $k=1$, $r=3$, and fixed $\alpha_0=\varepsilon=1/10$, there is no uniform sample bound for recovery with probability $2/3$. A finite-sample extension would therefore require additional quantitative assumptions, leading to the following question.
\begin{question}\label{Q:discussion:beyond-Gaussian}
Under what natural quantitative assumptions can the exact-moment recovery of \Cref{LEM:discussion:rationalderivatives} be extended to learn $P$ to total variation error $\varepsilon$ from samples of $P|_S$, with time and sample complexity $\poly(d,1/\varepsilon)$, for fixed $k,r,\alpha_0$ and fixed conditioning parameters?
\end{question}

\subsection{Relation between GSA, VC dimension and BVD}\label{SEC:discussion:GSAVCBVD}
In connection with truncated learning, there are three complexity measures that have been used: first, the VC dimension; second, the Gaussian surface area; and now the boundary vanishing degree.
In this section we want to discuss how they relate to each other.
First, we want to mention that these three measures do not characterize the same objects. While GSA and BVD are a complexity measure for a \emph{single} set $S$, VC dimension only makes sense as a complexity measure of a concept class of sets.
In contrast to classical learning theory, it is not strictly necessary for truncated learning to use a class of truncated sets.
Every instance of the problem only has one truncation set (whereas for example for agnostic learning, we compare against the entire function class for every instance).

\subsubsection*{Gaussian surface area and boundary vanishing degree}
In \Cref{APP:GSAandBVD}, we show the following lemma that upper bounds the Gaussian surface area in terms of the boundary vanishing degree.
\begin{restatable}{lemma}{LEMdiscussionGSAandBVD}\label{LEM:discussion:GSAandBVD}
    Let $S \subseteq \R^d$ be measurable. Then $\GSA{S} \leq 2\sqrt{2/\pi}\bvd{S}$.
\end{restatable}
The idea is to turn a degree-$\bvd{S}$ boundary-vanishing polynomial into a PTF whose GSA controls $\GSA{S}$ and then to use the known bound on GSA in terms of PTF degree~\cite{Kane2011}.
Simply thresholding the original polynomial can miss boundary points where it touches zero without changing sign.
The trick is to square and differentiate: in one dimension, each zero becomes a strict local minimum after squaring, so the derivative changes sign there (e.g., $x^2$ becomes $(x^4)'=4x^3$).
Applying this along a suitable direction in higher dimensions gives the desired PTF, with at most twice the original degree.

On the other hand, we cannot bound the boundary vanishing degree in terms of the Gaussian surface area. For example, for intersections of $k$ halfspaces, the boundary vanishing degree is in general $\Theta(k)$, whereas the Gaussian surface area is $O(\sqrt{\log(k)})$ \cite{KlivansODonnellServedio:Gaussiansurfacearea}.
There are also examples where the boundary vanishing degree is infinite, but the Gaussian surface area is finite: For general convex sets, there is no boundary vanishing polynomial, yet the Gaussian surface area is bounded (by $O(d^{1/4})$ \cite{Ball1993}).

Altogether, this shows that the boundary vanishing degree is a refinement of Gaussian surface area.
While our results do not give more truncation sets that are learnable (specifically, everything that our algorithm can learn in time $d^{O(k)}/\varepsilon^2$, the algorithm by \cite{lee2024efficient} can learn in time $d^{O(k^2) \cdot \poly(1/\varepsilon)}$), it is exactly this refinement that allows to get \emph{polynomial-time} algorithms for many truncation sets for which this was not possible previously.
The general approach by \cite{lee2024efficient} always gives exponential dependence on $1/\varepsilon$, even if the Gaussian surface area is constant (and before this work, polynomial-time algorithms were limited to simple truncation sets that are either a halfspace or an axis-aligned rectangle \cite{lee2024efficient,liu2026fast}).
On the other hand, if the boundary vanishing degree is constant (which is for example true for constant-degree PTFs or intersections of constantly many halfspaces), then our algorithm runs in polynomial time.

\subsubsection*{VC dimension and boundary vanishing degree}
VC dimension provides an information-theoretic guarantee for truncated
Gaussian parameter estimation.
For a class $\mathcal C$ of truncation sets and constant surviving mass,
\cite[Theorem~1]{kontonis2019efficient} show that
\begin{equation}\label{EQ:discussion:VCsamplecomplexity}
    \widetilde O\!\left(
        \frac{d^2}{\varepsilon^2}
        + \frac{\VC(\mathcal C)}{\varepsilon}
    \right)
\end{equation}
samples suffice to recover the underlying Gaussian to TV-error
$\varepsilon$, without providing a computationally efficient algorithm.
Our result, on the other hand, gives a computationally efficient algorithm under a bound on the boundary vanishing degree.
In this section, we compare these two complexity measures (VC dimension and BVD).

First of all, note that a bound on the boundary vanishing degree in terms of the VC dimension does not make sense.
The reason is that the VC dimension is a complexity of a class of sets.
So, if we pick this class to contain just one set, then the VC dimension is $0$ (regardless of the set).
However, the boundary vanishing degree can be arbitrarily large or even infinite.

On the other hand, there are also classes with large VC dimension for which all sets have small BVD. In \Cref{APP:GSAandBVD}, we show the following lemma formally comparing the two notions.
Here, $\overline{S}$ denotes the closure of $S$, and $\mathrm{int}(S)$ its interior.
\begin{lemma}[informal; see \Cref{LEM:APP:VCandBVD}]\label{LEM:discussion:VCandBVD}
    There is a class $\mathcal{C}$ of sets in $\R^2$ with infinite VC dimension even though every set has BVD $1$.
    In fixed ambient dimension, any class of sets satisfying $S = \mathrm{int}(\overline{S})$ and having uniformly bounded BVD has finite VC dimension.
    However, the class of such sets in $\R^d$ with BVD at most $4$ has VC dimension at least $2^d$.
\end{lemma}
The intuition for this lemma is that the VC dimension is more of a combinatorial or geometric property.
For the first statement, the sets in $\mathcal{C}$ only differ in a hyperplane.
This is enough to make the VC dimension infinite (we just only consider points in that hyperplane), but for all sets, the boundary will just be that hyperplane (i.e.\ the boundary vanishing degree is $1$).
Essentially, the sets only differ in what points of the boundary are included in the set.

Assuming $S = \mathrm{int}(\overline{S})$ (which only changes which parts of the boundary belong to $S$ and thus does not change the truncation set with respect to the Gaussian distribution) breaks this example.
To show that under this assumption bounded BVD implies bounded VC dimension, the idea is that the possible sets $S$ are determined by the components of $\{g \neq 0\}$ for a polynomial $g$.
In the same way as one can bound the VC dimension of polynomial threshold functions (which consist exactly of the components where $g > 0$), one can bound the VC dimension of sets with bounded BVD.

And finally, we give a concrete example of a single polynomial $g$ of degree 4 for which $\{g < 0\}$ has $2^d$ components and hence already sets whose boundary vanishing polynomial is this $g$ have VC dimension at least $2^d$.

As a summary, the complexity measures VC dimension and boundary vanishing degree have some non-trivial relations, partly already because VC dimension is for classes of sets, while boundary vanishing degree is for a single set. \Cref{LEM:discussion:VCandBVD} further shows that the VC-based sample bound \eqref{EQ:discussion:VCsamplecomplexity} can be exponentially loose
in the dimension, even information-theoretically.
Indeed, the class of sets with BVD at most $4$ has VC dimension at least $2^d$ (even after imposing $S=\mathrm{int}(\overline S)$), yet our algorithm recovers the underlying Gaussian using $\poly(d,1/\varepsilon,1/\alpha_0)$ samples and time.

\section{Preliminaries}\label{SEC:preliminaries}
In this section, we collect and prove some facts about Gaussian distributions that we need throughout the paper.

\subsection{Truncated Gaussians and boundary vanishing degree}
We denote the density of $\normal{\mu, \Sigma}$ by $\phi_{\mu, \Sigma}$.
For a measurable set $S$ with positive Lebesgue measure, we define the distribution $\truncatedGauss{\mu}{\Sigma}{S}$ as the distribution $\normal{\mu, \Sigma}$ conditioned on $x \in S$.
That is, $\truncatedGauss{\mu}{\Sigma}{S}$ has the density
\[
    \frac{1}{\normal{\mu, \Sigma}(S)} \cdot \phi_{\mu, \Sigma}(x) \cdot \mathbbb{1}_{x \in S}.
\]
For a set $S \subseteq \R^d$, we call a polynomial $p \in \R[x]$ a \emph{boundary vanishing polynomial} if $p(x) = 0$ for all $x \in \partial S$.
Here, and throughout the paper, we denote by $\R[x]$ the space of polynomials with variables $x$ (usually $x \in \R^d$) and by $\R[x]_{\leq k}$ the space of polynomials of degree at most $k$.

Given the definition of the boundary vanishing degree (see \Cref{DEF:INTRO:BVD}), we can directly see that the boundary vanishing degree of unions, intersections and more generally boolean functions of sets can be bounded in terms of the BVD of the original sets.
\begin{fact}\label{FACT:preliminaries:BVDunderintersectionandtrunction}
Let $S_1, \ldots, S_\ell \subseteq \R^d$. Then, we have that
\[
    \bvd{S_1 \cap S_2}, \bvd {S_1 \cup S_2} \leq \bvd{S_1} + \bvd{S_2}.
\]
More generally, let $f : \{0,1\}^\ell \to \{0,1\}$ be any boolean function and define
\[
    S \coloneqq \{x \in \R^d \mid f(\mathbbb{1}_{x \in S_1}, \ldots, \mathbbb{1}_{x \in S_\ell}) = 1\}.
\]
Then, we have that
\[
    \bvd{S} \leq \sum_{i=1}^\ell \bvd{S_i}.
\]
\end{fact}
\begin{proof}
    We only prove the general statement.
    If one of $\bvd{S_i} = \infty$, the statement directly follows.
    Otherwise, let $g_i$ be polynomials of degree $\bvd{S_i}$ that vanish on $\partial S_i$.
    The statement follows because $\partial S \subseteq \bigcup_{i=1}^\ell \partial S_i$ and so we can use $g = \prod_{i=1}^\ell g_i$ for the boundary vanishing polynomial.
\end{proof}

\subsection{Gaussian integration by parts}
First, we want to formally prove the following lemma about Gaussian integration by parts.
\begin{lemma}\label{LEM:preliminaries:Gaussianintegrationbyparts}
    Let $S \subseteq \R^d$ be a set with positive Lebesgue measure such that $\partial S$ has Lebesgue measure zero.
    Let $\mu \in \R^d$ and let $\Sigma \in \R^{d \times d}$ with $\Sigma \succ 0$.
    Let $g: \R^d \to \R$ be a continuously differentiable function such that $g(x) = 0$ for all $x \in \partial S$.
    Let $j \in \{1,\ldots,d\}$ and write $s_j(x) \coloneqq (\Sigma^{-1}(x-\mu))_j$.
    Assume that $\E_{X \sim \truncatedGauss{\mu}{\Sigma}{S}}\abs{g(X) s_j(X)} < \infty$ and $\E_{X \sim \truncatedGauss{\mu}{\Sigma}{S}} \abs*{(\partial_j g)(X)} < \infty$.
    Then we have that
    \[
        \E_{X \sim \truncatedGauss{\mu}{\Sigma}{S}}[g(X)s_j(X)] = \E_{X \sim \truncatedGauss{\mu}{\Sigma}{S}}\bracket*{ (\partial_j g)(X)}.
    \]
\end{lemma}
Throughout this paper, we implicitly assume that the assumptions on $S$ needed for the above lemma are satisfied (i.e.\ that it has positive measure and its boundary has zero measure).
We remark that if $S$ has finite boundary vanishing degree, then $\partial S$ always has measure zero, so this is no restriction for our results.

\begin{proof}
    This follows by integration by parts.
    The density of the multivariate Gaussian is equal to
    \[
        \phi_{\mu, \Sigma}(x) = \frac{1}{(2\pi)^{d/2} \cdot \det(\Sigma)^{1/2}} \exp \left( -\frac{1}{2} (x-\mu)^\top \Sigma^{-1} (x-\mu)\right).
    \]
    The $j$-th partial derivative is $\partial_j \phi_{\mu, \Sigma}(x) = - \phi_{\mu, \Sigma}(x) \cdot s_j(x)$.
    Fix $x^*_1, \ldots, x^*_{j-1}, x^*_{j+1}, \ldots, x^*_d \in \R$ and write $x = (x^*_1, \ldots, x^*_{j-1}, x_j, x^*_{j+1}, \ldots, x^*_d)$.
    Define the set ${B_j \coloneqq \mathrm{int}(\{x_j \in \R \mid x \in S\})}$.
    We have that $x \in \partial S$ whenever $x_j \in \partial B_j$ and the truncated density is up to a set of measure zero supported on $B_j$ (since $\partial S$ has measure zero).
    Thus, we get using integration by parts that
    \[
         \int_{\R} g(x) \cdot (s_j(x) \phi_{\mu, \Sigma}(x)) \mathbbb{1}_S(x) \mathrm{d}x_j - \int_{\R} (\partial_j g)(x) \cdot \phi_{\mu, \Sigma}(x) \mathbbb{1}_S(x) \mathrm{d}x_j
    \]
    is equal to evaluations of $g \phi_{\mu, \Sigma}$ at points $x$ with $x_j \in \partial B_j$.
    On this set $g$ vanishes and hence the difference above is equal to $0$ (if $B_j$ is unbounded, then we use that $\lim_{x_j \to \pm \infty} g(x) \phi_{\mu, \Sigma}(x)$ exists because its derivative is integrable and then it has to be $0$ since $g s_j \phi_{\mu, \Sigma}$ is also integrable).
    Thus, integrating over the remaining coordinates and normalizing, we get
    \[
        \E_{X \sim \truncatedGauss{\mu}{\Sigma}{S}}[g(X)s_j(X)] = \E_{X \sim \truncatedGauss{\mu}{\Sigma}{S}}\bracket*{(\partial_j g)(X)}.\qedhere
    \]
\end{proof}

\begin{figure}[ht]
\centering
\includegraphics{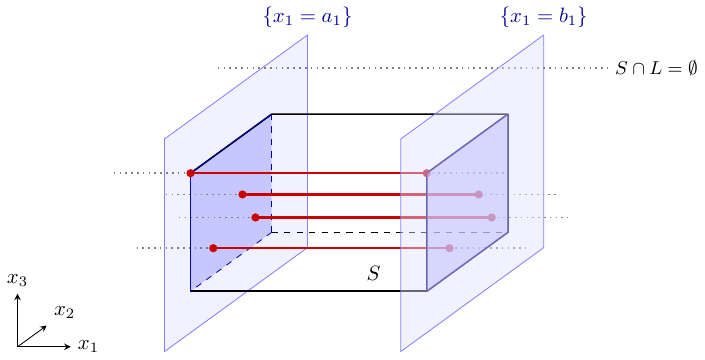}
\caption{The axis-aligned rectangle $S = \prod_{i=1}^3 [a_i, b_i]$ with the sets described in \Cref{REM:preliminaries:axisalignedrectangles} for $j = 1$. Every line $L$ parallel to the $x_1$-axis either misses $S$ or meets it in a segment (red). The boundary of $S \cap L$, taken within $L$, consists of the two endpoints of this segment (red dots), which lie on the hyperplanes $\{x_1 = a_1\}$ and $\{x_1 = b_1\}$. This also holds for lines on the boundary of $S$, such as the top front edge, even though there all of $S \cap L$ lies in $\partial S$.}
\label{FIG:preliminaries:axisalignedrectangles}
\end{figure}

\begin{remark}\label{REM:preliminaries:axisalignedrectangles}
    If we look at the proof of \Cref{LEM:preliminaries:Gaussianintegrationbyparts} more closely, we note that $g$ need not be zero on the entire boundary of $S$: It is sufficient if, for every fixed choice of ${x_1^*, \ldots, x_{j-1}^*, x_{j+1}^*, \ldots, x_d^* \in \R}$, $g$ is zero on the boundary of the following one-dimensional set: the intersection of $S$ with the line $\{(x_1^*, \ldots, x_{j-1}^*, x_j, x_{j+1}^*, \ldots, x_d^*) \mid x_j \in \R\}$, i.e.\ on points $(x_1^*, \ldots, x_{j-1}^*, x_j, x_{j+1}^*, \ldots, x_d^*)$ for $x_j$ in the boundary of the one-dimensional set $\{x_j \in \R \mid (x_1^*, \ldots, x_{j-1}^*, x_j, x_{j+1}^*, \ldots, x_d^*) \in S\}$.

    For example, if we consider $S = \prod_{i=1}^d [a_i,b_i]$ (with $a_i < b_i$), then these sets are either empty, or they are equal to $\{(x_1^*, \ldots, x_{j-1}^*, x_j, x_{j+1}^*, \ldots, x_d^*) \in \R^d \mid x_j \in [a_j,b_j]\}$. In the latter case, it suffices that $g$ vanishes at the two points $(x_1^*, \ldots, x_{j-1}^*, a_j, x_{j+1}^*, \ldots, x_d^*)$ and $(x_1^*, \ldots, x_{j-1}^*, b_j, x_{j+1}^*, \ldots, x_d^*)$.
    Over all choices of $x_1^*, \ldots, x_{j-1}^*, x_{j+1}^*, \ldots, x_d^*$, it suffices for $g$ to vanish on the two hyperplanes $\{x \in \R^d \mid x_j = a_j\}$ and $\{x \in \R^d \mid x_j = b_j\}$. See \Cref{FIG:preliminaries:axisalignedrectangles} for an illustration.

    In the main part of our algorithm (see \Cref{ALG:generalcovariance:mainalgorithm}) we will solve one system per coordinate and we will analyse the systems completely separately.
    Hence, we actually do not need the boundary vanishing polynomial $g$ to be the same for all $j$.
    When we apply \Cref{LEM:preliminaries:Gaussianintegrationbyparts} (in \Cref{LEM:generalcovariance:LPapproximateisfeasible} and \Cref{PROP:generalcovariance:recovery}), it is sufficient if there is a (potentially different) polynomial $g_j$ that vanishes on the set described above for every coordinate $j$.
    If we have a polynomial of degree $k$ for every coordinate (after preconditioning), then we can modify our algorithm to run in time $\poly((d/\alpha_0)^{O(k)}/\varepsilon^2)$ (just by replacing $\bvd{S}$ with this $k$ whenever it appears).
    However, this does not show that our algorithm runs in polynomial time for truncation by axis-aligned rectangles.
    While this $k$ above is equal to $2$ before preconditioning, the truncation set is not guaranteed to still be an axis-aligned rectangle after the preconditioning step in our algorithm (see \Cref{LEM:preconditioning}).
\end{remark}

\subsection{Preconditioning}
In this section, we describe how to precondition our samples. The following lemma is based on the preconditioning that was already used in \cite{lee2024efficient}.
\begin{lemma}[{\cite[Theorem A.4 and Section 9.1]{lee2024efficient}}]
\label{LEM:preconditioning}
Let $\mu_0 \in \R^d$ and $0 \prec\Sigma_0 \in \R^{d\times d}$. Let $\alpha_0, \delta > 0$.
Let $S_0 \subseteq \R^d$ with $\Gauss{\mu_0}{\Sigma_0}(S_0) \geq \alpha_0$. 
Let $X\sim\truncatedGauss{\mu_0}{\Sigma_0}{S_0}$.
Using an independent preliminary batch of
\[
    n_{\mathrm{pre}} = \tilde{O}\paren*{\frac{d^3}{\alpha_0^{10}} \cdot \log^2\paren*{1/\delta}}
\]
samples, compute the empirical mean and covariance \((\hat\mu_\mathrm{pre},\widehat\Sigma_\mathrm{pre})\) and define the invertible affine transformation $T(x)\coloneqq\widehat\Sigma_\mathrm{pre}^{-1/2}(x-\hat\mu_\mathrm{pre})$.
Conditional on the preliminary batch, $T(X) \sim \truncatedGauss{\mu}{\Sigma}{S}$ for
\[
    \mu\coloneqq\widehat\Sigma_\mathrm{pre}^{-1/2}(\mu_0-\hat\mu_\mathrm{pre}), \quad \Sigma\coloneqq\widehat\Sigma_\mathrm{pre}^{-1/2}\Sigma_0\widehat\Sigma_\mathrm{pre}^{-1/2} \quad \text{and} \quad S = T(S_0).
\]
With probability at least \(1-\delta\), we have that
\[
    \norm{\Sigma^{-1/2}\mu}_2 \leq O\left(\sqrt{\log(1/\alpha_0)}\right) \quad\text{and}\quad \Omega(\alpha_0^2) \cdot I_d \preceq\Sigma\preceq O(1/\alpha_0^2) \cdot I_d.
\]
Moreover, it holds that $\Gauss{\mu}{\Sigma}(S) = \Gauss{\mu_0}{\Sigma_0}(S_0)$ and $\bvd{S}=\bvd{S_0}$.
\end{lemma}

\begin{proof}
First, note that $T(X) \sim \truncatedGauss{\mu}{\Sigma}{S}$ follows by using how Gaussians behave under linear transformations.
For the bounds on $\mu$ and $\Sigma$, we apply \cite[Theorem A.4]{lee2024efficient} with accuracy \(\varepsilon_{\mathrm{pre}}=\alpha_0^5/\sqrt d\).
The conclusions on $\mu$ and $\Sigma$ follow directly from that theorem and the sample complexity needed is the one displayed above, as argued in \cite[Section 9.1]{lee2024efficient}.

The equality of the retained masses follows because \(T\) is invertible.
Finally, because $T$ is an invertible affine map, we have \({\partial S = \partial T(S_0) = T(\partial S_0)}\).
If a polynomial \(g\) vanishes on \(\partial S_0\), then \(g \circ T^{-1}\) is a polynomial of the same degree that vanishes on \(\partial S\).
This implies $\bvd{S} \leq \bvd{S_0}$.
Applying the same argument to \(T^{-1}\) shows that $\bvd{S_0} = \bvd{S}$.
\end{proof}

\subsection{Concentration and anti-concentration of polynomials}
Finally, we state and prove the concentration and anti-concentration results that we will need in the proof.
We first prove the following Remez-type anti-concentration bounds for polynomials under the Gaussian distribution and the uniform distribution over a cube.

\begin{lemma}\label{LEM:generalcovariance:compactremez}
    Let $k\geq1$, $0\neq p\in\R[x]_{\leq k}$, and $t>0$.
    Let $\mu \in \R^d$ and $\Sigma \in \R^{d\times d}$ with $\Sigma \succ 0$, and let $B = \{x \in \R^d \mid \norm{\Sigma^{-1/2}(x-\mu)}_2 \leq L\}$ for $L>0$.
    Then, we have that
    \[
        \Pp_{X \sim \Gauss{\mu}{\Sigma}}\bracket*{X\in B \text{ and } \abs*{p(X)} < t \cdot \sup_{y\in B}\abs*{p(y)}} \leq O\paren*{(d+L^2) \cdot t^{1/k}}.
    \]
    Moreover, for $\rho>0$, we have that
    \[
        \Pp_{X\sim \operatorname{Unif}([-\rho,\rho]^d)}\bracket*{\abs*{p(X)} < t \cdot \sup_{y \in [-\rho,\rho]^d}\abs*{p(y)}} \leq O\paren*{d \cdot t^{1/k}}.
    \]
\end{lemma}
For this proof, we use the following so-called weighted Remez inequality.
\begin{fact}[{\cite[Corollary 5]{Fradelizi:weightedRemez}, \cite[Theorem 1.4]{Ganzburg:weightedRemez}}]\label{FACT:preliminaries:weightedremez}
    Let $V \subseteq \R^d$ be a convex body.
    Let $E\subseteq V$ be measurable with positive Lebesgue measure, let $r \geq 0$, and let $h: V \to (0,\infty)$ be continuous and concave.
    Define
    \[
        \lambda \coloneqq \frac{\int_E h(x)^r\,\mathrm{d}x}{\int_V h(x)^r\,\mathrm{d}x} \in (0,1].
    \]
    Then, for every $k \in \N$ and $p \in \R[x]_{\leq k}$,
    \[
        \sup_{x\in V}\abs*{p(x)} \leq T_k\paren*{\frac{2}{1-(1-\lambda)^{1/(d+r)}} - 1} \cdot \sup_{x\in E}\abs*{p(x)},
    \]
    where $T_k$ is the Chebyshev polynomial of degree $k$.
\end{fact}

\begin{proof}[Proof of \Cref{LEM:generalcovariance:compactremez}]
    For both statements, we want to use \Cref{FACT:preliminaries:weightedremez}.
    In the setting of \Cref{FACT:preliminaries:weightedremez}, by concavity of the function $u \mapsto u^{1/(d+r)}$ we get that $1-(1-\lambda)^{1/(d+r)} \geq \lambda/(d+r)$.
    By definition of the Chebyshev polynomials, we have that, for $u \geq 1$,
    \[
        T_k(u) = \frac{\paren*{u+\sqrt{u^2-1}}^k+\paren*{u-\sqrt{u^2-1}}^k}{2} \leq \paren*{u+\sqrt{u^2-1}}^k \leq (2u)^k.
    \]
    Together, these imply
    \begin{equation}\label{EQ:preliminaries:Remezconclusion}
        \sup_{x\in V}\abs*{p(x)} \leq \paren*{\frac{4(d+r)}{\lambda}}^k \cdot \sup_{x\in E}\abs*{p(x)}.
    \end{equation}

    \textbf{Gaussian bound.}
    For the Gaussian bound, by an invertible affine change of variables (under which $p$ remains a non-zero polynomial of degree at most $k$), we may assume without loss of generality that $\mu = 0$ and $\Sigma = I_d$, so that $B=\{x \in \R^d \mid \norm{x}_2\leq L\}$.
    We now set $V = B$ and $E = \{x\in B \mid \abs{p(x)}<t \cdot \sup_{y \in B}\abs{p(y)}\}$.
    If $E$ has measure zero, the conclusion is trivial.
    Otherwise, we can use \eqref{EQ:preliminaries:Remezconclusion} for $r = L^2$ and $h(x)=\exp\paren*{-\norm{x}_2^2/(2r)}$.
    This function is positive, continuous and concave on $B$, since
    \[
        \nabla^2h(x) = h(x) \cdot \paren*{\frac{1}{r^2} \cdot xx^\top - \frac{1}{r} \cdot I_d} \preceq 0
    \]
    as $\norm{x}_2^2\leq L^2$ for $x \in B$.
    Furthermore, $h(x)^r$ is proportional to the Gaussian density.
    Thus, we have $\lambda=\StdGauss(E)/\StdGauss(B)$.
    By \eqref{EQ:preliminaries:Remezconclusion}, we have
    \[
        \sup_{x \in B}\abs*{p(x)} \leq \paren*{\frac{4(d+r)}{\lambda}}^k \cdot \sup_{x\in E}\abs*{p(x)} \leq \paren*{\frac{4(d+r)}{\lambda}}^k \cdot t \cdot \sup_{x \in B}\abs*{p(x)}.
    \]
    Now, $p$ is non-zero and $B$ has positive measure, so we can divide by $\sup_{x \in B}\abs*{p(x)} > 0$ to get
    \[
        \lambda = \frac{\StdGauss(E)}{\StdGauss(B)} \leq 4 \cdot (d+r) \cdot t^{1/k} = 4(d+L^2) \cdot t^{1/k}.
    \]
    Using $\StdGauss(B) \leq 1$ and
    \[
        \StdGauss(E) = \Pp_{X \sim \StdGauss}\bracket*{X\in B \text{ and } \abs*{p(X)} < t \cdot \sup_{y\in B}\abs*{p(y)}}
    \]
    completes the Gaussian bound.

    \textbf{Uniform bound.}
    We take $V=[-\rho,\rho]^d$ and $E=\{x\in V \mid \abs{p(x)}<t \cdot \sup_{y \in V} \abs{p(y)}\}$.
    We then use \eqref{EQ:preliminaries:Remezconclusion} for $h\equiv1$ and $r = 0$.
    Clearly, $h$ is positive, continuous and concave.
    If $E$ has measure zero, the conclusion is clear; otherwise, \eqref{EQ:preliminaries:Remezconclusion} gives
    \[
        \sup_{x \in V} \abs*{p(x)} \leq \paren*{\frac{4d}{\lambda}}^k \cdot t \cdot \sup_{x \in V} \abs*{p(x)}.
    \]
    Cancelling $\sup_{x \in V} \abs*{p(x)} > 0$ as before and using (note that $h(x)^r$ is proportional to the density of the uniform distribution over $[-\rho,\rho]^d$ and $\operatorname{Unif}([-\rho,\rho]^d)(V) = 1$)
    \[
        \lambda = \frac{\operatorname{Unif}([-\rho,\rho]^d)(E)}{\operatorname{Unif}([-\rho,\rho]^d)(V)} = \Pp_{X\sim \operatorname{Unif}([-\rho,\rho]^d)}\bracket*{\abs*{p(X)} < t \cdot \sup_{y \in [-\rho,\rho]^d}\abs*{p(y)}},
    \]
    we thus get
    \[
        \Pp_{X\sim \operatorname{Unif}([-\rho,\rho]^d)}\bracket*{\abs*{p(X)} < t \cdot \sup_{y \in [-\rho,\rho]^d}\abs*{p(y)}} \leq 4 \cdot d \cdot t^{1/k}. \qedhere
    \]
\end{proof}

We next prove the following standard polynomial norm estimates on a cube and derive a concentration bound that we are going to need later.

\begin{lemma}\label{LEM:generalcovariance:compactestimates}
    Let $k\geq1$, $\rho\geq1$, and $U=\operatorname{Unif}([-\rho,\rho]^d)$.
    Then, for $p\in\R[x]_{\leq k}$, $a\in\R[x]$, and $j\in\{1,\ldots,d\}$, we have that
    \[
        \sup_{y\in[-\rho,\rho]^d}\abs*{p(y)} \leq d^{O(k)} \cdot \norm{p}_{L_2(U)}, \quad
        \norm{pa}_{L_2(U)} \leq d^{O(k)} \cdot \norm{p}_{L_2(U)} \cdot \norm{a}_{L_2(U)}, \quad
        \norm{\partial_jp}_{L_2(U)} \leq d^{O(k)} \cdot \norm{p}_{L_2(U)}.
    \]
    Moreover, let $Q$ be any probability distribution supported on $[-\rho,\rho]^d$.
    Let $\eta>0$ and $\delta'\in(0,1)$, and let $X_1,\ldots,X_m$ be independent samples from $Q$.
    If
    \[
        m \geq d^{O(k)}/(\delta'\eta^2),
    \]
    then, with probability at least $1-\delta'$, we have that
    \[
        \abs*{\frac{1}{m}\sum_{i=1}^m f(X_i)-\E_{X\sim Q} [f(X)]} \leq \eta \cdot \norm{f}_{L_2(U)} \qquad \forall f\in\R[x]_{\leq k}.
    \]
\end{lemma}
\begin{proof}
    For $p\neq0$, the uniform bound from \Cref{LEM:generalcovariance:compactremez}, with $t=(c/d)^k$ for a sufficiently small universal constant $c > 0$, gives
    \[
        \Pp_{X\sim U}\bracket*{\abs*{p(X)} < \paren*{\frac{c}{d}}^k \cdot \sup_{y \in [-\rho,\rho]^d}\abs*{p(y)}} \leq \frac{1}{2}.
    \]
    Thus, we have that
    \[
        \norm{p}_{L_2(U)}^2 = \E_{X \sim U}[p(X)^2] \geq \frac{1}{2} \cdot \paren*{\frac{c}{d}}^{2k} \cdot \paren*{\sup_{y \in [-\rho,\rho]^d}\abs*{p(y)}}^2,
    \]
    which proves the supremum bound; for $p=0$, it is immediate.
    The product bound follows from $\norm{pa}_{L_2(U)} \leq \sup_{y \in [-\rho,\rho]^d}\abs{p(y)} \cdot \norm{a}_{L_2(U)}$ and the supremum bound.

    For the derivative bound, the Markov brothers' inequality \cite{Markov:Mendeleev} (see also \cite[Theorem 1.1]{Pierzchala:Markov}) states that we have ${\sup_{y \in [-1,1]}\abs{h'(y)} \leq k^2\sup_{y \in [-1,1]}\abs{h(y)}}$ for any univariate polynomial $h$ of degree at most $k$.
    Applying this to $p$ as a polynomial in $x_j$, with all other coordinates fixed, and rescaling the interval, we get
    \[
        \norm{\partial_jp}_{L_2(U)} \leq \sup_{y \in [-\rho,\rho]^d}\abs*{(\partial_jp)(y)} \leq \frac{k^2}{\rho} \cdot \sup_{y \in [-\rho,\rho]^d}\abs*{p(y)} \leq d^{O(k)} \cdot \norm{p}_{L_2(U)},
    \]
    where we used that $\rho\geq1$, $k^2=2^{O(k)}$ and the supremum bound.
    
    It remains to show the concentration bound.
    Let $\{\psi_\beta:|\beta|\leq k\}$ be any orthonormal basis for $\R[x]_{\leq k}$ under $U$.
    Fix $y \in [-\rho, \rho]^d$.
    For every $f \in \R[x]_{\leq k}$ with $\norm{f}_{L_2(U)}=1$ we have
    \[
        \abs*{f(y)}^2 = \paren*{\sum_{|\beta| \leq k} \langle \psi_\beta, f \rangle_U \cdot \psi_\beta(y)}^2 \leq \sum_{|\beta| \leq k} \langle \psi_\beta, f \rangle_U^2 \cdot \sum_{|\beta| \leq k} \psi_\beta(y)^2 = \norm{f}_{L_2(U)}^2 \cdot \sum_{|\beta| \leq k} \psi_\beta(y)^2 = \sum_{|\beta| \leq k} \psi_\beta(y)^2,
    \]
    where the first step uses orthonormality and the inequality is Cauchy--Schwarz.
    For the choice $f(x) \propto \sum_{|\beta| \leq k} \psi_\beta(y) \psi_\beta(x)$ the inequality is attained.
    Since $y$ was arbitrary, we thus get that, using the supremum bound,
    \[
        \sum_{|\beta|\leq k}\psi_\beta(y)^2 = \sup_{\substack{f\in\R[x]_{\leq k}\\\norm{f}_{L_2(U)}=1}}\abs*{f(y)}^2 \leq d^{O(k)} \qquad \forall y\in[-\rho,\rho]^d.
    \]
    Define
    \[
        \hat{v}_\beta = \frac{1}{m}\sum_{i=1}^m\psi_\beta(X_i) - \E_{X \sim Q}[\psi_\beta(X)].
    \]
    For $f=\sum_\beta c_\beta\psi_\beta$, its empirical error is $\abs{\sum_\beta c_\beta\hat v_\beta}$ by linearity and $\norm{f}_{L_2(U)}=\norm{c}_2$ by orthonormality.
    Thus, we get that, using again Cauchy--Schwarz,
    \[
        \sup_{0\neq f\in\R[x]_{\leq k}}\frac{\abs*{\frac{1}{m}\sum_i f(X_i)-\E_{X \sim Q}[f(X)]}}{\norm{f}_{L_2(U)}} = \sup_{0\neq c} \frac{\abs*{\langle c, \hat{v} \rangle}}{\norm{c}_2} \leq \norm{\hat v}_2.
    \]
    We get that (where the expectation is over the samples $X_i$)
    \begin{align*}
        \E\bracket*{\norm{\hat v}_2^2} &= \sum_{|\beta| \leq k} \E \bracket*{\paren*{\frac{1}{m}\sum_{i=1}^m\psi_\beta(X_i) - \E_{X \sim Q}[\psi_\beta(X)]}^2}\\
        &= \frac{1}{m^2} \sum_{|\beta| \leq k} \sum_{i=1}^m \E \bracket*{\paren*{\psi_\beta(X_i) - \E_{X \sim Q}[\psi_\beta(X)]}^2}\\
        &= \frac{1}{m} \sum_{|\beta| \leq k} \Var_{X \sim Q}(\psi_\beta(X)),
    \end{align*}
    where in the second step the cross terms vanish since the summands are independent and have mean zero, and in the third step we use that the $X_i$ are identically distributed.
    Now, we have that
    \[
        \Var_{X \sim Q}(\psi_\beta(X)) \leq \E_{X \sim Q}[\psi_\beta(X)^2]
    \]
    and thus, using the bound from above and the fact that $Q$ is supported on $[-\rho,\rho]^d$,
    \[
        \E\bracket*{\norm{\hat v}_2^2} = \frac{1}{m} \sum_{|\beta| \leq k} \Var_{X \sim Q}(\psi_\beta(X)) \leq \frac{1}{m} \sum_{|\beta| \leq k}\E_{X \sim Q}[\psi_\beta(X)^2] = \frac{1}{m} \E_{X \sim Q}\bracket*{\sum_{|\beta| \leq k}\psi_\beta(X)^2} \leq \frac{d^{O(k)}}{m}.
    \]
    Markov's inequality now gives $\Pp[\norm{\hat v}_2>\eta]\leq d^{O(k)}/(m\eta^2)\leq\delta'$ using our assumption on $m$.
    Thus, with probability at least $1-\delta'$, we have that
    \[
        \sup_{0\neq f\in\R[x]_{\leq k}}\frac{\abs*{\frac{1}{m}\sum_i f(X_i)-\E_{X \sim Q}[f(X)]}}{\norm{f}_{L_2(U)}} \leq \norm{\hat v}_2 \leq \eta. \qedhere
    \]
\end{proof}

\section{Full proof of \texorpdfstring{\Cref{THM:main:informal}}{the main theorem}}\label{SEC:finitesamples}
In this section, we give a full proof of our main theorem, \Cref{THM:main:informal}.
\begin{theorem}[Full version of \Cref{THM:main:informal}]
\label{THM:generalcovariance:main}
Let $\alpha_0 \in (0,1]$.
Let \(k\geq1\), \(\mu_0\in\R^d\), \(\Sigma_0\succ0\), and let
\(S_0\subseteq\R^d\) with \(\bvd{S_0}\leq k\) and
\(\Gauss{\mu_0}{\Sigma_0}(S_0)\geq\alpha_0\).
For every \(\varepsilon,\delta\in(0,1)\), given
\[
    n\geq
        1/(\delta\varepsilon^2) \cdot \paren*{d/\alpha_0}^{O(k)}
\]
independent samples from \(\truncatedGauss{\mu_0}{\Sigma_0}{S_0}\),
there is an algorithm that runs in \(nd^{O(k)}\) time
and, with probability at least \(1-\delta\), outputs
\(\hat\mu_0\in\R^d\) and \(\widehat\Sigma_0\succ0\) such that
\[
    \TVdist\!\left(
        \Gauss{\mu_0}{\Sigma_0},
        \Gauss{\hat\mu_0}{\widehat\Sigma_0}
    \right)\leq\varepsilon.
\]
\end{theorem}

Note that we can improve the dependence on $\delta$ in \Cref{THM:generalcovariance:main} to $\log(1/\delta)$ (in the sample complexity) by a boosting argument (cf. \Cref{COR:generalcovariance:highprobability}).

\begin{algorithm}
\caption{Parameter recovery for truncated Gaussians}
\label{ALG:generalcovariance:mainalgorithm}
\begin{algorithmic}[1]
\Input{\(n\) independent samples from
\(\truncatedGauss{\mu_0}{\Sigma_0}{S_0}\), and
\(\alpha_0,k,\varepsilon,\delta\)}
\Output{Estimates \(\hat\mu_0,\widehat\Sigma_0\) or \textsc{Fail}}

\State Reserve an independent preliminary batch
\(\widehat{\mathcal{D}}_{\mathrm{pre}}\) of the size required by
\Cref{LEM:preconditioning} with failure probability \(\delta/2\);
let \(\widehat{\mathcal{D}}_{\mathrm{rec}}\) contain the remaining samples.

\State Let \(\hat\mu_\mathrm{pre},\widehat\Sigma_\mathrm{pre}\) be the sample mean and sample covariance based on
\(\widehat{\mathcal{D}}_{\mathrm{pre}}\). Let
\[
    T(x)\coloneqq\widehat\Sigma_\mathrm{pre}^{-1/2}(x-\hat\mu_\mathrm{pre}),
    \qquad
    \widehat{\mathcal{D}}\coloneqq T(\widehat{\mathcal{D}}_{\mathrm{rec}}).
\]

\State Let
\[
    \rho \coloneqq O\paren*{\sqrt{d}/\alpha_0^2}, \qquad U \coloneqq \operatorname{Unif}([-\rho,\rho]^d),
\]
with a sufficiently large implicit constant.

\State Discard from $\widehat{\mathcal{D}}$ all points $x$ with $\norm{x}_2 > \rho$.
If $\abs*{\widehat{\mathcal{D}}} < \abs*{\widehat{\mathcal{D}}_{\mathrm{rec}}}/4$, return \textsc{Fail}.

\State Let
\[
    \eta \coloneqq \varepsilon \cdot \paren*{\alpha_0/d}^{O(k)}.
\]

\For{\(j\in[d]\)}
    \State Choose any $(p_j, q_j) \in \R[x]_{\leq k+2} \times \R[x]_{\leq k+3}$ such that
    \begin{equation}\label{EQ:generalcovariance:LPapproximate}
        \begin{aligned}
            &\norm{p_j}_{L_2(U)} = 1, \quad \norm{q_j}_{L_2(U)} \leq \paren*{d/\alpha_0}^{O(k)}, \quad\text{and}\\[2mm]
            &\displaystyle \sup_{0\neq f\in\R[x]_{\leq3k+7}} \frac{\abs*{\E_{\widehat{\mathcal{D}}}\bracket*{f(X)q_j(X) - \partial_j(fp_j)(X)}}}{\norm{f}_{L_2(U)}} \leq \eta \cdot \paren*{\frac{d}{\alpha_0}}^{O(k)}.
        \end{aligned}
    \end{equation}
    \State If no such pair exists, return \textsc{Fail}.
    \State Choose
    \[
        \hat s_j \in \arg\min_{r\in\R[x]_{\leq1}} \norm{p_j r - q_j}_{L_2(U)}, \text{ and write } \hat s_j(x) = \hat s_j^0 + \sum_{i=1}^d \hat s_j^i x_i.
    \]
\EndFor

\State Let
\[
    \widetilde A_{ji}\coloneqq\hat s_j^i,\qquad
    b_j\coloneqq-\hat s_j^0,\qquad
    A\coloneqq(\widetilde A+\widetilde A^\top)/2.
\]
If \(A\not\succ0\), return \textsc{Fail}; otherwise set
\[
    \widehat\Sigma\coloneqq A^{-1},
    \qquad
    \hat\mu\coloneqq\widehat\Sigma b.
\]

\State \Return
\[
    \hat\mu_0
    \coloneqq\hat\mu_\mathrm{pre}+\widehat\Sigma_\mathrm{pre}^{1/2}\hat\mu,
    \qquad
    \widehat\Sigma_0
    \coloneqq
    \widehat\Sigma_\mathrm{pre}^{1/2}
    \widehat\Sigma
    \widehat\Sigma_\mathrm{pre}^{1/2}.
\]
\end{algorithmic}
\end{algorithm}

In \Cref{SEC:generalcovariance:recovery}, we show that \Cref{ALG:generalcovariance:mainalgorithm} does recover the parameters with probability $1-\delta$.
In \Cref{SEC:generalcovariance:implementation}, we argue how to implement (a slight variant of) \Cref{ALG:generalcovariance:mainalgorithm} efficiently, and hence prove \Cref{THM:generalcovariance:main}. The idea is that the main condition in system \eqref{EQ:generalcovariance:LPapproximate} is linear in the coefficients of $p_j$ and $q_j$. The norm constraints are essentially just normalizing the system. Thus, we can solve \eqref{EQ:generalcovariance:LPapproximate} using singular value decomposition on the matrix version of the system. We will formalize this in \Cref{LEM:generalcovariance:efficientimplementation}.

\subsection{Correctness of \texorpdfstring{\Cref{ALG:generalcovariance:mainalgorithm}}{main algorithm}}\label{SEC:generalcovariance:recovery}
In this section, we show correctness of \Cref{ALG:generalcovariance:mainalgorithm}.
In order to do so, we show the following propositions.
First, by our preconditioning from \Cref{LEM:preconditioning}, we have the following.
\begin{restatable}[Preconditioning and clipping]{lemma}{LEMreformulationpreconditioning}\label{LEM:generalcovariance:reformulationpreconditioning}
    In the setting of \Cref{THM:generalcovariance:main}, define $\mu = \widehat{\Sigma}_\mathrm{pre}^{-1/2}(\mu_0-\hat{\mu}_\mathrm{pre})$, $\Sigma = \widehat{\Sigma}_\mathrm{pre}^{-1/2}\Sigma_0\widehat{\Sigma}_\mathrm{pre}^{-1/2}$, and $S = T(S_0) \cap \{x:\norm{x}_2 \leq \rho\}$.
    With probability at least $1-\delta/2$, the parameters $\mu$ and $\Sigma$ satisfy the conclusions of \Cref{LEM:preconditioning}, $\Gauss{\mu}{\Sigma}(S) \geq \alpha_0/2$, and $\bvd{S} \leq k+2$.
    On this event, conditional on the preliminary batch and the number of retained samples, the points in $\widehat{\mathcal{D}}$ are independent samples from $\truncatedGauss{\mu}{\Sigma}{S}$.
\end{restatable}
\begin{proof}
    By \Cref{LEM:preconditioning}, we have $\E_{X\sim\Gauss{\mu}{\Sigma}}\norm{X}_2^2 \leq O(d/\alpha_0^3)$.
    Thus, by the choice of $\rho$, Markov's inequality gives $\Gauss{\mu}{\Sigma}(\{x:\norm{x}_2 > \rho\}) \leq \alpha_0/2$, proving the mass bound.
    If $g_0$ is a non-zero polynomial of degree at most $k$ vanishing on $\partial S_0$, then $(g_0\circ T^{-1})(x) \cdot (\rho^2-\norm{x}_2^2)$ vanishes on $\partial S$ and has degree at most $k+2$.
    Finally, conditional on the preliminary batch and all acceptance indicators, the retained samples are independent samples from $\truncatedGauss{\mu}{\Sigma}{S}$.
    Their conditional distribution depends only on the number of retained samples.
\end{proof}

As a next step, we get the following guarantees on a solution of \eqref{EQ:generalcovariance:LPapproximate}.

\begin{restatable}{lemma}{LEMLPapproximateisfeasible}\label{LEM:generalcovariance:LPapproximateisfeasible}
In the setting of \Cref{THM:generalcovariance:main}, write $s_j(x)\coloneqq(\Sigma^{-1}(x-\mu))_j$ and assume that the preconditioning succeeds and
\begin{equation}\label{EQ:generalcovariance:concentration}
    \begin{gathered}
        \abs*{\widehat{\mathcal{D}}}\geq\abs*{\widehat{\mathcal{D}}_{\mathrm{rec}}}/4,\\
        \abs*{\E_{\widehat{\mathcal{D}}}[f(X)] - \E_{X\sim\truncatedGauss{\mu}{\Sigma}{S}}[f(X)]} \leq \eta \cdot \norm{f}_{L_2(U)} \qquad \forall f\in\R[x]_{\leq 4k+10}.
    \end{gathered}
\end{equation}
Let \(g\in\R[x]_{\leq k+2}\) satisfy \(g|_{\partial S} \equiv 0\) and \(\norm{g}_{L_2(U)}=1\).
Then \((g,gs_j)\) is a solution to \eqref{EQ:generalcovariance:LPapproximate}.
\end{restatable}

\begin{restatable}{proposition}{PROPrecovery}\label{PROP:generalcovariance:recovery}
In the setting of \Cref{THM:generalcovariance:main}, assume that the preconditioning succeeds and \eqref{EQ:generalcovariance:concentration} holds.
Then every solution $(p_j, q_j) \in \R[x]_{\leq k+2} \times \R[x]_{\leq k+3}$ to \eqref{EQ:generalcovariance:LPapproximate} satisfies
\[
    \norm{p_js_j-q_j}_{L_2(U)} \leq \eta \cdot \paren*{d/\alpha_0}^{O(k)}.
\]
\end{restatable}

Using this proposition, we show the following lemmas on the output of \Cref{ALG:generalcovariance:mainalgorithm}.

\begin{restatable}{lemma}{LEMrecoverypercoordinate}\label{LEM:generalcovariance:recoverypercoordinate}
    In the setting of \Cref{THM:generalcovariance:main}, let $(p_j, q_j) \in \R[x]_{\leq k+2} \times \R[x]_{\leq k+3}$ be a solution to~\eqref{EQ:generalcovariance:LPapproximate}.
    Let $\hat{s}_j = \arg\min_{r \in \R[x]_{\leq 1}}\norm{p_j r-q_j}_{L_2(U)}$ and write $\hat{s}_j(x) = \hat{s}_j^0 + \sum_{i=1}^d \hat{s}_j^i x_i$. Then we have that
    \[
        \abs*{-\hat{s}_j^0 - (\Sigma^{-1}\mu)_{j}} \leq d^{O(k)} \cdot \norm{p_js_j-q_j}_{L_2(U)}
    \]
    and, for all $i \in \{1, \ldots, d\}$,
    \[
        \abs*{\hat{s}_j^i - (\Sigma^{-1})_{ji}} \leq d^{O(k)} \cdot \norm{p_js_j-q_j}_{L_2(U)}.
    \]
\end{restatable}

\begin{restatable}{lemma}{LEMcoordinatewiserecoveryisenough}\label{LEM:generalcovariance:coordinatewiserecoveryisenough}
    Let $\mu \in \R^d$ with $\|\mu\|_2 \leq R$. Let $0 \prec \Sigma \in \R^{d \times d}$ with $\Sigma \preceq a \cdot I_d$. Assume that we have a symmetric matrix $A \in \R^{d\times d}$ and a vector $b \in \R^d$ with
    \[
        \|A-\Sigma^{-1}\|_F \leq \varepsilon_1 \quad\text{and}\quad \|b-\Sigma^{-1}\mu\|_2 \leq \varepsilon_2.
    \]
    Assume that $a \cdot \varepsilon_1 \leq 1/2$.
    Then, $A \succ 0$.
    Furthermore, define $\widehat{\Sigma} \coloneqq A^{-1}$ and $\hat{\mu} \coloneqq \widehat{\Sigma}b$. Then we have that
    \[
        \norm{\Sigma^{-1/2}\widehat{\Sigma}\Sigma^{-1/2}-I}_F \leq 2a\varepsilon_1 \quad\text{and}\quad \norm{\Sigma^{-1/2}(\hat{\mu}-\mu)}_2 \leq 2\sqrt{a}(\varepsilon_2 + R\varepsilon_1).
    \]
\end{restatable}

These statements allow us to prove the following guarantees on \Cref{ALG:generalcovariance:mainalgorithm}.
\begin{proposition}\label{PROP:generalcovariance:utility}
    In the setting of \Cref{THM:generalcovariance:main}, assuming that the preconditioning works as in \Cref{LEM:generalcovariance:reformulationpreconditioning} and \eqref{EQ:generalcovariance:concentration} holds (which happens with probability at least $1-\delta$), \Cref{ALG:generalcovariance:mainalgorithm} outputs estimates \(\hat\mu_0\in\R^d\) and \(\widehat\Sigma_0\succ0\) such that
    \[
        \TVdist\left(\Gauss{\mu_0}{\Sigma_0},\Gauss{\hat\mu_0}{\widehat\Sigma_0}\right)\leq\varepsilon.
    \]
\end{proposition}

We first prove this proposition and then in \Cref{SEC:generalcovariance:recovery:part1,SEC:generalcovariance:recovery:part2,SEC:generalcovariance:recovery:part3,SEC:generalcovariance:recovery:part4} we prove \Cref{LEM:generalcovariance:LPapproximateisfeasible,PROP:generalcovariance:recovery,LEM:generalcovariance:recoverypercoordinate,LEM:generalcovariance:coordinatewiserecoveryisenough}.

\begin{proof}[Proof of \Cref{PROP:generalcovariance:utility}]
Let \(n_{\mathrm{pre}}\) be the preliminary sample size required by
\Cref{LEM:preconditioning} with failure probability \(\delta/2\), so
\[
    n_{\mathrm{pre}} \leq \tilde{O}\paren*{d^3/\alpha_0^{10} \cdot \log^2\paren*{1/\delta}}.
\]
Set \(n_{\mathrm{rec}}\coloneqq n-n_{\mathrm{pre}}\).

\textbf{Step 1: Preconditioning.}
By \Cref{LEM:generalcovariance:reformulationpreconditioning}, except with probability \(\delta/2\), the parameters of the transformed Gaussian satisfy
\begin{equation}\label{EQ:generalcovariance:preconditioning}
    \Omega(\alpha_0^2) \cdot I_d \preceq\Sigma\preceq O(1/\alpha_0^2) \cdot I_d, \quad \norm{\Sigma^{-1/2}\mu}_2 \leq O\left(\sqrt{\log(1/\alpha_0)}\right) \quad\text{and}\quad \norm{\mu}_2 \leq O\left(\sqrt{\log(1/\alpha_0)}/\alpha_0\right).
\end{equation}
The clipped set $S=T(S_0)\cap\{x:\norm{x}_2\leq\rho\}$ satisfies $\Gauss{\mu}{\Sigma}(S)\geq\alpha_0/2$ and ${\bvd{S}\leq k+2}$.

\textbf{Step 2: Guarantees on the solution of \eqref{EQ:generalcovariance:LPapproximate}.}
Condition on a preliminary batch for which preconditioning succeeds.
By the proof of \Cref{LEM:generalcovariance:reformulationpreconditioning}, clipping removes Gaussian mass at most $\alpha_0/2$, whereas $\Gauss{\mu}{\Sigma}(T(S_0))\geq\alpha_0$.
Thus, each recovery sample is retained with probability at least $1/2$.
A Chernoff bound gives $\abs*{\widehat{\mathcal{D}}}\geq n_{\mathrm{rec}}/4$ except with conditional probability at most $\delta/4$, provided $n_{\mathrm{rec}}\geq O(\log(1/\delta))$.
Conditional on the preliminary batch and the number of retained samples, these samples are independent with distribution $\truncatedGauss{\mu}{\Sigma}{S}$, by \Cref{LEM:generalcovariance:reformulationpreconditioning}.
Whenever $\abs*{\widehat{\mathcal{D}}}\geq n_{\mathrm{rec}}/4$, \Cref{LEM:generalcovariance:compactestimates} with degree $4k+10$ and accuracy $\eta$ gives the concentration inequality in \eqref{EQ:generalcovariance:concentration} with conditional failure probability at most $\delta/4$, provided $n_{\mathrm{rec}}\geq d^{O(k)}/(\delta\eta^2)$.
By definition of $\eta$, the sample bound in \Cref{THM:generalcovariance:main} ensures both requirements on $n_{\mathrm{rec}}$.
It also absorbs the preliminary sample count, using $k\geq1$ and $\log^2(1/\delta)=O(1/\delta)$.
Averaging over the retained count and adding the retention failure probability shows that \eqref{EQ:generalcovariance:concentration} holds with total conditional failure probability at most $\delta/2$.
Thus, by \Cref{LEM:generalcovariance:LPapproximateisfeasible}, we get that \eqref{EQ:generalcovariance:LPapproximate} is feasible for every $j \in \{1, \ldots, d\}$.
Furthermore, \Cref{ALG:generalcovariance:mainalgorithm} will therefore find a solution $(p_j, q_j) \in \R[x]_{\leq k+2} \times \R[x]_{\leq k+3}$ to \eqref{EQ:generalcovariance:LPapproximate}.
Applying \Cref{PROP:generalcovariance:recovery}, we get that
\[
    \norm{p_js_j-q_j}_{L_2(U)} \leq \eta \cdot \paren*{d/\alpha_0}^{O(k)}.
\]

\textbf{Step 3: Recovery of parameters.}
By \Cref{LEM:generalcovariance:recoverypercoordinate}, we get for all $i, j \in \{1,\ldots, d\}$ that
\[
    \abs*{-\hat{s}_j^0 - (\Sigma^{-1}\mu)_{j}} \leq \eta \cdot \paren*{d/\alpha_0}^{O(k)} \quad\text{and}\quad \abs*{\hat{s}_j^i - (\Sigma^{-1})_{ji}} \leq \eta \cdot \paren*{d/\alpha_0}^{O(k)}.
\]
This implies that for $A \in \R^{d \times d}$ and $b \in \R^d$ as in \Cref{ALG:generalcovariance:mainalgorithm} we have
\[
    \|A-\Sigma^{-1}\|_F \leq d \cdot \eta \cdot \paren*{d/\alpha_0}^{O(k)} \quad\text{and}\quad \|b- \Sigma^{-1}\mu\|_2 \leq \sqrt{d} \cdot \eta \cdot \paren*{d/\alpha_0}^{O(k)}.
\]
Note that we used here that $\Sigma$ is symmetric, i.e. symmetrizing $\widetilde{A}$ does not increase the error.
We now apply \Cref{LEM:generalcovariance:coordinatewiserecoveryisenough}.
By \eqref{EQ:generalcovariance:preconditioning}, we can choose
\[
    a = O(1/\alpha_0^2), \quad\text{and}\quad R = O\paren*{\sqrt{\log(1/\alpha_0)}/\alpha_0}
\]
as well as, by the above,
\[
    \varepsilon_1 = \eta \cdot \paren*{d/\alpha_0}^{O(k)} \quad\text{and}\quad \varepsilon_2 = \eta \cdot \paren*{d/\alpha_0}^{O(k)}.
\]
By choosing the implicit constant in the exponent defining $\eta$ sufficiently large, we can achieve $a \cdot \varepsilon_1 \leq 1/2$.
By \Cref{LEM:generalcovariance:coordinatewiserecoveryisenough}, we thus get that the estimates $\hat{\mu}$ and $\widehat{\Sigma}$ of \Cref{ALG:generalcovariance:mainalgorithm} satisfy
\[
    \norm{\Sigma^{-1/2}\widehat{\Sigma}\Sigma^{-1/2}-I}_F \leq \eta \cdot \paren*{d/\alpha_0}^{O(k)} \quad\text{and}\quad \norm{\Sigma^{-1/2}(\hat{\mu}-\mu)}_2 \leq \eta \cdot \paren*{d/\alpha_0}^{O(k)}.
\]
By the choice of $\eta$, this implies
\[
    \norm{\Sigma^{-1/2}\widehat{\Sigma}\Sigma^{-1/2}-I}_F \leq \varepsilon/2 \quad\text{and}\quad \norm{\Sigma^{-1/2}(\hat{\mu}-\mu)}_2 \leq \varepsilon/2.
\]

\textbf{Step 4: Conclusion.}
Since $\varepsilon \leq 1$, the Gaussian KL formula (see e.g.\ \cite[Fact 2.1]{ashtiani2022privatepolynomialtimealgorithms}) gives
\[
    D_{\mathrm{KL}}\paren*{\Gauss{\hat\mu}{\widehat\Sigma} \middle\|  \Gauss{\mu}{\Sigma}} \leq \varepsilon^2.
\]
Hence, Pinsker's inequality (see e.g.\ \cite[Lemma 2.5]{tsybakov2009introduction}) gives
\[
    \TVdist\paren*{\Gauss{\mu}{\Sigma}, \Gauss{\hat\mu}{\widehat\Sigma}} \leq \varepsilon.
\]
Transforming $\R^d$ by the affine function $T^{-1}$ transforms $\Gauss{\mu}{\Sigma}$ back to $\Gauss{\mu_0}{\Sigma_0}$ and $\Gauss{\hat\mu}{\widehat\Sigma}$ to $\Gauss{\hat{\mu}_0}{\widehat{\Sigma}_0}$.
Since the TV-distance is invariant under affine transformations, we have that
\[
    \TVdist\paren*{\Gauss{\mu_0}{\Sigma_0}, \Gauss{\hat{\mu}_0}{\widehat{\Sigma}_0}} = \TVdist\paren*{\Gauss{\mu}{\Sigma}, \Gauss{\hat\mu}{\widehat\Sigma}} \leq \varepsilon.
\]
The failure probability of the algorithm is $\delta/2 + \delta/2 = \delta$ as claimed.
\end{proof}

\subsubsection{\texorpdfstring{Proof of \Cref{LEM:generalcovariance:LPapproximateisfeasible}}{Part 1 of proof of main theorem}} \label{SEC:generalcovariance:recovery:part1}
In this section, we prove \Cref{LEM:generalcovariance:LPapproximateisfeasible}, which we restate below for convenience.
\LEMLPapproximateisfeasible*
\begin{proof}
    Set $p_j=g$ and $q_j=gs_j$.
    Since $s_j$ is affine, these polynomials have degrees at most $k+2$ and $k+3$, respectively.
    First note that we have $\norm{p_j}_{L_2(U)} = 1$.
    For $q_j$, we can bound the norm as follows:
    \begin{align*}
        \norm{q_j}_{L_2(U)} &\leq \norm{g}_{L_2(U)} \cdot \sup_{[-\rho,\rho]^d}\abs*{s_j}\\
        &\leq \norm{\Sigma^{-1}}_2 \cdot \paren*{\rho\sqrt d + \norm{\mu}_2}\\
        &\leq \paren*{d/\alpha_0}^{O(1)},
    \end{align*}
    where the last inequality follows from \Cref{LEM:preconditioning} and the definition of $\rho$.

    Let $f\in\R[x]_{\leq3k+7}$.
    Since $fp_j$ has degree at most $4k+9$, \Cref{LEM:generalcovariance:compactestimates} gives
    \begin{align*}
        \norm{fq_j - \partial_j(fp_j)}_{L_2(U)} &\leq \norm{fq_j}_{L_2(U)} + \norm{\partial_j(fp_j)}_{L_2(U)}\\
        &\leq d^{O(k)} \cdot \norm{f}_{L_2(U)} \cdot \paren*{\norm{q_j}_{L_2(U)}+\norm{p_j}_{L_2(U)}}\\
        &\leq \paren*{d/\alpha_0}^{O(k)} \cdot \norm{f}_{L_2(U)}.
    \end{align*}
    Since $g$ vanishes on $\partial S$, \Cref{LEM:preliminaries:Gaussianintegrationbyparts} gives
    \[
        \E_{X\sim\truncatedGauss{\mu}{\Sigma}{S}}\bracket*{f(X)q_j(X) - \partial_j(fp_j)(X)} = 0.
    \]
    The polynomial inside this expectation has degree at most $4k+10$.
    Applying \eqref{EQ:generalcovariance:concentration}, we get that
    \[
        \abs*{\E_{\widehat{\mathcal{D}}}\bracket*{f(X)q_j(X) - \partial_j(fp_j)(X)}} \leq \eta \cdot \norm{fq_j - \partial_j(fp_j)}_{L_2(U)} \leq \eta \cdot \paren*{d/\alpha_0}^{O(k)} \cdot \norm{f}_{L_2(U)}.
    \]
    Together with the above, this proves feasibility for sufficiently large implicit constants in \eqref{EQ:generalcovariance:LPapproximate}.
\end{proof}

\subsubsection{\texorpdfstring{Proof of \Cref{PROP:generalcovariance:recovery}}{Part 2 of proof of main theorem}} \label{SEC:generalcovariance:recovery:part2}
Next, we prove \Cref{PROP:generalcovariance:recovery}, which we restate below.
\PROPrecovery*
\begin{proof}
    Let $(p_j, q_j)$ be a solution to \eqref{EQ:generalcovariance:LPapproximate}, and write $r_j = p_js_j-q_j \in \R[x]_{\leq k+3}$.
    Choose $g\in\R[x]_{\leq k+2}$ with $g|_{\partial S}=0$ and $\norm{g}_{L_2(U)}=1$, which exists by \Cref{LEM:generalcovariance:reformulationpreconditioning}.
    If $r_j=0$, there is nothing to prove, so assume otherwise.

    For $f\in\R[x]_{\leq3k+7}$, the norm constraints and \Cref{LEM:generalcovariance:compactestimates} give, as in the proof of \Cref{LEM:generalcovariance:LPapproximateisfeasible},
    \begin{align*}
        \norm{fq_j - \partial_j(fp_j)}_{L_2(U)} &\leq d^{O(k)} \cdot \norm{f}_{L_2(U)} \cdot \paren*{\norm{q_j}_{L_2(U)}+\norm{p_j}_{L_2(U)}}\\
        &\leq \paren*{d/\alpha_0}^{O(k)} \cdot \norm{f}_{L_2(U)}.
    \end{align*}
    Since $fq_j - \partial_j(fp_j)$ has degree at most $4k+10$, the constraints in \eqref{EQ:generalcovariance:LPapproximate} and \eqref{EQ:generalcovariance:concentration} give
    \begin{align*}
        &\abs*{\E_{X\sim\truncatedGauss{\mu}{\Sigma}{S}}\bracket*{f(X)q_j(X) - \partial_j(fp_j)(X)}}\\
        &\quad\leq \abs*{\E_{\widehat{\mathcal{D}}}\bracket*{f(X)q_j(X) - \partial_j(fp_j)(X)}} + \eta \cdot \norm{fq_j - \partial_j(fp_j)}_{L_2(U)}\\
        &\quad\leq \eta \cdot \paren*{d/\alpha_0}^{O(k)} \cdot \norm{f}_{L_2(U)}.
    \end{align*}
    Let $f = g^2r_j$.
    Its degree is at most $3k+7$, and $fp_j$ vanishes on $\partial S$.
    By \Cref{LEM:preliminaries:Gaussianintegrationbyparts}, we get
    \begin{align*}
        &\E_{X\sim\truncatedGauss{\mu}{\Sigma}{S}}\bracket*{f(X)q_j(X) - \partial_j(fp_j)(X)}\\
        &\quad= \E_{X\sim\truncatedGauss{\mu}{\Sigma}{S}}\bracket*{f(X)(q_j(X)-p_j(X)s_j(X))}\\
        &\quad= -\E_{X\sim\truncatedGauss{\mu}{\Sigma}{S}}[g^2(X)r_j^2(X)].
    \end{align*}
    Also, by \Cref{LEM:generalcovariance:compactestimates}, we have $\norm{g^2r_j}_{L_2(U)} \leq \sup_{y \in [-\rho,\rho]^d}\abs*{g(y)}^2 \cdot \norm{r_j}_{L_2(U)} \leq d^{O(k)} \cdot \norm{r_j}_{L_2(U)}$.
    Combining these gives
    \[
        \E_{X\sim\truncatedGauss{\mu}{\Sigma}{S}}[g^2(X)r_j^2(X)] \leq \eta \cdot \paren*{d/\alpha_0}^{O(k)} \cdot \norm{r_j}_{L_2(U)}.
    \]

    We next prove a lower bound for the same expectation. We want to use \Cref{LEM:generalcovariance:compactremez}.
    By \Cref{LEM:preconditioning}, every $x\in[-\rho,\rho]^d$ satisfies
    \begin{align*}
        \norm{\Sigma^{-1/2}(x-\mu)}_2^2 &\leq 2 \cdot \norm{\Sigma^{-1}}_2 \cdot \paren*{\norm{x}_2^2 + \norm{\mu}_2^2}\\
        &\leq O(\alpha_0^{-2}) \cdot \paren*{d\rho^2 + O\paren*{\log(1/\alpha_0)/\alpha_0^2}}\\
        &\leq O\paren*{d^2/\alpha_0^6}.
    \end{align*}
    Thus, the cube $[-\rho, \rho]^d$ is contained in the ellipsoid defined by $\norm{\Sigma^{-1/2}(x-\mu)}_2^2 \leq O\paren*{d^2/\alpha_0^6}$.
    Now, \Cref{LEM:generalcovariance:compactremez} with degree bound $k+3$, together with $\Gauss{\mu}{\Sigma}(S)\geq\alpha_0/2$, gives, for every non-zero $h\in\R[x]_{\leq k+3}$ and $t\in(0,1)$,
    \[
        \Pp_{X\sim\truncatedGauss{\mu}{\Sigma}{S}}\bracket*{\abs*{h(X)} < t \cdot \norm{h}_{L_2(U)}} \leq O\paren*{d^2/\alpha_0^7} \cdot t^{1/(k+3)}.
    \]
    Note that we used that $S \subseteq [-\rho, \rho]^d$ and the fact that $\norm{h}_{L_2(U)}$ is at most the supremum of $\abs*{h}$ on the above ellipsoid.
    For $t=(\alpha_0/d)^{O(k)}$ with a sufficiently large implicit constant in the exponent, this is at most $1/4$.

    Applying this to $g$ and $r_j$ and using a union bound, we get that, with probability at least $1/2$ under $\truncatedGauss{\mu}{\Sigma}{S}$, both $\abs*{g(X)} \geq t$ and $\abs*{r_j(X)} \geq t \cdot \norm{r_j}_{L_2(U)}$.
    Hence,
    \[
        \E_{X\sim\truncatedGauss{\mu}{\Sigma}{S}}[g^2(X)r_j^2(X)] \geq \frac{1}{2} \cdot \paren*{\alpha_0/d}^{O(k)} \cdot \norm{r_j}_{L_2(U)}^2.
    \]
    Combining these bounds and dividing by $\norm{r_j}_{L_2(U)} > 0$, we get
    \[
        \norm{p_js_j-q_j}_{L_2(U)} \leq \eta \cdot \paren*{d/\alpha_0}^{O(k)}.\qedhere
    \]
\end{proof}

\subsubsection{\texorpdfstring{Proof of \Cref{LEM:generalcovariance:recoverypercoordinate}}{Part 3 of proof of main theorem}} \label{SEC:generalcovariance:recovery:part3}
In this section, we prove \Cref{LEM:generalcovariance:recoverypercoordinate} that is restated below.
\LEMrecoverypercoordinate*
\begin{proof}
    We first want to show that $\hat{s}_j$ is close to $s_j$ in $L_2(U)$ norm.
    If $\hat{s}_j-s_j=0$, there is nothing to prove.
    For any $0\neq h\in\R[x]_{\leq k+2}$, the uniform bound in \Cref{LEM:generalcovariance:compactremez} and $\norm{h}_{L_2(U)}\leq\sup_{y \in [-\rho,\rho]^d}\abs*{h(y)}$ give
    \[
        \Pp_{X\sim U}\bracket*{\abs*{h(X)} < d^{-O(k)} \cdot \norm{h}_{L_2(U)}} \leq 1/4,
    \]
    for a sufficiently large implicit constant in the exponent.

    Applying this to $p_j$ and to $\hat{s}_j-s_j$, a union bound and $\norm{p_j}_{L_2(U)} = 1$ give
    \[
        \abs*{p_j(\hat{s}_j-s_j)} \geq d^{-O(k)} \cdot \norm{\hat{s}_j-s_j}_{L_2(U)}
    \]
    with probability at least $1/2$ under $U$.
    Hence,
    \[
        \norm{p_j(\hat{s}_j-s_j)}_{L_2(U)} \geq \frac{1}{2} \cdot d^{-O(k)} \cdot \norm{\hat{s}_j-s_j}_{L_2(U)}.
    \]
    On the other hand, using that $\hat{s}_j$ minimizes $\norm{p_jr-q_j}_{L_2(U)}$, we get
    \begin{align*}
        \norm{p_j(\hat{s}_j-s_j)}_{L_2(U)} &\leq \norm{p_j\hat{s}_j-q_j}_{L_2(U)} + \norm{p_js_j-q_j}_{L_2(U)}\\
        &\leq 2 \cdot \norm{p_js_j-q_j}_{L_2(U)}.
    \end{align*}
    Combining these gives
    \[
        \norm{\hat{s}_j-s_j}_{L_2(U)} \leq d^{O(k)} \cdot \norm{p_js_j-q_j}_{L_2(U)}.
    \]
    Now, write $s_j(x) = s_j^0 + \sum_{i=1}^d s_j^i x_i$.
    Under $U$, the coordinates have mean zero, variance $\rho^2/3$, and zero mixed moments.
    Thus, we get
    \[
        \norm{\hat{s}_j-s_j}_{L_2(U)}^2 = (\hat{s}_j^0-s_j^0)^2 + \frac{\rho^2}{3} \cdot \sum_{i=1}^d (\hat{s}_j^i-s_j^i)^2.
    \]
    Since $\rho\geq1$, the absolute error of each coefficient is at most $\sqrt3 \cdot \norm{\hat{s}_j-s_j}_{L_2(U)}$.
    The identities $s_j^0 = -(\Sigma^{-1}\mu)_j$ and $s_j^i = (\Sigma^{-1})_{ji}$ give the stated bounds.
\end{proof}

\subsubsection{\texorpdfstring{Proof of \Cref{LEM:generalcovariance:coordinatewiserecoveryisenough}}{Part 4 of proof of main theorem}} \label{SEC:generalcovariance:recovery:part4}
Finally, we prove \Cref{LEM:generalcovariance:coordinatewiserecoveryisenough}.
\LEMcoordinatewiserecoveryisenough*
\begin{proof}
    We first show that $A \succ 0$ (and thus that $A$ is invertible).
    Define $B = \Sigma^{1/2}A\Sigma^{1/2}$.
    We have $B-I_d = \Sigma^{1/2}(A-\Sigma^{-1})\Sigma^{1/2}$.
    Thus, by assumption, we have
    \[
        \norm{B-I_d}_2 \leq \norm{B-I_d}_F \leq \norm{\Sigma^{1/2}}_2^2 \cdot \|A-\Sigma^{-1}\|_F \leq a\varepsilon_1 \leq 1/2.
    \]
    Thus, we have $B \succeq I_d/2 \succ 0$ and also $A \succ 0$.

    To show the bound on $\widehat{\Sigma}$, note that $\Sigma^{-1/2}\widehat{\Sigma}\Sigma^{-1/2}-I_d = B^{-1} - I_d$.
    Since $B \succeq I_d/2$, we also have that $\|B^{-1}\|_2 \leq 2$. Thus, we get
    \[
        \norm{\Sigma^{-1/2}\widehat{\Sigma}\Sigma^{-1/2}-I_d}_F = \norm{B^{-1}(I_d-B)}_F \leq \norm{B^{-1}}_2 \cdot \norm{B-I_d}_F \leq 2a\varepsilon_1.
    \]

    To show the bound on $\hat{\mu}$, we first write
    \[
        \Sigma^{-1/2}(\hat{\mu}-\mu) = \paren*{\Sigma^{-1/2}\widehat{\Sigma}\Sigma^{-1/2}}\Sigma^{1/2}\paren*{b-\Sigma^{-1}\mu - \paren*{\widehat{\Sigma}^{-1}-\Sigma^{-1}}\mu}.
    \]
    By the above, we have
    \[
        \norm{\Sigma^{-1/2}\widehat{\Sigma}\Sigma^{-1/2}}_2
        = \norm{B^{-1}}_2
        \leq 2.
    \]
    By assumption, we have $\norm{\Sigma^{1/2}}_2 \leq \sqrt{a}$, $\norm{b-\Sigma^{-1}\mu}_2 \leq \varepsilon_2$, $\norm{\mu}_2 \leq R$ and
    \[
        \norm{\widehat{\Sigma}^{-1}-\Sigma^{-1}}_2 \leq \norm{\widehat{\Sigma}^{-1}-\Sigma^{-1}}_F \leq \varepsilon_1.
    \]
    Combining all of this gives
    \begin{align*}
        \norm{\Sigma^{-1/2}(\hat{\mu}-\mu)}_2 &\leq \norm{\Sigma^{-1/2}\widehat{\Sigma}\Sigma^{-1/2}}_2 \cdot \norm{\Sigma^{1/2}}_2 \cdot \paren*{\norm{b-\Sigma^{-1}\mu}_2 + \norm{\widehat{\Sigma}^{-1}-\Sigma^{-1}}_2 \cdot \norm{\mu}_2}\\
        &\leq 2\sqrt{a}(\varepsilon_2 + R\varepsilon_1).\qedhere
    \end{align*}
\end{proof}

\subsection{Efficient implementation of \texorpdfstring{\Cref{ALG:generalcovariance:mainalgorithm}}{main algorithm}}\label{SEC:generalcovariance:implementation}

In this section we explain how \Cref{ALG:generalcovariance:mainalgorithm} admits an efficient implementation, and subsequently prove \Cref{THM:generalcovariance:main}.

\begin{lemma}[Efficient implementation]
\label{LEM:generalcovariance:efficientimplementation}
There is an implementation of \Cref{ALG:generalcovariance:mainalgorithm} that runs in time $n \cdot d^{O(k)}$ such that under the event that the preconditioning works and \eqref{EQ:generalcovariance:concentration} holds, it correctly computes all the choices required by the algorithm.
\end{lemma}
We remark that if this event does not hold, then the implementation might fail to correctly compute these choices, so this algorithm is not exactly \Cref{ALG:generalcovariance:mainalgorithm}.
We first show that this still proves \Cref{THM:generalcovariance:main}.
\begin{proof}[Proof of \Cref{THM:generalcovariance:main}]
    We have seen in \Cref{PROP:generalcovariance:utility} that under the event that the preconditioning works and \eqref{EQ:generalcovariance:concentration} holds, \Cref{ALG:generalcovariance:mainalgorithm} computes estimates as required in \Cref{THM:generalcovariance:main}.
    The implementation from \Cref{LEM:generalcovariance:efficientimplementation} correctly computes the choices required by \Cref{ALG:generalcovariance:mainalgorithm} in this case and thus, under this event, we have an algorithm that computes estimates as required by \Cref{THM:generalcovariance:main}.

    If this event does not hold, then this implementation might fail (either since \Cref{ALG:generalcovariance:mainalgorithm} fails or because the implementation does not compute the correct choices for \Cref{ALG:generalcovariance:mainalgorithm}). Since this happens only with probability at most $\delta$ and as the algorithm from \Cref{LEM:generalcovariance:efficientimplementation} always runs in time $n \cdot d^{O(k)}$, this still proves \Cref{THM:generalcovariance:main}.
\end{proof}

It remains to prove \Cref{LEM:generalcovariance:efficientimplementation}.

\begin{proof}[Proof of \Cref{LEM:generalcovariance:efficientimplementation}]
We first explain how to solve \eqref{EQ:generalcovariance:LPapproximate} and how to find $\hat{s}_j$ and will afterwards compute the runtime of the algorithm.
We assume that the preconditioning succeeds and \eqref{EQ:generalcovariance:concentration} holds for now.
We will argue in the end that if this is not the case, then the algorithm still runs in the required time (even though it might fail).
Fix $j \in \{1,\ldots,d\}$.

\paragraph{Solving \eqref{EQ:generalcovariance:LPapproximate}.}
Let $\{\psi_\beta:|\beta|\leq3k+7\}$ be the orthonormal basis under $U$ obtained by applying Gram-Schmidt to the monomials $x^\beta$ in nondecreasing total degree.
Then $\{\psi_\beta:|\beta|\leq K\}$ is an orthonormal basis for $\R[x]_{\leq K}$ for every $K\leq3k+7$.
We define the following vector:
\[
    \widehat M_j(p_j,q_j) \coloneqq \left(\E_{\widehat{\mathcal{D}}}[\psi_\beta q_j - \partial_j(\psi_\beta p_j)]\right)_{|\beta|\leq3k+7}.
\]
For $f = \sum_\beta c_\beta\psi_\beta$, the empirical residual is $c^\top\widehat M_j(p_j,q_j)$ and $\norm{f}_{L_2(U)} = \norm{c}_2$.
Thus, by Cauchy--Schwarz, with equality when $c$ is proportional to $\widehat M_j(p_j,q_j)$ if this vector is non-zero, we get
\[
    \norm{\widehat M_j(p_j,q_j)}_2 = \sup_{0\neq f\in\R[x]_{\leq3k+7}} \frac{\abs*{\E_{\widehat{\mathcal{D}}}[fq_j - \partial_j(fp_j)]}}{\norm{f}_{L_2(U)}}.
\]
Write $p_j = \sum_{|\gamma|\leq k+2}(\hat p_j)_\gamma\psi_\gamma$ and $q_j = \sum_{|\gamma|\leq k+3}(\hat q_j)_\gamma\psi_\gamma$ in this basis.
Considering the coefficient vectors $\hat p_j$ and $\hat q_j$, we can write
\[
    \widehat M_j(p_j,q_j) = A_j \hat p_j + B \hat q_j,
\]
where the coefficient matrices are given by
\[
    (A_j)_{\beta\gamma} = -\E_{\widehat{\mathcal{D}}}[\partial_j(\psi_\beta\psi_\gamma)], \qquad B_{\beta\gamma} = \E_{\widehat{\mathcal{D}}}[\psi_\beta\psi_\gamma].
\]
Note that $B$ does not depend on $j$, whereas $A_j$ does since we are taking the $j$-th derivative for the term involving $p_j$.
By orthonormality, the norms of $p_j$ and $q_j$ under $U$ equal the Euclidean norms of their coefficient vectors.
Thus, in order to solve \eqref{EQ:generalcovariance:LPapproximate}, we want to find coefficient vectors $\hat p_j$ and $\hat q_j$ such that
\[
    \norm{A_j \hat p_j + B \hat q_j}_2 \leq \eta \cdot \paren*{d/\alpha_0}^{O(k)}, \quad \norm{\hat p_j}_2 = 1 \quad\text{and}\quad \norm{\hat q_j}_2 \leq \paren*{d/\alpha_0}^{O(k)},
\]
with the same implicit constants as in \eqref{EQ:generalcovariance:LPapproximate}.
We claim that to do so it is sufficient to find a minimizer to the following:
\begin{equation}\label{EQ:generalcovariance:normreformulation}
    \min_{\norm{\hat{p}_j}_2=1,\,\hat{q}_j}\left\{\norm{A_j \hat{p}_j + B \hat{q}_j}_2^2+\eta^2\norm{\hat{q}_j}_2^2\right\}.
\end{equation}
To see this, note that by the proof of \Cref{LEM:generalcovariance:LPapproximateisfeasible}, the pair $(g,gs_j)$ has objective value at most $\eta^2 \cdot (d/\alpha_0)^{O(k)}$.
Since both terms in the objective are non-negative, every minimizer satisfies $\norm{A_j\hat p_j+B\hat q_j}_2 \leq \eta \cdot (d/\alpha_0)^{O(k)}$ and $\norm{\hat q_j}_2 \leq (d/\alpha_0)^{O(k)}$.
Choosing the implicit constants in \eqref{EQ:generalcovariance:LPapproximate} sufficiently large, these bounds imply that every minimizer solves \eqref{EQ:generalcovariance:LPapproximate}.

Thus, it remains to argue how we can solve \eqref{EQ:generalcovariance:normreformulation}.
For fixed \(\hat{p}_j\), the above system tries to minimize the squared Euclidean norm of
\[
    \begin{pmatrix} B\\\eta I \end{pmatrix}\hat{q}_j - \begin{pmatrix} -A_j\hat{p}_j\\0\end{pmatrix}.
\]
This is a linear least squares system that has the explicit solution
\begin{align*}
    \hat{q}_j(\hat{p}_j) &= \left(\begin{pmatrix} B^\top &\eta I \end{pmatrix}\begin{pmatrix} B\\\eta I \end{pmatrix}\right)^{-1}\begin{pmatrix} B^\top &\eta I \end{pmatrix}\begin{pmatrix} -A_j\hat{p}_j\\0\end{pmatrix}\\
    &= -(B^\top B+\eta^2I)^{-1}B^\top A_j\hat{p}_j.
\end{align*}
Substituting this into \eqref{EQ:generalcovariance:normreformulation}, the problem becomes the problem of finding a minimum singular value of a certain matrix, which we can solve efficiently.

\paragraph{Finding $\hat{s}_j$.}
As before, finding the minimum of $\norm{p_jr-q_j}_{L_2(U)}$ is a linear least squares problem in the coefficients of $r$.
More precisely, write $r(x) = r^0 + \sum_{i=1}^d r^i x_i$ and set the derivative of $\norm{p_jr-q_j}_{L_2(U)}^2$ with respect to each $r^i$ to zero.
This gives a linear system whose unique solution is $\hat{s}_j$, where uniqueness follows since $p_j \neq 0$ implies $p_j r \neq 0$ for every non-zero $r \in \R[x]_{\leq 1}$.

\paragraph{Runtime analysis.}
The preconditioning takes $n_\mathrm{pre} \cdot \poly(d)$ time, and transforming and clipping the recovery samples takes $O(n_\mathrm{rec} \cdot d^2)$ time.
The matrices involved in \eqref{EQ:generalcovariance:normreformulation} have size $d^{O(k)}$, as $p_j$ and $q_j$ are polynomials of degree at most $k+2$ and $k+3$, respectively, and we are evaluating on polynomials $f$ of degree at most $3k+7$.
The moments under $U$ are known: for a monomial $x^\beta$, the moment is zero if any $\beta_i$ is odd, and otherwise equals $\prod_i\rho^{\beta_i}/(\beta_i+1)$.
Thus, we can perform Gram-Schmidt using the moments up to degree $6k+14$ in $d^{O(k)}$ time.
The resulting basis polynomials and their derivatives can be evaluated from their coefficients in $d^{O(k)}$ time per sample.
Hence, we can compute the empirical matrices and solve the singular value problem in time $n_\mathrm{rec} \cdot d^{O(k)}$.
Similarly, the linear system used to find $\hat{s}_j$ has $O(d)$ unknowns.
Its entries are moments under $U$ of degree-$O(k)$ polynomials and can likewise be computed in $d^{O(k)}$ time.
Thus, we can solve this system in time $\poly(d)$.
The final steps of the algorithm only involve computing some matrix-vector products as well as inverting a $d \times d$ matrix, so they can all also be performed in time $\poly(d)$.
Overall, the runtime is $n \cdot d^{O(k)}$.

\paragraph{What if \eqref{EQ:generalcovariance:concentration} fails.}
In case \eqref{EQ:generalcovariance:concentration} does not hold, we can still run the procedure as described above.
We first do the preconditioning and clipping.
If the retention check fails, we return \textsc{Fail}; otherwise, we solve \eqref{EQ:generalcovariance:normreformulation} and compute $\hat{s}_j$ as above.
This still runs in the same runtime.
However, it is not clear whether the algorithm finds a solution to \eqref{EQ:generalcovariance:LPapproximate}. 
\end{proof}

\subsection{Boosting the success probability}
In this section, we prove how to boost the success probability of our algorithm.
\begin{corollary}[Confidence amplification]
\label{COR:generalcovariance:highprobability}
Under the assumptions of \Cref{THM:generalcovariance:main},
for every $\varepsilon,\delta\in(0,1)$, given
\[
    n\geq
    \log(1/\delta)/\varepsilon^2
    \cdot\paren*{d/\alpha_0}^{O(k)}
\]
independent samples from
$\truncatedGauss{\mu_0}{\Sigma_0}{S_0}$,
there is an algorithm that runs in $nd^{O(k)}+O(d^3\log^2 (1/\delta))$ time and, with probability at least $1-\delta$, outputs $\hat\mu_0\in\R^d$ and $\widehat\Sigma_0\succ0$ such that
\[
    \TVdist\paren*{
        \Gauss{\mu_0}{\Sigma_0},
        \Gauss{\hat\mu_0}{\widehat\Sigma_0}
    }\leq\varepsilon.
\]
\end{corollary}

\begin{proof}
Write $G=\Gauss{\mu_0}{\Sigma_0}$.
For distributions $P,Q$ with densities $p,q$, let
\[
    H(P,Q)\coloneqq
    \paren*{\int_{\R^d}(\sqrt{p}-\sqrt{q})^2}^{1/2}.
\]
This is called the Hellinger distance.
It satisfies (see e.g.\ \cite[equation (2.20)]{tsybakov2009introduction})\footnote{We use the Hellinger distance here since (unlike the TV-distance) it is efficiently computable and (unlike the KL-divergence) it satisfies the triangle inequality.}
\[
    \TVdist\paren*{P,Q}
    \leq H(P,Q)
    \leq \sqrt{D_{\mathrm{KL}}(P\|Q)}.
\]

Run \Cref{ALG:generalcovariance:mainalgorithm} on
$L=O(\log(1/\delta))$ independent batches,
each with accuracy $\varepsilon/3$ and failure probability
$0.01$, with a sufficiently large implicit constant in $L$.
Denote the resulting Gaussians by $G_1,\ldots,G_L$,
replacing any \textsc{Fail} output by $\Gauss{0}{I_d}$.
The parameter bounds in the proof of
\Cref{PROP:generalcovariance:utility}, together with the
Gaussian KL formula, give
\[
    H(G_i,G)
    \leq \sqrt{D_{\mathrm{KL}}(G_i\|G)}
    \leq \varepsilon/3
\]
with probability at least $0.99$ for each run.
We call such an estimate good.
By a Chernoff bound, with probability at least $1-\delta$,
strictly more than half the estimates are good.

We now return any $G_i$ satisfying
\[
    \abs*{\{j\in[L]:H(G_i,G_j)\leq 2\varepsilon/3\}}>L/2,
\]
or we return \textsc{Fail} if none exists.
On the above event that strictly more than half of the estimates are good, every good estimate satisfies this
condition (all good estimates are $\varepsilon/3$-close to the true Gaussian), so a choice exists. Moreover, the selected
estimate has a good neighbour $G_j$, and hence
\[
    \TVdist\paren*{G_i,G}
    \leq H(G_i,G)
    \leq H(G_i,G_j)+H(G_j,G)
    \leq\varepsilon.
\]

It remains to argue about the runtime.
The only thing we need to show is that we can compute all the $H(G_i, G_j)$ in time $O(d^3\log^2 (1/\delta))$.
We have that, if $P=\Gauss{a}{A}$,
$Q=\Gauss{b}{B}$, and $M=(A+B)/2$, then
\[
    H(P,Q)^2
    =
    2-2\frac{\det(A)^{1/4}\det(B)^{1/4}}{\det(M)^{1/2}}
    \exp\paren*{-\frac18(a-b)^\top M^{-1}(a-b)}.
\]
Thus each comparison takes $O(d^3)$ time, which completes the proof.
\end{proof}

\section{Information-theoretic lower bound for learning with PTF truncation}\label{APP:statisticallowerbound}
As discussed in \Cref{SEC:INTRO:lowerboundcomparison}, the construction of \cite{diakonikolas2024statistical} already gives a degree-dependent SQ lower bound at an accuracy that depends on the degree.
However, their query-count and tolerance lower bound does not apply to arbitrary sample-based algorithms; their hard family can in fact be learned information-theoretically with $\poly(d/\varepsilon)$ samples.
Here we give a different hard family for which, for each fixed $k\geq4$, for sufficiently large $d$, $d^{\Omega(k)}$ samples are necessary when the set is a PTF of degree at most $k$, even at fixed accuracy and surviving mass.
This holds without computational restrictions, with known identity covariance and only two possible means.
Thus the linear dependence on $k$ in the dimension exponent of our upper bound is necessary even information-theoretically.

\paragraph{Intuition.}
We only hide the sign of the first coordinate of the mean.
Write $x=(t,y)\in\R\times\R^{d-1}$ and consider the two Gaussians with means $\xi a e_1$, where $\xi\in\{-1,+1\}$ and $a=1/4$.
Imagine first that we could retain each sample independently with probability
\[
    w_\xi(t)=\exp\left(-\frac{(t+\xi a)^2}{2}\right).
\]
This filter favors values of $t$ opposite to the underlying mean, exactly canceling the mean shift: if $\phi$ denotes the standard normal density, then
\[
    \phi(t-\xi a)w_\xi(t)
    =\frac{e^{-t^2-a^2}}{\sqrt{2\pi}}.
\]
After normalization, both signs therefore give the same distribution, with first coordinate $\mathcal N(0,1/2)$.
The other coordinates remain independent standard Gaussians, and the filter retains a constant fraction of samples.

The difficulty is that truncation must use one fixed set, rather than a fresh random decision for every sample.
We use the remaining coordinates $y$ to make a fixed polynomial rule behave like this random filter.
Choose two independent random homogeneous degree-$q$ polynomials $P_1,P_2$ (we will take $q=\lfloor(k-2)/2\rfloor$ later) such that, for every fixed nonzero $y$, the values $P_\ell(y)/\norm{y}_2^q$ are independent standard Gaussians over the choice of coefficients.
The sum of their squares has a $\chi^2_2$ distribution, whose tail probability at $u\geq0$ is $e^{-u/2}$.
Consequently, the rule
\[
    P_1(y)^2+P_2(y)^2\geq(t+\xi a)^2\norm{y}_2^{2q}
\]
retains each fixed point with probability exactly $w_\xi(t)$ over the random polynomials.
For every fixed choice of coefficients, this is a single polynomial threshold set of degree $2q+2 \leq k$.

Reusing the polynomials introduces dependence between their values at different points.
We choose their coefficients so that the correlation between the normalized values at $y$ and $z$ is $\langle y/\norm{y}_2,z/\norm{z}_2\rangle^q$.
Independent Gaussian directions are nearly orthogonal, and the $q$-th power makes this correlation smaller still.
For fixed $q$, a covariance calculation shows that on $n\ll d^{q/2}$ independent proposals, the polynomial values are close in total variation to fresh independent Gaussians.
Thus, a short sample sequence cannot distinguish a polynomial rule chosen once at random from the ideal random filter.
The information about the sign is hidden in the dependence created by reusing the same unknown polynomials; increasing their degree makes this dependence harder to detect.
The proof also controls the retained mass, so that this comparison applies to samples from the normalized truncated distributions.

\paragraph{Relation to earlier constructions.}
Random truncations that hide different Gaussian means already appear in \cite[Section~4]{daskalakis2018efficient} and \cite[Section~5]{kontonis2019efficient}.
We combine this idea with the random-polynomial and finite-proposal comparison of \cite[Section~4]{de2024detecting}, whose lower bound concerns detecting truncation of the Boolean cube.
The two independent polynomials above realize the required retention probability exactly while keeping the degree of the PTF defining the truncation set bounded.

\begin{theorem}[Formal version of \Cref{THM:INTRO:lowerbound}]\label{LEM:APP:statisticallowerbound}
    Let $k \geq 4$ be fixed.
    For sufficiently large $d$, any estimator solving \Cref{P:truncatedlearning} with $\varepsilon=1/20$ and success probability at least $2/3$ on every instance satisfying $\Sigma = I_d$, $\mu \in \{-\tfrac{1}{4}e_1, \tfrac{1}{4}e_1\}$ and $\Gauss{\mu}{I_d}(S)\geq\frac12$, where $S$ is a polynomial threshold function of degree at most $k$, needs at least $d^{\Omega(k)}$ samples (and hence the same holds for estimators that work when $S$ ranges over all sets with $\bvd{S} \leq k$).
\end{theorem}

\begin{proof}
We first fix some notation that we will use throughout the proof. Let $q = \lfloor (k-2)/2 \rfloor \geq 1$ (since $k \geq 4$).
Note that $2q+2 \leq k$.
Define
\[
    r = r_{d,q} \coloneqq \prod_{j=1}^q\frac{2j-1}{d+2j-3}.
\]
Let $r_0$ be a sufficiently small universal constant.
We will show that, if $r \leq r_0$ (which holds for large enough $d$), then any estimator as in the theorem needs $\Omega(1/\sqrt{r})$ samples.
At the end, we convert this into the bound claimed in the theorem with the above choice of $q$.

We write $x=(t,y)\in\R\times\R^{d-1}$.
Set $a=1/4$, and let $G_\xi=\Gauss{\xi a e_1}{I_d}$ for $\xi\in\{-1,+1\}$.
We will construct two distributions over instances satisfying the hypotheses of the theorem (i.e.\ our instance will be random). These two distributions (one for each $\xi \in \{\pm 1\}$) will first sample a truncation set $S_{\xi,g}$ (defined below) and then sample from $\truncatedGauss{\xi a e_1}{I_d}{S_{\xi,g}}$ (for now fixed $S_{\xi,g}$).
We will show that the distributions of $n$ samples averaged over the choice of $S_{\xi,g}$ will be close to each other and hence we cannot distinguish these two distributions (for small $n$), which a learner would need to be able to do as $G_{+1}$ and $G_{-1}$ are separated in TV-distance by a constant.

\paragraph{Step 1: Random polynomial truncations.}
For $\ell\in\{1,2\}$ and $(i_1,\ldots,i_q)\in[d-1]^q$, draw independent standard Gaussian coefficients $g^{(\ell)}_{i_1,\ldots,i_q}$ and set
\[
    P_\ell(y)=\sum_{i_1,\ldots,i_q\in[d-1]} g^{(\ell)}_{i_1,\ldots,i_q}y_{i_1}\cdots y_{i_q} \quad\text{and}\quad
    Z_\ell(y)=\frac{P_\ell(y)}{\norm{y}_2^q}\quad(y\neq0).
\]
Let $g$ denote all the coefficients and define
\begin{equation}\label{EQ:APP:lowerboundset}
    S_{\xi,g}=\{(t,y)\mid P_1(y)^2+P_2(y)^2-(t+\xi a)^2\norm{y}_2^{2q}\geq0\}.
\end{equation}
The defining polynomial has degree $2q+2 \leq k$ and is nonzero, since its coefficient of $t^2$ (when viewed as a polynomial in $t$) is $-\norm{y}_2^{2q}$.
Hence, for every $g$, $S_{\xi,g}$ is a PTF of degree at most $k$.
For fixed $y\neq0$, over the draw of $g$ the two values $Z_1(y),Z_2(y)$ are independent standard Gaussians and we have that, for $z \neq 0$,
\begin{equation}\label{EQ:APP:lowerboundkernel}
    \E_g[Z_\ell(y)Z_\ell(z)]
    =\left\langle\frac{y}{\norm{y}_2},\frac{z}{\norm{z}_2}\right\rangle^q.
\end{equation}
Furthermore, since $P_1$ only depends on $g^{(1)}$ and $P_2$ only depends on $g^{(2)}$, $Z_1$ and $Z_2$ are independent processes; in particular, for $y,z \neq 0$,
\[
    \E_g[Z_1(y)Z_2(z)] = 0.
\]
In the following, we will exclude points $(t,y)$ with $y = 0$ (as $Z_\ell$ is not defined there and the arguments below might fail).
Since the set of such points has measure zero, we can do that without loss of generality.

The $\chi^2_2$ tail identity gives, for fixed $(t,y) \in \R \times (\R^{d-1}\setminus \{0\})$ (using that $Z_1(y)^2 + Z_2(y)^2 \sim \chi_2^2$)
\[
    \Pr_g[(t,y)\in S_{\xi,g}] = \Pr_g[Z_1(y)^2 + Z_2(y)^2 \geq (t + \xi a)^2] = w_\xi(t),
\]
for $w_\xi(t)$ as in the intuition section above.
For $X = (T,Y) \sim G_\xi$ (independent of $g$), we also get that
\[
    A\coloneqq\E_g[G_\xi(S_{\xi,g})] = \E_g\E_X[\mathbbb{1}_{X \in S_{\xi,g}}] = \E_X\Pr_g[X \in S_{\xi,g}] = \E_T[w_\xi(T)]=\frac{e^{-a^2}}{\sqrt2}>0.66,
\]
where the last step follows by direct integration.
As calculated in the intuition section above, if we retain samples $(T,Y)$ from $G_\xi$ independently with probabilities $w_\xi(T)$, then we get independent samples from
\[
    R\coloneqq\mathcal N\!\left(0,\operatorname{diag}(1/2,1,\ldots,1)\right),
\]
regardless of $\xi$.

\paragraph{Step 2: Comparison with independent retention.}
We now want to argue that if we see few proposals, retaining them based on a single (random) truncation set $S_{\xi,g}$ for all proposals is essentially the same as if we retained them independently.
Formally, fix $\xi \in \{\pm 1\}$ and draw $N$ independent proposals $X_i=(T_i,Y_i)$ from $G_\xi$, independently of $g$.
Conditional on these proposals, the vector
$(Z_1(Y_1),\ldots,Z_1(Y_N),Z_2(Y_1),\ldots,Z_2(Y_N))$
is a centered Gaussian (as each coordinate is linear in $g$) with covariance $B=\operatorname{diag}(K,K)$ (by the computations above), where
\[
    K_{ij}=\left\langle\frac{Y_i}{\norm{Y_i}_2},\frac{Y_j}{\norm{Y_j}_2}\right\rangle^q.
\]
For every positive definite $B$, by \cite[Theorem 1.1]{devroye2023totalvariationdistancehighdimensional} we have (with a universal constant)
\begin{equation}\label{EQ:APP:lowerboundGaussianTV}
    \TVdist(\mathcal N(0,B),\mathcal N(0,I))\leq O\paren*{\norm{B-I}_F}.
\end{equation}
If $B$ is singular, then it has a zero eigenvalue and thus $\norm{B-I}_F \geq 1$, and the conclusion still holds (as the TV-distance is upper bounded by 1).

We want to understand the expectation of $K_{ij}^2$ for $i \neq j$ ($K_{ii} = 1$).
The directions $Y_i/\norm{Y_i}_2$ are independent and uniform on $\mathbb S^{d-2}$.
Let $U,V\overset{i.i.d.}{\sim}\operatorname{Unif}(\mathbb S^{d-2})$.
We get that $\E_{Y_i,Y_j}[K_{ij}^2] = \E_{U,V}[\langle U,V\rangle^{2q}] = \E_V[V_1^{2q}]$ (by rotational invariance).
Let $W \sim \Gauss{0}{I_{d-1}}$ and write $\rho = \norm{W}_2$ and $V = W/\rho$. Then, we have that $V \sim \operatorname{Unif}(\mathbb S^{d-2})$ and that $\rho$ and $V$ are independent.
Since $W_1 = \rho V_1$, we get that
\[
    \E_V\bracket*{V_1^{2q}} = \frac{\E_W\bracket*{W_1^{2q}}}{\E_\rho\bracket*{\rho^{2q}}}.
\]
$W_1$ is a standard Gaussian and $\rho^2 \sim \chi_{d-1}^2$.
Using formulas for the moments of these distributions, we get that
\[
    \E_W[W_1^{2q}] = (2q-1)!! = \prod_{j=1}^q (2j-1) \quad\text{and}\quad \E_\rho[\rho^{2q}] = \prod_{j=1}^q (d+2j-3).
\]
Hence, we get that $\E_V[V_1^{2q}] = r$.
It follows that $\E_{Y_1,\ldots,Y_N}[\norm{B-I}_F^2] = 2 \sum_{i\neq j} \E_{Y_1,\ldots,Y_N}[K_{ij}^2]=2N(N-1)r$ since $B-I$ consists of two copies of $K-I$ as its diagonal blocks.

We now want to relate $N$ proposals as described above to the idealized (`independent') setting where instead of $Z_1(Y_i)$ and $Z_2(Y_i)$ we draw fresh independent standard Gaussians for each proposal $X_i$.
Since the proposals $X_i$ have the same law in both experiments, the TV-distance between the joint laws of $(X_i)_i$ with their values in the two experiments (either $Z_1(Y_i)$ and $Z_2(Y_i)$ in the `polynomial' experiment or fresh independent standard Gaussians in the `independent' experiment) is at most $\E_{X_1, \ldots, X_N}[\TVdist(\Gauss{0}{B},\Gauss{0}{I})]$.
Using \eqref{EQ:APP:lowerboundGaussianTV} and Cauchy--Schwarz, we can bound this by
\[
    \E_{X_1, \ldots, X_N}[\TVdist(\Gauss{0}{B},\Gauss{0}{I})] \leq O(\E_{X_1, \ldots, X_N}[\norm{B-I}_F]) \leq O\paren*{\sqrt{\E_{X_1, \ldots, X_N}[\norm{B-I}_F^2]}} \leq O(N \sqrt{r}).
\]
We now apply the deterministic acceptance rule $Z_1(Y_i)^2+Z_2(Y_i)^2\geq(T_i+\xi a)^2$ to both experiments, where in the independent experiment we use fresh Gaussian values instead of $Z_\ell(Y_i)$.
In the independent experiment, this is exactly independent retention with probability $w_\xi(T_i)$ for proposal $i$.
In the polynomial experiment, every individual retention probability is the same as in the independent experiment, but the retention decisions now follow a single (random) set $S_{\xi,g}$.
Thus, as data processing cannot increase the TV-distance, if $\mathcal P_{\xi,N}$ and $\mathcal I_{\xi,N}$ denote the laws of the proposals together with their retention decisions in the polynomial and independent experiments (averaged over $g$ in the polynomial experiment), respectively, then
\begin{equation}\label{EQ:APP:lowerboundproposals}
    \TVdist(\mathcal P_{\xi,N},\mathcal I_{\xi,N})\leq O(N\sqrt r).
\end{equation}

\paragraph{Step 3: Ensuring constant surviving mass.}
The map $(t,y) \mapsto (-t,y)$ maps $G_{+1}$ to $G_{-1}$ and maps $S_{+1,g}$ to $S_{-1,g}$ (as $P_\ell$ does not depend on $t$ and $(t-a)^2 = (-t + a)^2$).
Hence, we have that $G_{+1}(S_{+1,g})=G_{-1}(S_{-1,g})$ for every $g$.
We write this common mass as $M(g)$.
We want to show that for most $g$ this is at least $1/2$ (i.e.\ most of the instances satisfy the assumptions of the theorem).

For $N=2$, the probability that both proposals are retained is $\E_g[M(g)^2]$ in the polynomial experiment (the retention decisions are independent given $g$ and each has retention probability $M(g)$) and $A^2$ in the independent experiment.
By step 2 (see \eqref{EQ:APP:lowerboundproposals}), $\mathcal P_{\xi,2}$ and $\mathcal I_{\xi,2}$ have TV-distance $O(\sqrt{r})$ and hence $\abs{\E_g[M(g)^2] - A^2} \leq O(\sqrt{r})$.
Using $\E_g M(g)=A$, we get $\Var_g[M(g)] = \abs{\E_g[M(g)^2] - A^2} \leq O(\sqrt{r})$.
Consequently, Chebyshev's inequality gives, using $A > 0.66$,
\[
    b \coloneqq \Pr_g[M(g)<1/2] \leq \Pr_g\bracket*{\abs{M(g)-A} > A - \frac{1}{2}}\leq O\paren*{\frac{\sqrt r}{(A-1/2)^2}}\leq O\paren*{\sqrt r}.
\]
Since $r \leq r_0$, we have $b < 1$ (for small enough $r_0$).
Hence, the event $E=\{M(g)\geq1/2\}$ has positive probability.
For both signs, we now condition the coefficient distribution on $E$.
Then, every resulting instance satisfies the assumptions of the theorem (the mass assumption holds because of this conditioning; all other assumptions hold for all $g$).
Calling the modified polynomial experiment (with $g$ drawn conditional on $E$) $\mathcal P'_{\xi,N}$, we get that the TV-distance between $\mathcal P_{\xi,N}$ and $\mathcal P'_{\xi,N}$ is at most the TV-distance between the original distribution on $g$ and the new one (by data processing as given $g$ the experiments are the same).
This TV-distance is at most $b$ (the probability of the complement of $E$).

\paragraph{Step 4: Passing to retained samples.}
Let $L_{\xi,n}$ be the law of $n$ samples (averaged over $g$) obtained by first drawing $g$ conditional on $E$ and then drawing $n$ independent samples from $G_\xi|_{S_{\xi,g}}$.
Fix $n\geq1$ and take $N = \lambda n$ for a sufficiently large universal constant $\lambda$.
For both $\mathcal P'_{\xi,N}$ and $\mathcal I_{\xi,N}$, we now use the $N$ proposals and output the first $n$ retained proposals (if at least $n$ points are retained; otherwise we output a failure symbol).
Our goal now is to show that $L_{\xi, n}$ is close to $R^{\otimes n}$ for each $\xi \in \{\pm 1\}$ (where $R$ is $\mathcal N\!\left(0,\operatorname{diag}(1/2,1,\ldots,1)\right)$ as in step 1).

We get the samples for $L_{\xi,n}$ by rejection sampling until we retain $n$ points (as given $g$, samples from $G_\xi|_{S_{\xi,g}}$ can be drawn by rejection sampling).
Using the same proposals and $g$, this differs from the capped output of $\mathcal P'_{\xi,N}$ above only when fewer than $n$ of the $N$ proposals are retained.
We can bound this probability using a Hoeffding bound.
Given $g$, the retention decisions are independent and each has probability $M(g)$.
Since $M(g)\geq1/2$, the probability that we retain fewer than $n$ proposals can be bounded by $\exp(-N/8)$ (for $\lambda \geq 4$; uniformly over $g \in E$).
Hence, the TV-distance between the capped output of $\mathcal P'_{\xi,N}$ and $L_{\xi,n}$ is at most $\exp(-N/8)$.
Similarly, $\mathcal I_{\xi,N}$ has retention probability $A>0.66$, so its capped output is likewise within $\exp(-N/8)$ of $R^{\otimes n}$ (here, each retained proposal is an independent sample from $R$ as argued in step 1).
By \eqref{EQ:APP:lowerboundproposals} as well as data processing, we get that the TV-distance between the capped output of $\mathcal I_{\xi,N}$ and the capped output of $\mathcal P'_{\xi,N}$ is at most $b + O(N\sqrt{r})$ (where the $b$ comes from going between $\mathcal P'$ and $\mathcal P$).
Combining all this, we get that, using $b \leq O(\sqrt{r})$,
\begin{equation}\label{EQ:APP:lowerboundmixture}
    \TVdist(L_{\xi,n},R^{\otimes n}) \leq O(N \sqrt{r}) +2 \exp(-N/8).
\end{equation}
We now choose $\lambda$ large enough such that the last term is at most $1/24$ for every $n\geq1$ (we can do this as $N = \lambda n \geq \lambda$).
For $n \leq c/\sqrt{r}$ for a sufficiently small universal constant $c$ (depending on the universal constant $\lambda$), also the first term is at most $1/24$.
With this, we get that $\TVdist(L_{\xi,n},R^{\otimes n}) \leq 1/12$ for each $\xi \in \{\pm 1\}$.
Thus, by the triangle inequality, we conclude that
\[
    \TVdist(L_{+1,n},L_{-1,n})\leq1/6.
\]

\paragraph{Step 5: From recovery to testing.}
Let $\Phi$ be the standard normal cumulative distribution function.
The two underlying Gaussians satisfy
\[
    \TVdist(G_{+1},G_{-1}) = \TVdist(\mathcal{N}(a,1), \mathcal{N}(-a,1))=2\Phi(a)-1>1/10.
\]
Using an estimator with TV-error at most $1/20$, we can therefore build a tester that identifies the sign (whenever the estimator succeeds), by choosing whichever of $G_{+1},G_{-1}$ is closer to the output of the estimator in TV-distance.
If the estimator succeeds with probability at least $2/3$ for every fixed instance that satisfies the hypotheses of the theorem, then this tester succeeds with probability at least $2/3$ under each mixture $L_{\xi,n}$ (as every instance used to generate $L_{\xi,n}$ is one that satisfies the hypotheses of the theorem by step 3).

However, by \cite[Theorem 2.2(i)]{tsybakov2009introduction}, if the TV-distance between $L_{+1,n}$ and $L_{-1,n}$ is at most $1/6$, then the maximum error probability over $L_{+1,n}$ and $L_{-1,n}$ of any tester is lower bounded by
\[
    \frac{1-\frac{1}{6}}{2} = \frac{5}{12} > \frac{1}{3},
\]
yielding a contradiction.
Hence, in order to solve the estimation problem with success probability at least $2/3$ on every instance satisfying the hypotheses, we need $n > c / \sqrt{r_{d,q}}$ samples ($n=0$ clearly cannot solve the estimation problem).

Finally, for every term in the product defining $r_{d,q}$ we have (where $1 \leq j \leq q$)
\[
    \frac{2j-1}{d+2j-3} \leq \frac{2q}{d-1}
\]
and as there are $q$ factors, we get
\[
    r_{d,q}^{-1/2} \geq \left(\frac{d-1}{2q}\right)^{q/2} \geq \paren*{\Omega\paren*{\frac{d}{q}}}^{q/2}.
\]
By the choice $q=\lfloor(k-2)/2\rfloor$, this becomes $d^{\Omega(k)}$ for large enough $d$ (e.g.\ $d \gg k^2$).
\end{proof}

\appendix
\section{Formal proofs for \texorpdfstring{\Cref{SEC:discussion}}{Section 4}}\label{APP:discussionproofs}
\addtocontents{toc}{\protect\setcounter{tocdepth}{1}}
\subsection{Formal proofs for \texorpdfstring{\Cref{sec:discussion:learning-set}}{Section 4.1}}
\label[appendix]{app:learning-set}
In this section, we prove two results on the solutions $p$ to our system \eqref{EQ:TO:LP}.
First, we prove the following lemma that shows that there are solutions that do not vanish on the boundary of the truncation set.

\begin{lemma}[Formal version of \Cref{lem:discussion:nonvanishing}]
\label{LEM:APP:nonvanishing}
For every $d \geq 17$, there are a set $S\subseteq\R^{d+1}$ with $\bvd{S}\leq5$ and $\Gauss{0}{I_{d+1}}(S)\geq3/4$, and a degree-$4$ polynomial $p$ with $\gaussLP{p}{2}{d+1}=1$, such that $p_j=p$ and $q_j(u)=u_jp(u)$ satisfy \eqref{EQ:discussion:momentidentities} for every coordinate $j$, with $(\mu,\Sigma)=(0,I_{d+1})$ and $k=5$, but $p$ is nonzero on some of $\partial S$.
\end{lemma}

\begin{figure}[ht]
\centering
\includegraphics{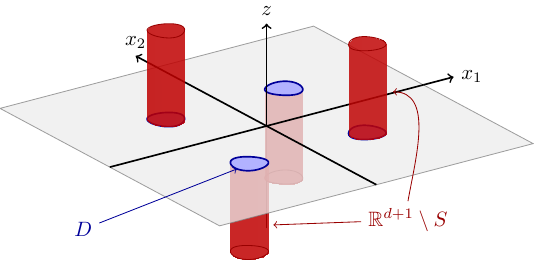}
\caption{The construction from \Cref{LEM:APP:nonvanishing} for $d=2$. The islands $D$ (blue) lie in the
plane $z=0$, one in each orthant. The complement of $S$ (red) lies below the islands where $\chi(x)=1$ and
above the islands where $\chi(x)=-1$; the red columns continue indefinitely.}
\label{FIG:appendix:nonvanishing}
\end{figure}

\begin{proof}
We write points in $\R^{d+1}$ as $(x,z)\in\R^d\times\R$.
Define
\[
    h(x)\coloneqq\sum_{i=1}^d(x_i^2-1)^2-\frac{1}{4},
    \qquad D\coloneqq\{x\in\R^d\mid h(x)<0\},
    \qquad \chi(x)\coloneqq\prod_{i=1}^d\sign(x_i),
\]
and let
\[
    S\coloneqq\{(x,z)\in\R^{d+1}\mid x\notin D\text{ or }\chi(x)z\geq0\}.
\]
Intuitively, the set $D$ consists of `islands' around the points $\{-1,1\}^d$.
Importantly, the construction is symmetric around every coordinate hyperplane and these islands do not meet any
coordinate hyperplane.
The things that are not contained in the set $S$ are the points that are above (respectively below) $D$ (depending on which orthant $x$ lies in); see also \Cref{FIG:appendix:nonvanishing} for an illustration of this in three dimensions.
Thus, we have that
\[
 \partial S = \{(x,0) \mid x \in D\} \cup \{(x,z) \mid x \in \partial D \text{ and } \chi(x) z \leq 0\} \subseteq\{(x,z) \mid h(x)= 0 \text{ or } z=0\},
\]
so $\bvd{S}\leq5$ (as $h(x)\cdot z$ is a valid boundary vanishing polynomial).
Since $x\in D$ implies that ${1/\sqrt2<|x_i|<\sqrt{3/2}}$ for every $i$, each of which is an event of Gaussian probability less than $1/2$, we have $\delta\coloneqq\Gauss{0}{I_{d}}(D)\leq2^{-d}$.
For each $x\in D$, exactly one half of the $z$-axis is retained, so $\Gauss{0}{I_{d+1}}(S)=1-\delta/2\geq3/4$.
In particular, $\Gauss{0}{I_{d+1}}(\R^{d+1}\setminus S)\leq2^{-(d+1)}$.

Set $p(x,z)=h(x)/\gaussLP{h}{2}{d+1}$, so $\gaussLP{p}{2}{d+1}=1$.
For $x \in D$, we have $p(x,z) \neq 0$, so $p$ is indeed non-zero on some parts of the boundary of $S$.
We want to show that this choice is feasible for \eqref{EQ:discussion:momentidentities} (for $q_j(u) = u_j \cdot p(u)$).
By Gaussian integration by parts, we have that
\[
    \mathbb{E}_{X\sim\truncatedGauss{0}{I_{d+1}}{S}}
    \bracket*{f(X)q_j(X)-\partial_j(fp)(X)}
\]
is equal to the integral over the boundary $\partial S$ of $f \cdot p$ times the normal vector of the boundary (as well as the Gaussian density).
The contribution of the boundary where $h(x) = 0$ is $0$ as $p$ vanishes there.
The remaining boundary lies in $\{(x,0)\mid x\in D\}$, so only the $z$-direction has a nonzero normal
component.
Hence, for $j \neq d+1$, \eqref{EQ:discussion:momentidentities} holds and it remains to check the case $j = d+1$.
There, the contribution of the boundary is proportional to (note that the direction of the normal vector is different depending on $\chi(X)$)
\[
    \mathbb{E}_{X\sim\Gauss{0}{I_{d}}} \bracket*{\mathbbb{1}_D(X)\chi(X)h(X)f(X,0)}.
\] 
Since $\deg f\leq3\cdot5+1=16<d$, each monomial of $f(x,0)$ omits some $x_i$. Reflecting that coordinate preserves $D$ and $h$ and flips $\chi$, so each monomial's contribution is zero, which shows that $p$ is a solution to \eqref{EQ:discussion:momentidentities}.
\end{proof}

Next, we prove \Cref{lem:discussion:convex} that we restate below.

\LEMdiscussionconvex*

\begin{proof}
Feasibility gives $q_j=s_jp$, where $s_j(x)=(\Sigma^{-1}(x-\mu))_j$. Write $\phi_{\mu,\Sigma}$ for the Gaussian density and $n(x)$ for the outward unit normal at the
boundary points. Gaussian integration by parts turns \eqref{EQ:discussion:momentidentities} into
\[
    \int_{\partial S}p(x)f(x)n_j(x)
        \phi_{\mu,\Sigma}(x)\,\mathrm{d}\sigma(x)=0.
\]
Since $S$ is convex and has positive Gaussian mass, there are $b\in S$ and $r>0$ with $B(b,r)\subseteq S$.
For each $j$, take $f(x)=(x_j-b_j)p(x)$, whose degree is at most $k+1\leq3k+1$.
Summing over coordinates we obtain
\[
    \int_{\partial S}p(x)^2\langle x-b,n(x)\rangle
        \phi_{\mu,\Sigma}(x)\,\mathrm{d}\sigma(x)=0.
\]
At each boundary point $x$, the supporting hyperplane of $S$ with normal $n(x)$ has the whole ball $B(b,r)$ on its inner side.
Thus $\langle x-b,n(x)\rangle\geq r>0$.
The integrand is nonnegative and the Gaussian density is positive, so $p=0$ surface-almost everywhere on $\partial S$.
By continuity, this implies that $p=0$ on all of $\partial S$.
\end{proof}

\subsection{Formal proofs for \texorpdfstring{\Cref{SEC:discussion:alpha0}}{Section 4.3}}
\label[appendix]{APP:alpha0}
In this appendix, we prove \Cref{LEM:discussion:alpha0lowerbound}.
\LEMdiscussionalphazerolowerbound*
\begin{proof}
Let $\phi,\Phi$ denote the standard normal density and cumulative distribution function.
Set $a=\frac{\alpha_0}{2\phi(1)}$ and $S=[-a,a]$.
For some $t \in (0,1]$ to be chosen later, we write
\[
    G_0 = \mathcal{N}\paren*{0, 1}, \quad G_t=\mathcal{N}\paren*{0, \frac{1}{1+t}}, \quad Q_0 = G_0|_S \quad\text{and}\quad Q_t = G_t|_S.
\]
We want to show three things: 1) These are valid instances, i.e. the mass of the truncation set is at least $\alpha_0$; 2) $G_0$ and $G_t$ are far in TV-distance such that any learner with the claimed guarantee can distinguish them; and, 3) distinguishing $Q_0$ and $Q_t$ needs many samples.
Together, these will allow us to conclude the lemma.

\paragraph{Step 1: Valid instances.}
Let $\alpha_* = 2\phi(1)$. Since $\alpha_0 \leq \alpha_*$, we then have $a \leq 1$.
First, we have $G_t(S) = 2\Phi(a\sqrt{1+t})-1 \geq 2\Phi(a) - 1 = G_0(S)$ because $\Phi$ is increasing.
Second, we have $G_0(S) \geq 2a \phi(1) = \alpha_0$ because the density of $G_0$ is lower bounded by $\phi(1)$ on $S$ as $a \leq 1$.
Hence, $G_t(S), G_0(S) \geq \alpha_0$, so both are valid instances.

\paragraph{Step 2: Far in TV-distance.}
We have $G_0([-1,1]) = 2\Phi(1)-1$ and $G_t([-1,1]) = 2\Phi(\sqrt{1+t}) -1$.
Thus, since $\TVdist(G_0,G_t) \geq \abs{G_0([-1,1]) - G_t([-1,1])}$, we can lower bound the TV-distance by
\[
    \TVdist(G_0,G_t) \geq 2\bigl(\Phi(\sqrt{1+t})-\Phi(1)\bigr) = \int_0^t\frac{\phi(\sqrt{1+u})}{\sqrt{1+u}}\,\mathrm{d}u \geq \frac{\phi(\sqrt2)}{\sqrt2} \cdot t,
\]
where the equality uses the fundamental theorem of calculus and the last step follows since the integrand is decreasing in $u$ and $t \leq 1$.

\paragraph{Step 3: Hard to distinguish using few samples.}
Taking the ratio of the densities of $Q_0$ and $Q_t$ gives (using that the density for $Q_t$ on $S$ is $\sqrt{1+t} \phi(x) \exp\paren*{-\frac{t}{2}x^2}/G_t(S)$), for $x \in S$,
\[
    \frac{dQ_t}{dQ_0}(x) = \frac{\sqrt{1+t} \phi(x) \exp\paren*{-\frac{t}{2}x^2}/G_t(S)}{\phi(x)/G_0(S)} = \exp\paren*{-\frac{t}{2}x^2} \cdot \frac{\sqrt{1+t} G_0(S)}{G_t(S)}.
\]
Taking expectation with respect to $Q_0$ shows (as the expectation over $Y \sim Q_0$ of $\frac{dQ_t}{dQ_0}(Y)$ is equal to $1$)
\[
    \frac{G_t(S)}{\sqrt{1+t} G_0(S)} = \E_{Y \sim Q_0}\bracket*{\exp\paren*{-\frac{t}{2}Y^2}}.
\]
Together this gives
\[
    \frac{dQ_t}{dQ_0}(x) = \frac{\exp\paren*{-\frac{t}{2}x^2}}{\E_{Y \sim Q_0}\bracket*{\exp\paren*{-\frac{t}{2}Y^2}}}.
\]
By the definition of the KL divergence, we get that
\begin{align*}
    D_{\mathrm{KL}}(Q_0\|Q_t) &\coloneqq \E_{X \sim Q_0}\bracket*{\log\paren*{\frac{dQ_0}{dQ_t}(X)}}\\
    &= \log\paren*{\E_{X \sim Q_0}\bracket*{\exp\paren*{-\frac{t}{2}X^2}}} + \E_{Y \sim Q_0}\bracket*{\frac{t}{2}Y^2}\\
    &= \log\paren*{\E_{X\sim Q_0}\bracket*{\exp\paren*{-\frac{t}{2} \cdot \paren*{X^2-\E_{Y \sim Q_0}[Y^2]}}}}.
\end{align*}
Since for $X \sim Q_0$, we have $X^2 \in [0,a^2]$, Hoeffding's lemma applied to $X^2$ with $\lambda = -t/2$ (see e.g.\ \cite[Lemma~2.2]{boucheron2013concentration}) implies
\[
   D_{\mathrm{KL}}(Q_0\|Q_t) \leq \frac{t^2a^4}{32}.
\]

\paragraph{Step 4: Conclusion.}
Let $\varepsilon_* = \phi(\sqrt2)/(4\sqrt2)$.
Then, we choose $t=4\sqrt{2}\varepsilon/\phi(\sqrt2) \leq 1$  (as $\varepsilon \leq \varepsilon_*$).
With this choice of $t$ we have $\TVdist(G_0,G_t)\geq4\varepsilon$ by step 2.
We claim that this implies that an estimator that can learn with $n$ samples up to TV-error $\varepsilon$ with probability at least $2/3$ can be used to distinguish $Q_0$ and $Q_t$ with $n$ samples with error at most $1/3$ on each hypothesis.
Indeed, given samples from either $Q_0$ or $Q_t$, assume that the learner outputs some distribution $\hat{G}$.
If the samples come from $Q_0$, then, assuming the learner succeeds, i.e.\ $\TVdist(G_0, \hat{G}) \leq \varepsilon$,
\[
    \TVdist(G_t, \hat{G}) \geq \TVdist(G_t, G_0) - \TVdist(G_0, \hat{G}) \geq 4\varepsilon - \varepsilon > \varepsilon,
\]
and hence $\TVdist(G_t, \hat{G}) > \TVdist(G_0, \hat{G})$.
Similarly, if the samples come from $Q_t$ (and the learner succeeds), then $\TVdist(G_t, \hat{G}) < \TVdist(G_0, \hat{G})$.
Thus, we can use the following tester: If $\TVdist(G_t, \hat{G}) > \TVdist(G_0, \hat{G})$, output $Q_0$; otherwise, output $Q_t$.
Since the tester is correct whenever the learner is, under both hypotheses this tester has failure probability at most $1/3$.

Hence, the KL version of the two-point testing bound \cite[Theorem~2.2(iii)]{tsybakov2009introduction} gives
\[
    \frac{2}{9} \leq D_{\mathrm{KL}}(Q_0^{\otimes n}\|Q_t^{\otimes n}) = nD_{\mathrm{KL}}(Q_0\|Q_t)
    \leq n \cdot \frac{t^2a^4}{32},
\]
where in the second step we used that $D_{\mathrm{KL}}(A^{\otimes n}\|B^{\otimes n}) = nD_{\mathrm{KL}}(A\|B)$ for any $A$ and $B$ and in the third step we used the result from step 3.
Solving this for $n$ and plugging in the choices for $t$ and $a$ shows that if there is a learner with $n$ samples, then we need to have
\[
    n \geq \Omega\paren*{\frac{1}{t^2a^4}} = \Omega\paren*{\frac{1}{\varepsilon^2 \alpha_0^4}}.
\]
Finally, $x^2-a^2$ vanishes on $\partial S=\{-a,a\}$, and no non-zero linear polynomial does, so ${\bvd{S}=2}$.
\end{proof}

\subsection{Formal proofs for \texorpdfstring{\Cref{SEC:discussion:beyond-Gaussian}}{Section 4.4}}
\label[appendix]{APP:beyond-Gaussian}
In this section, we formally restate and prove \Cref{LEM:discussion:rationalderivatives}.

\begin{lemma}[Formal version of \Cref{LEM:discussion:rationalderivatives}]\label{LEM:APP:rationalderivatives}
Let $k,r\geq1$ and let $P$ be a positive continuously differentiable density on a known connected open domain $\Omega \subseteq \R^d$, extended by zero elsewhere.
Suppose that, for each $j$, there are polynomials $A_j,B_j$ of degree at most $r$, with $B_j(x) \neq 0$ for every $x \in \Omega$, that satisfy
\begin{equation}\label{EQ:discussion:differentialidentity}
    \partial_j(B_jP)=(\partial_jB_j-A_j)P
    \qquad\text{weakly on }\R^d.
\end{equation}
If $\bvd{S}\leq k$, $P(S)>0$, and $P|_S$ has finite absolute moments up to degree $4k+4r$, then these exact moments determine $P$ and allow recovery of each $-\partial_j\log P=A_j/B_j$ in time $d^{O(k+r)}$.
\end{lemma}
In \eqref{EQ:discussion:differentialidentity}, $\partial_j(B_jP)$ denotes the weak derivative of $B_jP$.
With this definition, \eqref{EQ:discussion:differentialidentity} means that we have, for any smooth, compactly supported $\psi$,
\[
    - \int_{\R^d} (\partial_j \psi)(x) B_j(x) P(x) \mathrm{d}x = \int_{\R^d} ((\partial_j B_j)(x) - A_j(x)) P(x) \psi(x) \mathrm{d}x.
\]
If $B_j P$ is continuously differentiable everywhere, then, by integration by parts, the weak derivative is the same as the classical derivative and in the integral above, we can replace $-(\partial_j \psi)(x) B_j(x) P(x)$ by $\psi(x) (\partial_j(B_j P))(x)$.
We need this more general version as $B_j P$ is not differentiable on the boundary of $\Omega$ in some of the examples we consider; the weak formulation also ensures that integration by parts produces no boundary terms there.

\begin{proof}
Let $g$ be a nonzero polynomial of degree at most $k$ vanishing on $\partial S$ (which exists since $\bvd{S} \leq k$).
For any polynomial $h$ vanishing on $\partial S$, the function $h\ind_S$ is locally Lipschitz.
As $\partial S$ has zero measure (since it is contained in the zero set of a nonzero polynomial), we have that $\partial_j (h\ind_S) = \ind_S \partial_j(h)$ almost everywhere.
Testing \eqref{EQ:discussion:differentialidentity} against $h\ind_S$ (which we can do by smooth approximation as argued below) then gives 
\[
    \E_{P|_S}[\partial_j(B_jh)-A_jh]=0
    \qquad\text{whenever }\deg h\leq4k+3r.
\]
To be more precise, we apply the above to a smooth approximation of $h\ind_S$, and for unbounded $S$ (when $h\ind_S$ does not have compact support), we additionally first multiply it by a smooth function equal to one on a ball of radius $L$ and zero outside the ball of radius $2L$, then take a smooth approximation and let $L\to\infty$; the moment assumption makes the extra derivative terms tend to zero (as the degree of $h$ ensures that the required moments exist).

For each $j$, we now find a nonzero pair $p,q\in\R[x]_{\leq k+r}$ satisfying
\begin{equation}\label{EQ:discussion:generalstein}
    \E_{P|_S}[fq-\partial_j(fp)]=0
    \qquad\text{for all }f\in\R[x]_{\leq3k+3r}.
\end{equation}
This linear system uses moments up to degree $4k+4r$, and the choice $(gB_j,gA_j)$ (which is nonzero as $g \not\equiv 0$ and $B_j(x) \neq 0$ for every $x \in \Omega$) shows it is feasible by the preceding identity with $h=fg$.
Any nonzero solution has $p\not\equiv0$, since otherwise testing with $f=q$ forces $q\equiv0$.
We now set $R=A_jp-B_jq$ and $f=g^2B_jR$, which has degree at most $3k+3r$.
Applying \eqref{EQ:discussion:generalstein} for this $f$ and the identity above for $h=g^2Rp$ yields
\[
    0=\E_{P|_S}[g^2B_jRq-\partial_j(B_jg^2Rp)]
      =-\E_{P|_S}[g^2R^2].
\]
The zero set of a nonzero polynomial is a Lebesgue measure zero set and, since $P|_S$ has a density, it also has zero measure under $P|_S$.
Thus, since $g^2R^2$ is nonnegative, we get that $g R \equiv 0$ (otherwise the expectation would be strictly positive).
As $g \not\equiv 0$ by assumption, this implies that $R \equiv 0$.
Hence, we have $A_j p = B_j q$, and using $p$ and $q$, we can recover $q/p=A_j/B_j$.
On $\Omega$, \eqref{EQ:discussion:differentialidentity} holds pointwise (as $B_jP$ is continuously differentiable there) and thus it implies $-\partial_j \log P = A_j/B_j$ (using $P(x) > 0$ and $B_j(x) \neq 0$ for every $x \in \Omega$).
Therefore, the above allows for the recovery of $-\partial_j \log P$.
This determines $P$ up to a single constant factor on the connected domain $\Omega$, and since $P$ is a probability density, normalizing it to integrate to $1$ determines this factor.

Solving the system \eqref{EQ:discussion:generalstein} needs $d^{O(k+r)}$ time since it is a linear system in the coefficients of $p$ and $q$ and has size $d^{O(k+r)}$.
Note that the algorithm uses none of $A_j$, $B_j$, and $g$; these only appear in the analysis.
\end{proof}

\subsection{Formal proofs for \texorpdfstring{\Cref{SEC:discussion:GSAVCBVD}}{Section 4.5}}
\label[appendix]{APP:GSAandBVD}

In this section, we provide proofs for \Cref{LEM:discussion:GSAandBVD} and \Cref{LEM:discussion:VCandBVD} (which we formally restate below in \Cref{LEM:APP:VCandBVD}) from \Cref{SEC:discussion:GSAVCBVD}.

\LEMdiscussionGSAandBVD*

\begin{proof}
We may assume $1\leq k=\bvd{S}<\infty$, since for $k = \infty$ the conclusion is trivial and $k=0$ means that $S$ has empty boundary (thus, $S = \R^d$ or $S = \emptyset$, which both have zero Gaussian surface area). Choose a nonzero polynomial $p$ of degree $k$ that vanishes on $\partial S$. Ideally, we would want that $p$ changes sign at \emph{every} zero.
If this were true, then we could apply a result for PTFs due to \cite{Kane2011} (essentially the GSA of $S$ can then be related to the GSA of the PTF $\sign(p)$).

This is not true in general (e.g. in one variable $p(x) = x^2$ has a zero at $x=0$ but does not change sign there).
What we will show is that there is a different polynomial $q$ whose zero set contains the zero set of $p$ and which changes sign in at least some direction at every zero of $p$.
In one variable, we can achieve this by squaring and then differentiating. A root of multiplicity $m$ becomes a root of multiplicity $2m-1$, which is odd (and thus the polynomial changes sign there).

Choose some direction $v\in\R^d$ with $p_k(v) \neq 0$, where $p_k$ is the degree-$k$ homogeneous part of~$p$ (this exists since $p$ is of degree $k$, hence $p_k$ is not the zero polynomial).
For every fixed $z \in \R^d$, the restriction $h_z(t)\coloneqq p(z+tv)$ then has degree $k$ with leading coefficient $p_k(v)$.
Set
\[
  q\coloneqq D_v(p^2) = 2p D_v(p) \quad\text{and}\quad A\coloneqq\{x\in\R^d\mid q(x)<0\},
\]
where $D_v f\coloneqq v^\top\nabla f$ denotes the directional derivative along $v$.
Fix $z \in \R^d$.
The polynomial $q(z+tv)=(h_z^2)'(t)$ (in $t$) has degree $2k-1$.
In particular, we have $q \not\equiv 0$.
By the one-dimensional argument above, if $z$ is a zero of $p$, then we have that $q(z+tv)$ changes sign at $t=0$.
Thus, taking $z + t v$ for small enough $t>0$ and $t<0$ shows that every neighbourhood of $z$ meets both $A$ (hence $z \in \overline{A}$) and the open set $\{x\in\R^d\mid q(x)>0\}$, which is disjoint from $\overline A$ (hence, $z \not\in \mathrm{int}(\overline{A})$).
Therefore, we get that $z\in\partial\overline A$, so $\partial S\subseteq\{x\in\R^d\mid p(x)=0\}\subseteq \partial\overline{A}$.

Write $E_\delta$ for the closed $\delta$-neighbourhood of a set $E \subseteq \R^d$.
The boundary inclusion above gives $S_\delta \setminus S \subseteq (\partial S)_\delta \subseteq (\partial\overline{A})_\delta$.
Using the definition of GSA, we get
\[
    \GSA{S} \coloneqq \liminf_{\delta\downarrow0} \frac{\StdGauss(S_\delta \setminus S)}{\delta} \leq \liminf_{\delta\downarrow0}\frac{\StdGauss((\partial\overline{A})_\delta)}{\delta}.
\]
Since $q\not\equiv0$, \cite[Proposition~A.3]{Kane2011} applies to $A=\{x \in \R^d \mid q(x)<0\}$, which gives
\[
    \liminf_{\delta\downarrow0}\frac{\StdGauss((\partial\overline{A})_\delta)}{\delta} = 2\GSA{A}.
\]
Finally, since $q$ is a degree-$(2k-1)$ polynomial (as it is the derivative of a degree $2k$ polynomial), we can apply the Gaussian surface area bound \cite[Theorem~1.2]{Kane2011} for PTFs to $A$, which gives
\[
    \GSA{S} \leq 2 \GSA{A} \leq 2 \frac{2k-1}{\sqrt{2\pi}} \leq 2 \sqrt{2/\pi} k = 2 \sqrt{2/\pi} \bvd{S}. \qedhere
\]
\end{proof}

\begin{lemma}[Formal version of \Cref{LEM:discussion:VCandBVD}]\label{LEM:APP:VCandBVD}
For integers $d\geq1$ and $k\geq0$, let
\[
  \mathcal R_{d,k}\coloneqq
  \{\varnothing\neq S\subseteq\R^d\mid S=\mathrm{int}(\overline S),\ \bvd{S}\leq k\}.
\]
Then the following hold:
\begin{enumerate}[label=(\roman*),nosep]
    \item There is a class $\mathcal C$ of Borel subsets of $\R^2$, each of positive Gaussian measure and BVD $1$, with $\VC(\mathcal C)=\infty$.
    \item $\VC(\mathcal R_{d,k})<\infty$ for every fixed $d,k$.
    \item $\VC(\mathcal R_{d,4})\geq2^d$ for every $d\geq1$.
\end{enumerate}
\end{lemma}

\begin{proof}
\emph{(i) Freedom on the boundary.}
Let $H=\{(x,y)\in\R^2\mid y=0\}$ and
$\mathcal C=\{\{y>0\}\cup T\mid T\subseteq H\text{ finite}\}$.
Every member has boundary $H$, hence the BVD is $1$, and the Gaussian measure is $1/2$.
Every finite subset of $H$ is shattered by choosing $T$ to be the desired subset and thus the VC-dimension is infinite.

\emph{(ii) Finiteness for fixed dimension and degree.}
For $S\in\mathcal R_{d,k}$, choose a non-zero polynomial $p$ of degree at most $k$ vanishing on $\partial S$.
Every connected component $C$ of $\{x \in \R^d \mid p(x) \neq 0\}$ lies entirely inside $S$ (meaning $C \subseteq S$) or outside $S$ (meaning $C \subseteq \R^d \setminus \overline{S}$).
Indeed, since $p$ is non-zero on $C$, we have $\partial S \cap C = \emptyset$.
Then the connectedness of $C$ means that it needs to entirely lie on one side.
Let $U$ be the union of the components inside $S$.
By the above, $U = S \cap \{x \in \R^d \mid p(x) \neq 0\}$; however $U$ need not be equal to $S$ as $S$ can include points where $p$ is zero.
But, if $S$ contains such points, any small enough neighborhood of such a point lies in $S$ (as $S$ is open) and thus contains points of $U$ (since a non-zero polynomial cannot vanish on an open ball).
Hence, we have $S \subseteq \overline{U}$ and since $U \subseteq S$ by the above, we get $\overline{S} = \overline{U}$.
Thus, $S = \mathrm{int}(\overline{S}) = \mathrm{int}(\overline U)$ is uniquely determined by which components of $\{x \in \R^d \mid p(x) \neq 0\}$ it contains.

We now want to use this to show that the VC-dimension is finite.
For this, we want to understand how these components change when we change the polynomial.
We write $p_a$ for the polynomial of degree at most $k$ with coefficient vector $a \in \R^{\binom{d+k}{k}} \setminus \{0\}$.
Define
\[
    Z = \left\{(a,x) \in \paren*{\R^{\binom{d+k}{k}} \setminus \{0\}} \times \R^d \mid p_a(x) \neq 0\right\}.
\]
Any possible set $S$ is defined by the components of a fibre $Z_a \coloneqq \{x \in \R^d \mid (a,x) \in Z\}$ as described above.
Since $Z$ is semialgebraic, by Hardt's triviality theorem \cite{Hardt1980} (see also \cite[Theorem 9.3.2]{BochnakCosteRoy1998}) applied to the map $(a,x) \in Z \mapsto a \in \R^{\binom{d+k}{k}} \setminus \{0\}$, there is a finite semialgebraic partition $\R^{\binom{d+k}{k}} \setminus \{0\} = \bigsqcup A_i$ such that for any piece $A_i$, there are semialgebraic sets $C_1,\ldots,C_m\subseteq Z \cap (A_i\times\R^d)$ such that for every $a \in A_i$ the fibres $(C_j)_a$ are exactly the connected components of $\{x \in \R^d \mid p_a(x) \neq 0\}$ (essentially, this just means that on every piece $A_i$ the polynomials associated to that piece have the same number of components and we can define and number these components by a joint \emph{semialgebraic} subset of $Z$).

For each such piece $A_i$, the sets $S$ associated to these polynomials are defined by a subset $J\subseteq\{1,\ldots,m\}$.
In fact, every set $S$ associated to a polynomial $p_a$ with $a \in A_i$ is of the form
\[
    S_{a,J} = \mathrm{int}\paren*{\overline{\bigcup_{j \in J} (C_j)_a}}
\]
for some $J$.
For every fixed $i$ and $J$, by quantifier elimination (see e.g. \cite[Proposition~2.2.4]{BochnakCosteRoy1998}), we can get a fixed Boolean combination of polynomial inequalities in $(a,x)$ such that for any $(a,x) \in A_i \times \R^d$ we have $x \in S_{a,J}$ if and only if $(a,x)$ satisfies this formula (the natural description of $S_{a,J}$ uses quantifiers for the interior and closure; note that we also use the fact that the $C_j$ are semialgebraic here).
By \cite[Theorem~2.2]{GoldbergJerrum1995}, for fixed $i$ and $J$, the class of sets $\{S_{a,J} \mid a \in A_i\}$ has finite VC-dimension (here we use that all these sets can be described by a fixed quantifier-free Boolean formula of polynomial inequalities).
As all the sets in $\mathcal{R}_{d,k}$ are contained in one of these finitely many classes, also $\mathcal{R}_{d,k}$ has finite VC-dimension (being the union of classes with finite VC-dimension).

\emph{(iii) Independently selectable regions.}
Let
\[
  g(x)=\sum_{i=1}^d(x_i^2-1)^2-\frac14,
  \qquad V=\{-1,1\}^d.
\]
If $g(x)<0$, then $1/2<x_i^2<3/2$ for every $i$.
Thus the regions $U_v\coloneqq\{x\mid g(x)<0,\ v_i x_i>0\text{ for all }i\}$ for $v \in V$ have disjoint bounded closures.
Each $U_v$ contains the vertex $v$ and is connected: along the segment from any $x\in U_v$ to $v$, none of the terms $(x_i^2-1)^2$ increases.
Their boundaries lie in $\{g=0\}$.
To exclude any chosen subset $T\subseteq V$ of vertices, remove precisely their closed regions:
\[
  S_T=\R^d\setminus\bigcup_{v\in T}\overline{U_v}.
\]
The removed union is the closure of an open set, so its complement satisfies $S_T=\mathrm{int}(\overline{S_T})$.
It is nonempty because the removed regions are bounded, and $\partial S_T\subseteq\{g=0\}$ gives $\bvd{S_T}\leq4$.
Finally, $S_T\cap V=V\setminus T$, so these sets belong to $\mathcal R_{d,4}$ and realize every labeling of $V$, which implies that the VC-dimension is at least $|V| = 2^d$.
\end{proof}

{\emergencystretch=2em
\printbibliography
}

\end{document}